\documentclass{amsart}

\usepackage{amsmath,amssymb,amsthm,mathtools,mathrsfs}
\usepackage{booktabs,longtable,float}
\usepackage{needspace}
\usepackage[hidelinks]{hyperref}
\usepackage[numbers]{natbib}

\newtheorem{theorem}{Theorem}[section]
\newtheorem{lemma}[theorem]{Lemma}
\newtheorem{proposition}[theorem]{Proposition}
\newtheorem{corollary}[theorem]{Corollary}
\theoremstyle{definition}
\newtheorem{definition}[theorem]{Definition}
\newtheorem{example}[theorem]{Example}
\theoremstyle{remark}
\newtheorem{remark}[theorem]{Remark}
\numberwithin{equation}{section}
\newcommand{\norm}[1]{\left\lVert #1\right\rVert}
\newcommand{\CP}{\mathbb{CP}}
\newcommand{\HP}{\mathbb{HP}}
\newcommand{\Span}{\operatorname{span}}
\newcommand{\transp}{\mathsf{T}}
\newcommand{\Gr}{\operatorname{Gr}}
\newcommand{\Gram}{\operatorname{Gram}}
\newcommand{\Hom}{\operatorname{Hom}}
\newcommand{\rank}{\operatorname{rank}}
\title[Veronese Classification in Quaternionic Projective Spaces]
{Veronese Classification of Constant-Curvature Minimal Two-Spheres
in Quaternionic Projective Spaces}

\author{Zonghao Jie}
\address{School of Mathematical Sciences,
University of Chinese Academy of Sciences}
\email{jiezonghao23@mails.ucas.ac.cn}
\author{Xiaoxiang Jiao}
\address{School of Mathematical Sciences,
University of Chinese Academy of Sciences}
\email{xxjiao@ucas.ac.cn}
\thanks{This work was supported by the National Natural Science Foundation of China (Grant No. 12371055).}
\hypersetup{
  pdftitle={Veronese Classification of Constant-Curvature Minimal Two-Spheres in Quaternionic Projective Spaces},
  pdfauthor={Zonghao Jie and Xiaoxiang Jiao}
}

\subjclass[2020]{Primary 53C42; Secondary 53C43, 53C55}

\keywords{constant-curvature minimal two-spheres, quaternionic projective spaces,
replacement towers, complementary-minor gradings, Veronese rigidity, isotropy order}

\begin{document}

\begin{abstract}
We prove that every conformal minimal immersion of constant Gaussian
curvature and finite isotropy order from the two-sphere into a
quaternionic projective space is obtained from a member of a Veronese
sequence. The result holds at every finite isotropy order, without an
unramifiedness or additional Frenet-norm polynomiality assumption.
The canonical replacement tower is totally faithful, and both
the seed's projective Frenet sequence and the target's two-sided
harmonic sequence are totally unramified as consequences.
If the replacement depth is \(\ell\) and the holomorphic seed spans
\(\mathbb{CP}^m\), the curvature is
\(K=2/((2\ell+1)m-2\ell^2)\) in the Grassmannian normalization,
and twice this value in the quaternionic projective normalization.
Symplectic Gram data characterize the admissible embeddings and give
an algebraic converse, including a criterion for quaternionic linear
fullness. The proof uses complementary-minor norm and source identities,
degree estimates incorporating the ramification and pole divisors,
and a valuation argument followed by backward rigidity.
\end{abstract}

\maketitle
\vspace*{-3pt}

\section{Introduction}\label{sec:introduction}

The classification of minimal two-spheres of constant
Gaussian curvature has its origins in Calabi's work on
round spheres \citep{calabi1967minimal}. For Riemannian
symmetric spaces it is natural to seek extensions of
Veronese rigidity in complex projective space, whose
harmonic-sequence theory was developed in
\citep{eellswood1983harmonic}. The results of Bando and Ohnita
\citep{bando1987minimal} and Bolton, Jensen, Rigoli, and Woodward
\citep{bolton1988conformal} identify every linearly full conformal
minimal two-sphere of constant curvature in complex projective space
with a member of the Veronese sequence, up to a unitary congruence and a choice of spherical coordinate.
For quaternionic projective spaces, the corresponding problem involves
both the intrinsic projective geometry and the position of the
projective lift relative to the quaternionic structure.

Let \(\Phi:\mathbb S^2\to\HP^{n-1}\) be a conformal minimal
immersion of finite isotropy order \(r=2s\).
We regard \(\HP^{n-1}\) as the totally geodesic submanifold of
\(\Gr_2(\mathbb C^{2n})\) consisting of the \(J\)-invariant
two-planes, where \(J\) is the standard antiunitary quaternionic
structure with \(J^2=-I\).
The twistor projection
\[
 \pi:\CP^{2n-1}\longrightarrow\HP^{n-1},
 \qquad [v]\longmapsto\Span(v,Jv)
\]
maps horizontal projective minimal spheres to quaternionic
minimal spheres. Our main result is a converse for
constant-curvature immersions of finite isotropy order.
Rather than starting with a horizontal Veronese lift, we start
with the general replacement construction of Bahy-El-Dien and
Wood. We prove that constant curvature forces all the graph moments
of the actual replacement tower to vanish. This rigidity of the canonical
tower yields a horizontal Veronese lift and automatic total
unramifiedness of both the seed and the target, at every
admissible depth and with ramified auxiliary curves allowed.

\noindent\textbf{Relation with earlier work.}
Bryant's twistor construction in dimension four
\citep{bryant1982conformal} and Aithal's description of harmonic
two-spheres in \(\HP^2\) \citep{aithal1986harmonic} are early
steps in the quaternionic problem.
Against the background of harmonic maps into complex
Grassmannians \citep{burstall1986construction}
and twistor theory for symmetric spaces
\citep{burstallrawnsley1990twistor}, Bahy-El-Dien and Wood \citep{bahy1991quaternionic} gave an explicit construction
of harmonic two-spheres in quaternionic projective spaces.
For finite isotropy order, this construction expresses the
map by a tower of alternating forward and backward replacements
starting from a reducible quaternionic mixed pair. It is this
geometric factorization, rather than a prescribed horizontal
Veronese lift, that serves as our starting point.

The constant-curvature problem in complex Grassmannians
provides a closely related setting. Chi and Zheng
\citep{chizheng1989rigidity} studied rigidity of
pseudo-holomorphic curves, and Li and Yu
\citep{liyu1999constant} classified constantly curved
minimal two-spheres in \(\Gr_2(\mathbb C^4)\).
For non-holomorphic spheres, Jiao and Peng
\citep{jiaopeng2010minimal} and Jiao and Xu
\citep{jiaoxu2018nonholomorphic} obtained results in
\(\Gr_2(\mathbb C^4)\) and \(\Gr_2(\mathbb C^5)\),
respectively, under conditions on the directrix
or isotropy order. Peng and Xu \citep{pengxu2015homogeneous}
classified homogeneous minimal two-spheres in the
rank-two complex Grassmannians. The sigma-model approach
of Delisle, Hussin, and Zakrzewski
\citep{delisle2013holomorphic,delisle2013nonholomorphic}
gives explicit constant-curvature constructions and
raises questions about admissible curvatures.
In the present problem, the additional \(J\)-invariance
of the two-planes plays a decisive role in the graph
and norm identities.

Ohnita \citep{ohnita1990homogeneous} proposed a classification
of constant-curvature minimal two-spheres in quaternionic
projective spaces in terms of a family of homogeneous examples.
Fei and He \citep{fei2017homogeneous} classified homogeneous
minimal two-spheres using harmonic sequences and moving frames.
Fei, Peng, and Xu \citep{fei2020minimal} also obtained the
homogeneous classification, using representation theory.
These results show that the homogeneous families are richer
than those in Ohnita's original proposal. The classification
below does not assume homogeneity; the position of a complex
Veronese curve relative to \(J\) remains essential.

For the constant-curvature problem without a homogeneity
hypothesis, \citet[Theorem~4.12]{he2014classification}
classified linearly full conformal minimal two-spheres in
\(\HP^2\): the reducible case is treated without any
unramifiedness hypothesis, whereas the irreducible case
requires total unramifiedness. At the end of their paper
(p.~693), they explicitly ask whether the classification
remains valid when this latter hypothesis is removed.
Our main theorem answers this question in the finite-isotropy
case and establishes total unramifiedness as a consequence.

In higher dimensions, \citet[Proposition~4.3 and
Theorem~4.4(iii)]{he2015constant} proved that a linearly full,
totally unramified, irreducible conformal minimal two-sphere
of constant curvature in \(\HP^{n-1}\) with isotropy order
\(2n-4\) is represented by the first Veronese layer in
\(\CP^{2n-1}\), with curvature \(2/(6n-5)\) in the
Grassmannian normalization. (Their ambient space is denoted
by \(\HP^n\).) This corresponds to depth one in our
notation, with \(\ell=1\) and \(m=2n-1\).
The case of parallel second fundamental form was studied in
\citep{he2015parallel}. Our rigidity result treats all finite
isotropy orders and all admissible replacement depths,
including depth zero, without a linear fullness or
unramifiedness assumption.

A complementary direction is the explicit construction of
constant-curvature minimal two-spheres by projecting horizontal
members of complex Veronese sequences.
Chen and Jiao \citep{chen2017conformal} developed this method
in quaternionic projective spaces; Jiao and Cui
\citep{jiao2020hp4,jiao2021twistor} and Zhang and Jiao
\citep{zhang2021minimal} extended the constructions.
More recently, Jiao, Xing, and Xu \citep{jiao2026hp4}
constructed families in \(\HP^4\) using both the holomorphic
and nonholomorphic members of Veronese sequences.
A systematic algebraic treatment was given by Jiao, Xu, and Xin
\citep{jiao2022minimal}. They described higher-order horizontal
holomorphic Veronese spheres by skew-symmetric matrices,
using singular values to characterize realizability and
quaternionic fullness (Lemma~3.4), and using the action of
\(\mathrm U(1)\times\mathrm{SU}(2)\) to characterize their
congruence classes (Theorem~3.6). Their construction also
includes positive-depth horizontal Veronese layers and the
calculation of their finite isotropy orders (Section~5,
Theorem~5.1). In their notation, \(d=m\), \(p+1=q\) and
\(j=\ell\), so that their order \(2p+2-2j\) is \(2(q-\ell)\)
in ours. Section~\ref{sec:symplectic-gram} formulates these
algebraic restrictions in terms of polynomial divisibility
and a doubled Hermitian Gram matrix.

Thus the issue is not the existence of Veronese-type
constructions, but their necessity for a general
constant-curvature immersion. Xu \citep[Problem~4.3]{xu2025survey}
explicitly raised the problem of classification by twistor
projection; see also the survey \citep{jiao2025survey}.
Our main theorem proves that the horizontal Veronese
constructions exhaust the finite-isotropy class of
constant-curvature conformal minimal immersions, in
particular with no unramifiedness assumption. The new
rigidity step is the identification of an arbitrary actual
replacement tower with the faithful Frenet tower.

Our method develops the rigidity approach of
\citep{jieJiaoHyperquadrics} for a different graph geometry.
In the hyperquadric case, the symmetric bilinear form leads
to skew-symmetric matrices and Pfaffians. In the quaternionic
case the alternating form \(\omega(v,w)=H(v,Jw)\) produces
symmetric matrices, and the first selected line may differ
from the retained line. The two half-steps thus lead to
square and rectangular complementary-minor vectors.
The new ingredients are their coupled norm and source
identities, the interlacing of their independently saturated
degrees, and a mixed projection to a formal next square.
Together they force the actual replacement parameters to
vanish using only the roundness of the terminal rectangular
potential.

Pacheco and Rehman \citep[Corollary~3.2]{pacheco2026primitive}
proved that a full primitive immersion of the two-sphere
into a full flag manifold is unitarily equivalent to the
primitive lift of a Veronese map if it has constant curvature
for at least one unitary-invariant metric.
Before the faithfulness of our tower has been proved,
the retained lines are not known to form a projective
Frenet sequence, and the target metric does not prescribe
a positive weighted sum of all the connections of such a
flag. The mixed kernels and their source equations supply
the propagation needed to establish this identification.

Here \(\ell\) denotes the number of replacement pairs in
the canonical construction of Proposition~\ref{prop:construction-input}.
Depth zero corresponds to a reducible mixed pair.
The seed span \(\CP^m\) may be a proper subspace of
\(\CP^{2n-1}\), even for a quaternionically full map.
For the standard Veronese sequence, the initial vector is
\[
 V_0^{(m)}(z)=
 \bigl(\sqrt{\tbinom m0},\sqrt{\tbinom m1}z,\ldots,
                     \sqrt{\tbinom mm}z^m\bigr)^{\transp},
\]
and the subsequent vectors are its monic Frenet remainders.
The curvature conventions are \(K_{\mathbb H}=2K_G\), as in
\eqref{eq:normalizations}.

\begin{theorem}[Veronese rigidity and algebraic classification]
\label{thm:main-classification}
Let \(\Phi:\mathbb S^2\to\HP^{n-1}\) be a conformal minimal
immersion of constant Gaussian curvature and finite first-return
isotropy order \(2s\), \(s\ge1\).

\smallskip
\noindent\textup{(i) Rigidity.}
Let \(\ell\) be its canonical replacement depth and \(\CP^m\)
the span of its holomorphic seed. Put \(q=s+\ell\). Then
\[
 0\le\ell\le n-s-1,\qquad 2q+1\le m\le2n-1.
\]
The canonical tower is totally faithful (each pair of replacements
is the ordinary Frenet replacement), and its seed has degree \(m\)
and a totally unramified projective Frenet sequence. The
two-sided harmonic sequence of \(\Phi\) is totally unramified
as well.
In a spherical affine coordinate there is a complex linear
isometric embedding \(U:\mathbb C^{m+1}\hookrightarrow
\mathbb C^{2n}\) such that
\[
 \Phi=\Span(UV_\ell^{(m)},JUV_\ell^{(m)}).
\]
Here \(V_i^{(m)}\) are the standard monic Veronese vectors
defined in Section~\ref{sec:preliminaries}. The projective line
\([UV_\ell^{(m)}]\) is horizontal and conformal minimal.
The Gaussian curvatures in the Grassmannian and quaternionic
projective normalizations are
\[
 K_G=\frac{2}{(2\ell+1)m-2\ell^2},\qquad
 K_{\mathbb H}=\frac{4}{(2\ell+1)m-2\ell^2}.
\]

\smallskip
\noindent\textup{(ii) Algebraic characterization and converse.}
In a standard unitary basis write
\[
 Jv=\Omega\overline v,\qquad
 \Omega=\begin{pmatrix}0&-I_n\\I_n&0\end{pmatrix}.
\]
For the embedding in \textup{(i)}, the matrix
\(\Omega_U=U^{\transp}\Omega U\) satisfies
\[
 \Omega_U^{\transp}=-\Omega_U,\qquad \Omega_U^*\Omega_U\le I_{m+1},\qquad
 \rank\begin{pmatrix}I_{m+1}&\Omega_U\\\Omega_U^*&I_{m+1}\end{pmatrix}\le2n.
\]
Its polynomial kernel
\[
 \mathcal K_{\Omega_U}(z,t)
  =(V_0^{(m)}(z))^{\transp}\Omega_U V_0^{(m)}(t)
\]
satisfies the exact divisibility condition
\[
 (t-z)^{2q+1}\mid\mathcal K_{\Omega_U}(z,t),\qquad
 (t-z)^{2q+2}\nmid\mathcal K_{\Omega_U}(z,t).
\]
Conversely, for integers \(s\ge1,\ell\ge0,m\) in the stated
range, every matrix satisfying these conditions is realized
by an isometric embedding \(U\) and gives an immersion as in
\textup{(i)}, of order \(2s\) and depth \(\ell\).
The map is quaternionically linearly full if and only if
the doubled Gram matrix displayed above has rank \(2n\).
\end{theorem}

The essential rigidity assertion is the faithfulness of the
actual canonical tower. It identifies the initially unknown
retained lines with the seed Frenet lines; the Veronese
representation then follows from roundness of the seed kernel.
Part \textup{(ii)} gives the corresponding algebraic
description of admissible embeddings, in the spirit of
\citep{jiao2022minimal}. We restrict attention to immersed
spheres of finite isotropy order; the strong-isotropy
problem and the further study of moduli spaces are separate
questions.

\noindent\textbf{The mechanism.}
The proof consists of three main steps.
\begin{enumerate}
\item Starting from the actual replacements
\(V_j\to U_j\to V_{j+1}\), we introduce symmetric graph
matrices \(S^j\) and their rectangular blocks \(R^j\).
The graph connection and contact formulas imply that their
jet coordinates \(h_{ik}\) are meromorphic and satisfy
\[
 \partial h_{ik}=h_{i+1,k}+h_{i,k+1}.
\]
The corresponding complementary-minor vectors
\(\boldsymbol{\Sigma}_j,\boldsymbol{\Psi}_j\) give the raw norms
\(P_j^{\mathrm{sq}},P_j^{\mathrm{rec}}\), with
\[
 \begin{aligned}
 P_j^{\mathrm{sq}}
  &=\prod_{i=0}^{j-1}
      \norm{v_i}^2\norm{\widetilde v_i}^2,\\
 P_j^{\mathrm{rec}}
  &=P_j^{\mathrm{sq}}\norm{v_j}^2,\qquad
 g_G(V_j)=2\Delta\log P_j^{\mathrm{rec}}\,|dz|^2.
 \end{aligned}
\]
The coupled norm and source equations relate these two
potentials to the adjacent mixed kernels in the raw gauge.

\item Independent saturation of the square and rectangular
vectors gives holomorphic projective curves of actual degrees
\(D_j^{\mathrm{sq}}\) and \(D_j^{\mathrm{rec}}\).
The first nonzero symplectic pairing of the seed bounds its
Frenet degrees, while the minor pole divisors control the
additional degrees introduced by the replacement data.
Retaining both ramification and pole contributions yields
the strict interlacing
\[
 D_{j-1}^{\mathrm{sq}}<D_{j-1}^{\mathrm{rec}}
 <D_j^{\mathrm{sq}}<D_j^{\mathrm{rec}},
 \qquad 1\le j\le\ell.
\]

\item Constant curvature makes the saturated terminal
rectangular norm round. The coupled identities must still be
used in the original rational gauge, since the two families
have independent saturation factors.
A valuation argument, together with the strict degree gaps,
forces the terminal mixed kernel \(B_\ell\) to vanish.
The source identities then give holomorphic projections
in line bundles of negative degree, eliminating the earlier
mixed kernels and the entire moment array. Consequently
every retained line is the corresponding seed Frenet line.
The terminal rectangular norm becomes the product of two
ordinary osculating norms. Irreducibility of the round
factor and the prefix Jacobi identities recover a round
seed norm; coefficient comparison gives the Veronese
representation and the standard seed sequence. The actual
Gauss bundles of the target are then identified, proving
total unramifiedness in both sequences.
\end{enumerate}

\noindent\textbf{Organization.}
Section~\ref{sec:preliminaries} collects the harmonic-sequence
and Frenet formulas, the Veronese sequence, and the
short-window symplectic orthogonality. In
Section~\ref{sec:replacement} we derive the graph
description of the actual replacement tower and its
meromorphic moments. Section~\ref{sec:graded-data}
establishes the minor norm decomposition, the actual metric,
the coupled identities, and independent saturation.
Section~\ref{sec:degree-growth} proves the degree estimates,
and Section~\ref{sec:rigidity} establishes terminal
vanishing and backward rigidity. In
Section~\ref{sec:veronese} we recover the Veronese seed
and total unramifiedness of the seed and target. Finally,
Section~\ref{sec:symplectic-gram} gives the symplectic Gram
criterion, the algebraic converse, the proof of
Theorem~\ref{thm:main-classification}, and examples.
Appendix~\ref{app:depth-one} gives a simpler calculation and
an alternative rigidity proof when there is only one
replacement pair.

\section{Preliminaries}\label{sec:preliminaries}

We recall the harmonic-sequence description of maps into complex
Grassmannians and the quaternionic structure relevant to the
replacement construction. We then collect the Frenet equations,
including their saturated versions, and the standard Veronese
formulas. The finite symplectic class of the holomorphic seed will
specify the range in which these projective formulas can be used
in the quaternionic setting. No unramifiedness assumption is made
on the seed in this section.

\subsection{The quaternionic model and the twistor projection}

Let \(V=\mathbb C^{2n}\), with Hermitian product
\begin{equation}\label{eq:hermitian-product}
 H(v,w)=v^{\transp}\overline w.
\end{equation}
Thus \(H\) is linear in its first argument. Fix an antiunitary map
\(J:V\to V\) satisfying \(J^2=-I\), and put
\begin{equation}\label{eq:symplectic-form}
 \omega(v,w)=H(v,Jw).
\end{equation}
The form \(\omega\) is nondegenerate, complex bilinear and alternating.
In particular,
\begin{equation}\label{eq:quaternionic-identities}
 \begin{gathered}
 H(Jv,Jw)=H(w,v),\qquad
 \omega(v,w)=-\omega(w,v),\qquad H(v,Jv)=0,\\
 \partial(Jv)=J\bar\partial v,\qquad
 \bar\partial(Jv)=J\partial v.
 \end{gathered}
\end{equation}
The last two identities are for smooth local vector-valued functions;
they use the antilinearity and constancy of \(J\).

Denote by \(\Gr_k(V)\) the Grassmannian of complex \(k\)-planes in
\(V\). A quaternionic line is a \(J\)-invariant complex two-plane,
and hence has the form
\begin{equation}\label{eq:quaternionic-plane}
 \Phi=\Span_{\mathbb C}(v,Jv),\qquad v\ne0.
\end{equation}
The space \(\HP^{n-1}\) is identified with the fixed-point set of
\(W\mapsto JW\) on \(\Gr_2(V)\); see
\citet[Section~2(A)]{bahy1991quaternionic}. In this paper the
ambient complex dimension is \(2n\), so the quaternionic projective
dimension is \(n-1\).

For a moving \(k\)-plane with a local orthonormal frame
\(Y=(e_1,\ldots,e_k)\), the projection \(P=YY^*\) is independent
of the frame. We use the Grassmannian metric
\begin{equation}\label{eq:grassmannian-metric}
 g_G=\frac12\operatorname{tr}(dP\,dP).
\end{equation}
In rank one this is the Fubini--Study metric of holomorphic
sectional curvature \(4\), denoted by \(g_{\mathrm{FS}}\).
The standard quaternionic metric \(g_{\mathbb H}\) is normalized
so that the twistor projection
\begin{equation}\label{eq:twistor-projection}
 \pi:\CP^{2n-1}\longrightarrow\HP^{n-1},\qquad
 [v]\longmapsto\Span_{\mathbb C}(v,Jv)
\end{equation}
is a Riemannian submersion. Its fiber is the projective line
of complex lines in \(\Span_{\mathbb C}(v,Jv)\).

\begin{lemma}[Quaternionic embedding and twistor horizontality]
\label{lem:twistor-horizontality}
The quaternionic projective space is totally geodesic in
\(\Gr_2(V)\). With the preceding normalizations,
\begin{equation}\label{eq:normalizations}
 g_{\mathbb H}=\tfrac12g_G,\qquad K_{\mathbb H}=2K_G
\end{equation}
for the metrics and Gaussian curvatures induced by an immersed
surface. A smooth map \(L=[v]\) into \(\CP^{2n-1}\) is horizontal
for \(\pi\) if and only if
\begin{equation}\label{eq:horizontal-pairings}
 \omega(\partial v,v)=\omega(\bar\partial v,v)=0.
\end{equation}
In particular, for a holomorphic lift \(f_0\), horizontality is
equivalent to \(\omega(f_0',f_0)=0\).
For a horizontal map,
\(\pi\circ L\) and \(L\) induce the same metric with respect to
\(g_{\mathbb H}\) and \(g_{\mathrm{FS}}\).
\end{lemma}

\begin{proof}
The fixed-point set of the isometric involution \(W\mapsto JW\)
is totally geodesic. The vertical tangent at \([v]\) is the
line of homomorphisms from \(\mathbb C v\) to \(\mathbb C Jv\),
giving \eqref{eq:horizontal-pairings}. For a unit \(v\) a
horizontal tangent \(\xi\perp v,Jv\) lifts to the two normal
columns \(\xi,J\xi\) in the Grassmannian. Their squared norms
sum to \(2\norm{\xi}^2\), proving \eqref{eq:normalizations}.
\end{proof}

\begin{definition}[Linear fullness]
\label{def:linear-fullness}
A map into \(\Gr_k(V)\) is complex linearly full if the span
of all its fibers is \(V\). For a map into \(\HP^{n-1}\), we
call it quaternionically linearly full if its image is not
contained in any proper quaternionic projective subspace.
Equivalently, the complex span of its \(J\)-invariant two-planes
is \(V\).
\end{definition}

If \(L\) is a line lift and \(V_L\) is the complex span of its
fibers, the quaternionic span of \(\pi\circ L\) is
\(V_L+JV_L\). Thus quaternionic fullness need not imply that a
chosen complex projective lift is linearly full in
\(\CP^{2n-1}\).

We identify \(\mathbb S^2\) biholomorphically with \(\CP^1\).
In a local complex coordinate \(z\), put
\(\partial=\partial_z\), \(\bar\partial=\partial_{\bar z}\)
and \(\Delta=\partial_z\partial_{\bar z}\).
In a spherical affine coordinate the coordinate near infinity is
\(\zeta=1/z\). We write \(K_M\) for the canonical bundle of a
Riemann surface \(M\); a Gaussian curvature will always be clear
from its metric subscript or context.

\subsection{Harmonic sequences in complex Grassmannians}

We regard a map \(\Phi:M\to\Gr_k(V)\) also as its tautological
subbundle of the trivial bundle \(M\times V\). Its induced
unitary connection is \(D^\Phi=P_\Phi d\), and its induced
holomorphic structure is \(D^{\Phi,\prime\prime}\).
A section \(e\) is induced-holomorphic if
\(D^{\Phi,\prime\prime}e=0\). This is distinct from being
holomorphic as a vector-valued function in the trivial bundle.
The subbundle itself is holomorphic in the trivial bundle if
its normal \(\bar\partial\)-derivative vanishes.

For orthogonal subbundles \(\Phi,\Psi\), define
\[
 A'_{\Phi,\Psi}(e)=P_\Psi\partial e,\qquad
 A''_{\Phi,\Psi}(e)=P_\Psi\bar\partial e.
\]
We suppress the coordinate differential in the local
coefficients, and abbreviate
\begin{equation}\label{eq:second-fundamental-forms}
 A'_\Phi=A'_{\Phi,\Phi^\perp},\qquad
 A''_\Phi=A''_{\Phi,\Phi^\perp}.
\end{equation}
These are the forward and backward second fundamental forms.
Unitarity of the trivial connection gives
\begin{equation}\label{eq:normal-adjoint}
 A''_{\Psi,\Phi}=-(A'_{\Phi,\Psi})^*,\qquad
 A'_{\Psi,\Phi}=-(A''_{\Phi,\Psi})^* .
\end{equation}
Here \(^{*}\) denotes the Hermitian adjoint of a local linear
homomorphism.

\begin{lemma}[Holomorphic second fundamental forms]
\label{lem:harmonic-forms}
A map \(\Phi\) into \(\Gr_k(V)\) is harmonic if and only if its
forward second fundamental form is a holomorphic homomorphism
\[
 A'_\Phi:\Phi\longrightarrow\Phi^\perp\otimes K_M
\]
for the induced holomorphic structures. Equivalently,
\(A''_\Phi\) is antiholomorphic. For a harmonic map, the saturated
images of \(A'_\Phi\) and \(A''_\Phi\) are harmonic subbundles.
\end{lemma}

These are the standard holomorphicity criterion and
Gauss-transform theorem for harmonic Grassmannian maps;
see \citet{burstall1986construction}. Throughout, images
are saturated across isolated rank drops.

\begin{definition}[Gauss bundles and harmonic sequences]
\label{def:gauss-bundles}
For a harmonic map \(\Phi\), let
\[
 G'(\Phi)=\partial'\Phi=\operatorname{Im} A'_\Phi,\qquad
 G''(\Phi)=\partial''\Phi=\operatorname{Im} A''_\Phi
\]
denote the saturated Gauss bundles (with zero bundle when the
differential vanishes identically). Put
\(G^{(0)}(\Phi)=\Phi\), and for \(i>0\) set
\[
 G^{(i)}(\Phi)=G'(G^{(i-1)}(\Phi)),\qquad
 G^{(-i)}(\Phi)=G''(G^{(1-i)}(\Phi)).
\]
Thus the two harmonic sequences are
\begin{equation}\label{eq:harmonic-sequences}
 \begin{gathered}
 \Phi\xrightarrow{\partial'}G^{(1)}(\Phi)
     \xrightarrow{\partial'}G^{(2)}(\Phi)
     \xrightarrow{\partial'}\cdots,\\
 \Phi\xrightarrow{\partial''}G^{(-1)}(\Phi)
     \xrightarrow{\partial''}G^{(-2)}(\Phi)
     \xrightarrow{\partial''}\cdots .
 \end{gathered}
\end{equation}
The index refers to iteration of the corresponding transform,
not to an assumption that all consecutive arrows are invertible.
\end{definition}

\begin{lemma}[Properties of harmonic sequences]
\label{lem:harmonic-sequence-properties}
Let \(\Phi\) be a harmonic map into a complex Grassmannian.
\begin{enumerate}
 \item The generic ranks are nonincreasing along either of its
 Gauss sequences.
 \item \(G''(G'(\Phi))\subset\Phi\) and
 \(G'(G''(\Phi))\subset\Phi\). In either assertion, if the
 first Gauss transform has the same rank as \(\Phi\), then
 the inclusion is an equality.
 \item On \(\mathbb S^2\) the forward and backward sequences
 terminate after finitely many steps.
\end{enumerate}
\end{lemma}

See \citet{burstall1986construction}. The backward form of
the forward image is the negative adjoint of the forward
form into that image, giving the equal-rank assertion.

\begin{definition}[Reducibility, isotropy order, and closing maps]
\label{def:reducibility-isotropy}
A nonconstant harmonic map \(\Phi\) is called
\(\partial'\)-reducible if \(\rank G'(\Phi)<\rank\Phi\);
otherwise it is \(\partial'\)-irreducible. The backward
notions are defined analogously.

The isotropy order of \(\Phi\) is
\begin{equation}\label{eq:isotropy-order}
 r=\sup\{a\in\mathbb Z_{\ge0}:
          G^{(i)}(\Phi)\perp\Phi\text{ for }1\le i\le a\}.
\end{equation}
For finite \(r\), \(G^{(r+1)}(\Phi)\) is not identically
orthogonal to \(\Phi\); if \(r=\infty\), the map is strongly
isotropic. These are harmonic-sequence notions, not
stabilizer conditions.

For finite isotropy order \(r\ge1\), write
\(\Phi_i=G^{(i)}(\Phi)\). The first forward closing map is
\begin{equation}\label{eq:closing-map}
 c'_r(\Phi)=
 A'_{\Phi_r,\Phi_0}\circ
 A'_{\Phi_{r-1},\Phi_r}\circ\cdots\circ A'_{\Phi_0,\Phi_1},
\end{equation}
with the appropriate factor \(K_M^{r+1}\) understood.
The backward closing map \(c''_r\) is defined by reversing
the direction. Their images are taken with saturation.
We also call these the first return maps.
\end{definition}

This is the first-return convention of
\citet[Section~2(C), pp.~204--205]{bahy1991quaternionic}:
for finite \(r\) the first nonzero return is the composition
of \(r+1\) forward arrows. Equivalently, the saturated Gauss
bundles at distances \(1,\ldots,r\) are orthogonal.

\begin{lemma}[Properties of quaternionic harmonic sequences]
\label{lem:quaternionic-harmonic-sequences}
Suppose that \(J\Phi=\Phi\).
\begin{enumerate}
 \item The two Gauss sequences are interchanged by \(J\):
 \begin{equation}\label{eq:J-Gauss-sequences}
  G^{(-i)}(\Phi)=JG^{(i)}(\Phi),\qquad i\ge0.
 \end{equation}
 In particular, the ranks of the first forward and backward
 bundles agree, and reducibility in either direction is equivalent.
 \item If \(\Phi:\mathbb S^2\to\HP^{n-1}\) is nonconstant and
 has finite isotropy order, then its order is \(2s\), where
 \(1\le s\le n-1\).
\end{enumerate}
\end{lemma}

\begin{proof}
For any smooth subbundle,
\begin{equation}\label{eq:J-normal-forms}
 A'_{J\Phi}(Je)=J A''_\Phi(e),\qquad
 A''_{J\Phi}(Je)=J A'_\Phi(e).
\end{equation}
Iteration gives \eqref{eq:J-Gauss-sequences}.
For the finite-order restriction, see
\citet[Proposition~(3.2)]{bahy1991quaternionic}.
\end{proof}

\subsection{Metric, connection curvature, and ramification}

\begin{lemma}[Metric and trace curvature identities]
\label{lem:preliminary-metric-curvature}
Let \(\Phi:M\to\Gr_k(V)\), and let \(Y\) be a local
orthonormal frame. For a conformal map its induced metric is
\(e_G|dz|^2\), where
\begin{equation}\label{eq:energy-convention}
 e_G=\operatorname{tr}((\partial P_\Phi)(\bar\partial P_\Phi))
     =\norm{A'_\Phi}_{\mathrm{HS}}^2+
      \norm{A''_\Phi}_{\mathrm{HS}}^2 .
\end{equation}
In particular, if \(J\Phi=\Phi\),
\begin{equation}\label{eq:quaternionic-energy}
 e_G=2\norm{A'_\Phi}_{\mathrm{HS}}^2 .
\end{equation}

For an induced-holomorphic frame \((e_i)_{i=1}^k\)
of \(\Phi\), set \(G=(H(e_i,e_j))\). Then
\begin{equation}\label{eq:trace-curvature}
 \Delta\log\det G
   =\norm{A'_\Phi}_{\mathrm{HS}}^2-
     \norm{A''_\Phi}_{\mathrm{HS}}^2 .
\end{equation}
The right-hand side is the difference of the actual squared
norms of the normal forms, not of their ranks.
\end{lemma}

\begin{proof}
The off-diagonal blocks of \(\partial P_\Phi\) in
\(\Phi\oplus\Phi^\perp\) give \eqref{eq:energy-convention};
\eqref{eq:J-normal-forms} gives \eqref{eq:quaternionic-energy}.
For \eqref{eq:trace-curvature}, choose an induced-holomorphic
frame with Gram matrix \(I\) and vanishing tangential
connection at the point. The trace curvature formula is then
\(\Delta\log\det G=\sum_i(\norm{\partial e_i}^2-
\norm{\bar\partial e_i}^2)\), as required.
\end{proof}

For a conformal metric \(g=e|dz|^2\), the Laplace--Beltrami
operator and Gaussian curvature are
\begin{equation}\label{eq:curvature-convention}
 \Delta_g=\frac4e\Delta,\qquad
 K=-\frac2e\Delta\log e.
\end{equation}
In particular, \(c(1+|z|^2)^{-2}|dz|^2\) has curvature \(4/c\).
All curvatures not supplied with a subscript refer to \(g_G\).
A harmonic sphere in a Riemannian manifold is weakly conformal,
since its Hopf differential is holomorphic and
\(H^0(\CP^1,K_{\CP^1}^2)=0\). A conformal harmonic immersion
is minimal, and conversely.

\begin{definition}[Unramified connections]
\label{def:unramified}
Let \(\Phi_i\xrightarrow{\partial'}\Phi_{i+1}\) be a
nonterminal arrow in a forward Gauss sequence, of generic
target rank \(k_{i+1}>0\). In local orthonormal frames its
normal form is represented by a \(k_{i+1}\)-by-\(k_i\) matrix
\(\Omega_i\). The arrow is unramified if the tensor density
\begin{equation}\label{eq:unramified-density}
 \det(\Omega_i\Omega_i^*)\,|dz|^{2k_{i+1}}
\end{equation}
is nowhere zero on the sphere. For a backward arrow the
definition uses the backward normal form. A harmonic map
is totally unramified if every nonterminal arrow in both
Gauss sequences is unramified, including the arrows starting
at the original map.
\end{definition}

The condition in \eqref{eq:unramified-density} is invariant
under unitary changes of frame and under changes of complex
coordinate. It is the full-row-rank condition for the actual
differential, not for its saturated image.
For a quaternionic map the two directions are equivalent by
Lemma~\ref{lem:quaternionic-harmonic-sequences}. For a
projective Frenet sequence it is the nowhere-vanishing
condition for a line-bundle homomorphism. Throughout this
paper the target map is assumed immersed; auxiliary curves
and their arrows are allowed to be ramified until proved
otherwise.

\subsection{Projective Frenet frames and saturated osculating curves}

Let \(f:\CP^1\to\CP^{2n-1}\) be a nonconstant holomorphic
curve of degree \(d\), whose projective span is \(\CP^m\).
Throughout the paper \(f_0\) denotes a local nonvanishing
holomorphic seed lift, and \(f_0^{(i)}=\partial_z^i f_0\)
its ordinary \(i\)-th derivative (with \(f_0^{(0)}=f_0\)).
The subscript in \(f_i\) refers instead to the \(i\)-th
monic Frenet vector. Write
\(L_0\) for its tautological line. The dimension \(m\) of the
span need not equal \(d\) for a general seed.

On the common regular set, the monic Frenet vectors are defined by
\begin{equation}\label{eq:frenet-recursion}
 f_{i+1}=\partial f_i-(\partial\log\norm{f_i}^2)f_i.
\end{equation}
For \(0\le i<m\), put
\begin{equation}\label{eq:lambda-definition}
 \lambda_i=\frac{\norm{f_{i+1}}^2}{\norm{f_i}^2},\qquad
 \lambda_{-1}=\lambda_m=0 .
\end{equation}

\begin{lemma}[Projective Frenet frame]
\label{lem:projective-frenet}
The monic Frenet frame has the following properties.
\begin{enumerate}
 \item The vectors \(f_0,\ldots,f_m\) are the monic
 Gram--Schmidt remainders of the jets \(f_0,\ldots,f_0^{(m)}\).
 They are nonzero on the regular set, and \(f_{m+1}=0\).
 \item Their Frenet equations are
 \begin{equation}\label{eq:frenet-equations}
  \begin{gathered}
   \partial f_i=f_{i+1}+(\partial\log\norm{f_i}^2)f_i,\qquad
   \bar\partial f_i=-\lambda_{i-1}f_{i-1},\\
   \Delta\log \norm{f_i}^2=\lambda_i-\lambda_{i-1}.
  \end{gathered}
 \end{equation}
 The \(J\)-conjugate equations are
 \begin{equation}\label{eq:J-frenet-equations}
  \partial(Jf_i)=-\lambda_{i-1}Jf_{i-1},\qquad
  \bar\partial(Jf_i)=Jf_{i+1}+(\bar\partial\log\norm{f_i}^2)Jf_i .
 \end{equation}
 \item The saturated lines \(L_i=\mathbb C f_i\) form the
 projective harmonic sequence of \(f\), with \(L_{-1}=L_{m+1}=0\).
 The conformal metric induced by \(L_i\) is
 \begin{equation}\label{eq:projective-frenet-metric}
  g_i^{\mathrm{FS}}=(\lambda_{i-1}+\lambda_i)|dz|^2 .
 \end{equation}
 On the set where \(\lambda_i>0\),
 \begin{equation}\label{eq:frenet-toda}
  \Delta\log\lambda_i
     =\lambda_{i+1}-2\lambda_i+\lambda_{i-1},
           \qquad 0\le i<m.
 \end{equation}
\end{enumerate}
At an endpoint all terms involving an absent neighbor are omitted.
\end{lemma}

The projective Frenet and metric identities are classical;
see \citet{bolton1988conformal}. The \(J\)-equations follow
from \eqref{eq:quaternionic-identities}, and
\eqref{eq:frenet-toda} follows by subtracting the logarithmic
norm equations at successive indices.

The monic vectors above are particularly convenient for local
computations, but their zeros must not be confused with zeros
of a chosen nonvanishing local frame. The following version
of the Frenet equations applies also at ramification points.

\begin{lemma}[Saturated Frenet equations]
\label{lem:saturated-frenet}
In nowhere-zero induced-holomorphic frames \(e_i\) of the
saturated lines \(L_i\), let
\[
 A'_{L_i}(e_i)=\beta_i e_{i+1}
\]
be the local coefficient of the forward Frenet homomorphism,
where \(\beta_i\) is holomorphic. Then
\begin{equation}\label{eq:saturated-frenet-equations}
 \begin{aligned}
  \partial e_i&=\beta_i e_{i+1}
                    +(\partial\log \norm{e_i}^2)e_i,\\
  \bar\partial e_i&=-\overline{\beta_{i-1}}
                              \frac{\norm{e_i}^2}{\norm{e_{i-1}}^2}e_{i-1},\\
  \partial(Je_i)&=-\beta_{i-1}
                              \frac{\norm{e_i}^2}{\norm{e_{i-1}}^2}Je_{i-1},\\
  \bar\partial(Je_i)&=\overline{\beta_i}Je_{i+1}
                       +(\bar\partial\log \norm{e_i}^2)Je_i .
 \end{aligned}
\end{equation}
In these frames the connection density is
\begin{equation}\label{eq:lambda-in-frame}
 \lambda_i=|\beta_i|^2\frac{\norm{e_{i+1}}^2}{\norm{e_i}^2}.
\end{equation}
In particular, \(\lambda_i|dz|^2\) is smooth and nonnegative
on the sphere, and its zeros are exactly the ramification
points of the \(i\)-th nonterminal Frenet arrow.
\end{lemma}

Use the Frenet equations in local holomorphic frames
for the induced connection \citep{bolton1988conformal}.
The backward coefficient follows from
\eqref{eq:normal-adjoint}; applying \(J\) gives the
conjugate equations.

Let \(E_k=L_0\oplus\cdots\oplus L_{k-1}\) be the saturated
holomorphic osculating prefix of rank \(k\), \(1\le k\le m+1\).
It is holomorphic by the backward derivative inclusions in
\eqref{eq:saturated-frenet-equations}, and is generically
spanned by the jets of \(f_0\) up to order \(k-1\).
For \(E_0=0\), and for the nonzero prefixes, write
\begin{equation}\label{eq:prefix-lift}
 \begin{gathered}
 \mathcal F_k=f_0\wedge f_0'\wedge\cdots\wedge f_0^{(k-1)}
             =f_0\wedge\cdots\wedge f_{k-1},\\
 \tau_k=\norm{\mathcal F_k}^2=\prod_{i=0}^{k-1}\norm{f_i}^2,
 \qquad \mathcal F_0=1,\quad \tau_0=1.
 \end{gathered}
\end{equation}
The equality of the two wedges is due to the unitriangular
Gram--Schmidt transformation. We use the zero convention
\(\tau_{m+2}=0\).
The line \(\det E_k\) is the saturated line of the
\((k-1)\)-st osculating Pl\"ucker curve. Denote its degree
with the positive projective sign by
\(\delta_{k-1}=-\deg\det E_k\), with \(\delta_{-1}=0\).
In particular \(\delta_0=d\) and \(\delta_m=0\), since
the full osculating prefix is the constant seed span.

\begin{lemma}[Ramification and prefix curvature]
\label{lem:frenet-degrees}
Let \(\epsilon_{i}\) be the total multiplicity of the zeros of
the nonzero Frenet homomorphism
\(T^{1,0}\CP^1\otimes L_i\to L_{i+1}\), \(0\le i<m\).
Then
\begin{equation}\label{eq:frenet-degrees}
 \deg L_0=-d,\qquad
 \deg L_{i+1}=\deg L_i+2+\epsilon_{i}.
\end{equation}
The saturated osculating degrees satisfy
\begin{equation}\label{eq:plucker-degree-relations}
 \begin{aligned}
 \delta_i-\delta_{i-1}&=-\deg L_i
                 =d-2i-\sum_{a<i}\epsilon_{a},\\
 \delta_{i+1}-2\delta_i+\delta_{i-1}&=-2-\epsilon_{i}
                            &&(0\le i<m).
 \end{aligned}
\end{equation}
On the regular set, for \(1\le k\le m+1\),
\begin{equation}\label{eq:prefix-curvature}
 \begin{gathered}
  \Delta\log\tau_k=\lambda_{k-1},\\
  \tau_k(\tau_k)_{z\bar z}-(\tau_k)_z(\tau_k)_{\bar z}
                      =\tau_{k-1}\tau_{k+1}.
 \end{gathered}
\end{equation}
If \(\widehat{\mathcal F}_k\) is a nonvanishing local
holomorphic lift of the saturated osculating line, then
\begin{equation}\label{eq:osculating-degree-integral}
 \delta_{k-1}=\frac1\pi\int_{\CP^1}
        \Delta\log\norm{\widehat{\mathcal F}_k}^2\,dx\,dy
       =\frac1\pi\int_{\CP^1}\lambda_{k-1}\,dx\,dy .
\end{equation}
Both integrals refer to the globally defined smooth curvature
density, expressed in local coordinates.
\end{lemma}

\begin{proof}
The zero divisor of the Frenet section of
\(\Hom(L_i,L_{i+1})\otimes K_{\CP^1}\) gives
\eqref{eq:frenet-degrees}; summation gives
\eqref{eq:plucker-degree-relations}. The first identity of
\eqref{eq:prefix-curvature} is the telescoping sum of the
logarithmic Frenet norm equations, and the second follows
from \(\lambda_{k-1}=\tau_{k-1}\tau_{k+1}/\tau_k^2\)
(with the endpoint convention). Removing the common zeros
of the raw wedge preserves its logarithmic curvature off
those zeros, which extends smoothly by
\eqref{eq:lambda-in-frame}. Integration of the curvature
of the dual determinant line yields
\eqref{eq:osculating-degree-integral}.
\end{proof}

\begin{corollary}[Degrees of an unramified projective sequence]
\label{cor:unramified-prefix-degrees}
If every nonterminal Frenet arrow of the seed is unramified,
then \(d=m\) and
\begin{equation}\label{eq:unramified-prefix-degrees}
 \deg L_i=-m+2i,\qquad
 \delta_i=(i+1)(m-i),\qquad 0\le i\le m.
\end{equation}
\end{corollary}

Indeed, \(\epsilon_i=0\) and \(\deg E_{m+1}=0\)
give \(0=\sum_{i=0}^m(-d+2i)\); sum the resulting line
degrees to obtain \eqref{eq:unramified-prefix-degrees}.

\subsubsection{Primitive polynomial lifts and polarization}

The exterior curves later in the paper will be represented by
rational vectors. We collect the basic algebraic facts that
allow their local norm formulas to be used in global degree
and curvature arguments.

\begin{lemma}[Primitive representatives on the sphere]
\label{lem:primitive-representatives}
A nonzero rational vector \(P(z)\) with values in a fixed
finite-dimensional complex vector space determines a
holomorphic projective curve on \(\CP^1\). In an affine
coordinate it can be written as
\[
 P(z)=\chi(z)p(z),\qquad p(z)=\sum_{i=0}^{D}p_i z^i,\quad
 p_D\ne0,
\]
where \(\chi\) is a nonzero rational scalar and the
polynomial components of \(p\) have no common zero in
\(\mathbb C\). The vector \(p\) is unique up to a nonzero
constant scalar and the resulting projective curve has
degree \(D\).
Every holomorphic projective curve on \(\CP^1\) admits such
a primitive polynomial lift.
\end{lemma}

\begin{proof}
Clear denominators and remove the polynomial greatest common
divisor. The resulting vector \(p\) is nonzero at finite
points, and \(\zeta^Dp(1/\zeta)\) is nonzero at infinity.
These frames give degree \(-D\) for the tautological line.
Primitivity gives uniqueness up to a constant. For an arbitrary
holomorphic projective curve, the ratios of its homogeneous
coordinates are meromorphic on \(\CP^1\), hence rational.
\end{proof}

For rational vector functions in a fixed Hermitian space we use
the polarized kernel notation
\begin{equation}\label{eq:polarization}
 H(P,R)(z,w)=H(P(z),R(\bar w)),\qquad
 R_0^*(z,w)=\overline{R_0(\bar w,\bar z)}.
\end{equation}
For a one-variable scalar function \(\chi\), write
\(\chi^*(w)=\overline{\chi(\bar w)}\).
The variable \(w\) is independent of \(z\). The notation
\(^{*}\) on matrices remains the Hermitian adjoint. A polarized
identity is read on the real diagonal \(w=\bar z\) for
ordinary Hermitian pairings; conversely, an equality on an
open part of that diagonal determines the rational identity.
Indeed, after clearing denominators a polynomial
\(\sum_{a,b}c_{ab}z^a\bar z^b\) vanishing on an open set
has all coefficients zero. We use \(\partial_w\) in place
of \(\bar\partial\) in polarized equations.

\begin{lemma}[Degree and polarized polynomial norm]
\label{lem:polynomial-degree}
If \(p(z)=\sum_{i=0}^D p_i z^i\) is a primitive polynomial lift
of degree \(D\), its polarized Hermitian norm has bidegree exactly
\((D,D)\), and
\begin{equation}\label{eq:degree-integral}
 \frac1\pi\int_{\mathbb C}\Delta\log\norm{p(z)}^2\,dx\,dy=D.
\end{equation}
The integral is the curvature integral of the smooth saturated line.
\end{lemma}

\begin{proof}
The coefficient of \(z^Dw^D\) is \(\norm{p_D}^2>0\).
Since \(p\) is primitive, the logarithmic curvature is smooth
and its integral is the degree of the dual tautological line.
Equivalently, Green's formula with
\(\log\norm p^2=D\log|z|^2+O(1)\) at infinity gives
\eqref{eq:degree-integral}.
\end{proof}

\subsection{The Veronese sequence in complex projective space}

For \(m\ge1\), let
\begin{equation}\label{eq:standard-veronese-seed}
 V_0^{(m)}(z)=
 \left(\sqrt{\binom m0},\sqrt{\binom m1}z,\ldots,
                      \sqrt{\binom mm}z^m\right)^{\transp}.
\end{equation}
The line \([V_0^{(m)}]\) is the standard holomorphic Veronese
curve in \(\CP^m\). Let \(V_i^{(m)}\), \(0\le i\le m\),
be its monic Frenet vectors as in \eqref{eq:frenet-recursion}.
The superscript \((m)\) always distinguishes these standard
vectors from the quaternionic planes \(V_j\) of the replacement
tower.

\begin{definition}[Veronese sequence]
\label{def:veronese-sequence}
The saturated lines \(\mathcal V_i^{(m)}=[V_i^{(m)}]\),
\(0\le i\le m\), form the Veronese sequence in \(\CP^m\):
\begin{equation}\label{eq:veronese-sequence}
 \begin{gathered}
 \mathcal V_0^{(m)}\xrightarrow{\partial'}\mathcal V_1^{(m)}
   \xrightarrow{\partial'}\cdots
   \xrightarrow{\partial'}\mathcal V_m^{(m)}
   \xrightarrow{\partial'}0,\\
 0\xleftarrow{\partial''}\mathcal V_0^{(m)}
   \xleftarrow{\partial''}\mathcal V_1^{(m)}
   \xleftarrow{\partial''}\cdots
   \xleftarrow{\partial''}\mathcal V_m^{(m)} .
 \end{gathered}
\end{equation}
\end{definition}

\begin{proposition}[Explicit Veronese vectors and their metrics]
\label{prop:standard-veronese}
For \(0\le i,r\le m\), the \(r\)-th component of \(V_i^{(m)}\)
(indices start at zero) is
\begin{equation}\label{eq:veronese-components}
 \bigl(V_i^{(m)}(z)\bigr)_r
 =\frac{i!\sqrt{\binom mr}}{(1+|z|^2)^i}
   \sum_{k=\max(0,i-r)}^{\min(i,m-r)}
     (-1)^k\binom r{i-k}\binom{m-r}k
                        z^{r-i+k}\bar z^{\,k}.
\end{equation}
The norm and forward connection density are
\begin{equation}\label{eq:standard-veronese-norms}
 \begin{gathered}
 \norm{V_i^{(m)}}^2
    =\frac{m!\,i!}{(m-i)!}(1+|z|^2)^{m-2i},\\
 \lambda_i^{(m)}=\frac{(i+1)(m-i)}{(1+|z|^2)^2},
 \qquad \lambda_{-1}^{(m)}=\lambda_m^{(m)}=0 .
 \end{gathered}
\end{equation}
Every nonterminal Frenet arrow is unramified, and the
\(i\)-th Veronese line is a conformal minimal immersion with
projective metric and Gaussian curvature
\begin{equation}\label{eq:standard-veronese-metric}
 g_i^{\mathrm{FS}}=
       \frac{m+2i(m-i)}{(1+|z|^2)^2}|dz|^2,\qquad
 K_i^{\mathrm{FS}}=\frac4{m+2i(m-i)}.
\end{equation}
Its saturated osculating degrees are
\(\delta_i=(i+1)(m-i)\).
\end{proposition}

These are the standard Veronese formulas
\citep{bolton1988conformal}, in the monic convention of
\eqref{eq:frenet-recursion}. In this convention the vector
formula is \(i!/(1+|z|^2)^i\) times the coefficient of \(t^i\)
in
\[
 \left(\sqrt{\binom mr}(z+t)^r(1-\bar zt)^{m-r}\right)_{r=0}^m.
\]
The norm formula follows from the seed norm
\((1+|z|^2)^m\) and \eqref{eq:frenet-equations};
the metric and degrees follow from
\eqref{eq:projective-frenet-metric} and
\eqref{eq:unramified-prefix-degrees}.

\begin{lemma}[Recognition of a Veronese seed from its kernel]
\label{lem:recognize-veronese}
Let \(f_0\) be a primitive polynomial lift of degree \(d\)
with values in a finite-dimensional Hermitian space.
In the chosen affine coordinate write
\(f_0(z)=\sum_{i=0}^{d}u_i z^i\). If
\[
 H(f_0(z),f_0(\bar w))=C(1+zw)^d,\qquad C>0,
\]
then the projective span has dimension \(d\) and
\[
 f_0=\sqrt C\,U V_0^{(d)}
\]
for a constant complex linear isometric embedding \(U\).
The corresponding monic Frenet vectors are
\(f_i=\sqrt C\,U V_i^{(d)}\).
\end{lemma}

\begin{proof}
Coefficient comparison gives
\(H(u_i,u_k)=C\binom di\delta_{ik}\).
The vectors \(u_i/\sqrt{C\binom di}\) are orthonormal and
define the isometric embedding \(U\).
The monic Frenet recursion commutes with this embedding.
\end{proof}

For reference we recall the classical projective rigidity theorem.

\begin{theorem}[Veronese rigidity in projective space]
\label{thm:projective-veronese-rigidity}
\citep{bando1987minimal,bolton1988conformal}
Let \(\varphi:\mathbb S^2\to\CP^m\) be a linearly full
conformal minimal immersion of constant Gaussian curvature.
Then, in a suitable spherical coordinate and up to a
constant unitary transformation of \(\CP^m\), it is a
member of the Veronese sequence.
\end{theorem}

\subsection{Finite symplectic class and quaternionic mixed pairs}

\begin{definition}[Finite symplectic class]
\label{def:symplectic-class}
A holomorphic seed has finite symplectic class \(q\) if
\begin{equation}\label{eq:seed-class}
 \omega(f_0,f_0^{(i)})=0\quad(0\le i\le2q),\qquad
 \omega(f_0,f_0^{(2q+1)})\not\equiv0 .
\end{equation}
This is independent of the local holomorphic lift and complex
coordinate. In the finite-isotropy construction below, \(q\ge1\).
\end{definition}

The independence follows from the triangular Leibniz and chain
rules. For example, the first nonzero pairing has the multiplier
\(\chi^2(dz/d\zeta)^{2q+1}\) under
\(f_0^{\mathrm{new}}=\chi f_0,\ z=z(\zeta)\).
The first nonzero order must be odd: if it were an even order
\(2a\), differentiating the lower vanishing identities would
give \(\omega(f_0^{(a)},f_0^{(a)})=(-1)^a
\omega(f_0,f_0^{(2a)})\ne0\), a contradiction.
Horizontality requires the nontrivial identity
\(\omega(f_0',f_0)=0\), not the automatic equality
\(\omega(f_0,f_0)=0\).

\begin{lemma}[Short-window symplectic orthogonality]
\label{lem:short-window}
Suppose that the seed has finite symplectic class \(q\ge1\).
Then
\begin{equation}\label{eq:short-window}
 \begin{gathered}
 \omega(f_0^{(a)},f_0^{(b)})=0\qquad(a+b\le2q),\\
 \omega(f_0^{(a)},f_0^{(2q+1-a)})
             =(-1)^a\omega(f_0,f_0^{(2q+1)}).
 \end{gathered}
\end{equation}
The same statements hold with the monic Frenet vectors in
place of the jets, for indices within the seed sequence. In particular,
\begin{equation}\label{eq:prefix-symplectic-orthogonality}
 E_k\perp JE_l\qquad(k,l\ge1,\ k+l-2\le2q),
\end{equation}
and the orthogonal sum
\(E_{j+1}\oplus JE_{j+1}\) is a \(J\)-invariant
complex \(2(j+1)\)-plane for \(0\le j\le q\).
If the seed span has projective dimension \(m\), then
\begin{equation}\label{eq:symplectic-dimension-bounds}
 q\le n-1,\qquad 2q+1\le m\le2n-1.
\end{equation}
\end{lemma}

\begin{proof}
Differentiate the vanishing identities in
\eqref{eq:seed-class} inductively in the first jet index.
At total order \(2q+1\) the successive terms differ by a
minus sign. The unitriangular change to Frenet vectors
preserves these identities. If \(m\le2q\), the first \(m+1\)
jets generically span the seed span, all orthogonal under
\(\omega\) to \(f_0\); this contradicts the first nonzero
pairing. Thus \(m\ge2q+1\). The isotropic space \(E_{q+1}\)
has rank \(q+1\le n\), giving the other bound.
\end{proof}

\begin{definition}[Quaternionic mixed pair]
\label{def:quaternionic-mixed-pair}
For a nonconstant horizontal holomorphic curve \(L_0\),
the plane \(L_0\oplus JL_0\) is called a quaternionic mixed pair.
The holomorphic line \(L_0\) is its seed.
\end{definition}

The following lemma explains the particular significance of
the short window in the quaternionic setting; it applies to
a general holomorphic seed, not only to a Veronese curve.

\begin{lemma}[Horizontal Frenet lines and their quaternionic layers]
\label{lem:horizontal-frenet-layers}
Suppose that \(L_0\) has finite symplectic class \(q\ge1\).
For \(0\le j<q\), put
\[
 \Phi_j^{\mathrm F}=L_j\oplus JL_j .
\]
Then \(L_j\) is horizontal for the twistor projection and
\(\Phi_j^{\mathrm F}=\pi(L_j)\) is harmonic into
\(\HP^{n-1}\). On the common regular set,
\begin{equation}\label{eq:faithful-normal-forms}
 A'_{\Phi_j^{\mathrm F}} f_j=f_{j+1},\qquad
 A'_{\Phi_j^{\mathrm F}}(Jf_j)
                 =-\lambda_{j-1}Jf_{j-1},
\end{equation}
where the second column is zero for \(j=0\).
The induced metrics of these (possibly branched) harmonic
spheres are
\begin{equation}\label{eq:faithful-layer-metric-prelim}
 \begin{gathered}
 g_G(\Phi_j^{\mathrm F})
     =2(\lambda_{j-1}+\lambda_j)|dz|^2,\\
 g_{\mathbb H}(\Phi_j^{\mathrm F})
     =(\lambda_{j-1}+\lambda_j)|dz|^2 .
 \end{gathered}
\end{equation}
The mixed pair \(\Phi_0^{\mathrm F}\) is reducible and has
isotropy order exactly \(2q\); for \(1\le j<q\)
the quaternionic layer is irreducible.
\end{lemma}

\begin{proof}
The short-window orthogonality and Frenet equations give
the horizontal pairings and both normal columns. The frame
\[
 f_j,\qquad Jf_j/\norm{f_j}^2
\]
is induced-holomorphic, and its forward images
\(f_{j+1},-Jf_{j-1}/\norm{f_{j-1}}^2\)
have backward derivatives tangent to the plane. Thus the
normal form is holomorphic; the second column is omitted
at \(j=0\). The metric follows from
\eqref{eq:quaternionic-energy} and \eqref{eq:normalizations}.
The mixed pair has forward sequence \(L_1,L_2,\ldots\),
with first return at \(L_{2q+1}\) by
\eqref{eq:short-window}. For \(j>0\) the two normal
columns are independent, giving irreducibility.
\end{proof}

For the mixed-pair harmonicity assertion itself, the proof at
\(j=0\) in Lemma~\ref{lem:horizontal-frenet-layers} uses
only the holomorphicity and horizontality of \(L_0\).

\begin{lemma}[Reducible quaternionic harmonic two-spheres]
\label{lem:reducible-quaternionic}
A nonconstant reducible harmonic map
\(\mathbb S^2\to\HP^{n-1}\) of finite isotropy order is
a quaternionic mixed pair. Its horizontal holomorphic seed
has class \(q\) when the isotropy order is \(2q\).
\end{lemma}

This is the finite-isotropy part of the reducible-map result
of \citet[Proposition~(3.7) and Lemma~(3.9)]{bahy1991quaternionic}.
The converse follows from Lemma~\ref{lem:horizontal-frenet-layers}.

\section{Replacement Towers and Short-Window Symplectic Graphs}
\label{sec:replacement}

We first describe the canonical replacement tower of a harmonic
two-sphere of finite isotropy order, and then translate its two
geometric half-steps into local scalar coordinates. As in the
complex hyperquadric case \citep{jieJiaoHyperquadrics}, the expansion
of the retained lift suggests a triangular graph coordinate system.
There are, however, two essential differences. The bilinear form
\(\omega\) is alternating, so the graph matrices will be symmetric,
and the first replacement line need not coincide with the retained
line of the preceding layer. Accordingly, the two half-steps must
be distinguished before introducing the new graph basis.

\noindent\textbf{The canonical construction.}

We use the closing maps of Definition~\ref{def:reducibility-isotropy}
and the reducible mixed-pair characterization in
Lemma~\ref{lem:reducible-quaternionic}. All images in the following
construction are saturated; holomorphic and antiholomorphic
line subbundles are understood with respect to the induced
connections.

\begin{proposition}[Bahy-El-Dien--Wood construction]
\label{prop:construction-input}
Let \(\Phi:\mathbb S^2\to\HP^{n-1}\) be a nonconstant harmonic map
of finite isotropy order \(2s\). There is an integer \(\ell\) with
\begin{equation}\label{eq:admissible-range}
 1\le s\le n-1,\qquad
 0\le\ell\le n-s-1,\qquad q=s+\ell,
\end{equation}
and a unique sequence of harmonic maps
\[
 V_0,U_0,V_1,\ldots,U_{\ell-1},V_\ell:
 \mathbb S^2\longrightarrow\Gr_2(V)
\]
satisfying the following seven properties. If \(\ell=0\), the
sequence consists only of \(V_0\).
\begin{enumerate}
\item[(1)] The initial map is a quaternionic mixed pair:
\[
 V_0=f\oplus Jf,
\]
where \(f:\mathbb S^2\to\CP^{2n-1}\) is a horizontal
holomorphic map of finite symplectic class \(q\), as defined in
\eqref{eq:seed-class}. In particular, \(V_0\) has isotropy order
\(2q=2(s+\ell)\).

\item[(2)] The last quaternionic stage is the prescribed map:
\[
 V_\ell=\Phi.
\]
Thus the construction has \(\ell\) pairs of replacements, or
\(2\ell\) individual half-steps, from the mixed pair to the target.

\item[(3)] For \(j=0,\ldots,\ell-1\), the map \(U_j\) is
obtained from \(V_j\) by forward replacement along an
induced-holomorphic line subbundle \(\rho_j\subset V_j\) that
is not the image of the first \(\partial'\)-return map of
\(V_j\). Explicitly,
\begin{equation}\label{eq:tower-forward-replacement}
 U_j=(\rho_j^\perp\cap V_j)\oplus
       \operatorname{Im}\left(A'_{V_j}\big|_{\rho_j}\right).
\end{equation}
The line \(\rho_j^\perp\cap V_j\) is retained, while the selected
line \(\rho_j\) is replaced by its normal \(\partial\)-image.
The exclusion of the return line is part of the noncancelling
factorization.

\item[(4)] For \(j=0,\ldots,\ell-1\), the map \(V_{j+1}\)
is obtained from \(U_j\) by backward replacement along the unique
induced-antiholomorphic line subbundle, other than the image of its
first \(\partial''\)-return map, whose replacement is quaternionic.
Write this line as \(\gamma_j^\perp\cap U_j\), so that
\(\gamma_j\subset U_j\) is the retained induced-holomorphic line.
The quaternionic closure condition is
\[
 \operatorname{Im}\left(
 A''_{U_j}\big|_{\gamma_j^\perp\cap U_j}\right)
 \perp J(\gamma_j^\perp\cap U_j),
\]
and the replacement formula is
\begin{equation}\label{eq:tower-backward-replacement}
 V_{j+1}=\gamma_j\oplus\operatorname{Im}\left(
 A''_{U_j}\big|_{\gamma_j^\perp\cap U_j}\right).
\end{equation}
Equivalently, this is forward replacement in \(JU_j\) along
\(J(\gamma_j^\perp\cap U_j)\). This line is holomorphic for the
induced connection and differs from the image of the first
\(\partial'\)-return map of \(JU_j\); the same output is
\[
 V_{j+1}=J\gamma_j\oplus\operatorname{Im}\left(
 A'_{JU_j}\big|_{J(\gamma_j^\perp\cap U_j)}\right).
\]
Thus the second half-step has no new free parameter: quaternionic
closure and the non-return condition determine it uniquely.

\item[(5)] Every \(V_j\), for \(0\le j\le\ell\), is
quaternionic: \(JV_j=V_j\). Consequently these are harmonic maps
\(\mathbb S^2\to\HP^{n-1}\), not merely harmonic maps into the
complex Grassmannian.

\item[(6)] Every intermediate map \(U_j\), for
\(0\le j<\ell\), satisfies
\[
 G''(U_j)=JU_j.
\]
In particular, the normal image in
\eqref{eq:tower-backward-replacement} lies in \(JU_j\).
The closure condition in (4) identifies that image with
\(J\gamma_j\), and hence
\[
 V_{j+1}=\gamma_j\oplus J\gamma_j.
\]
The intermediate plane \(U_j\) itself need not be quaternionic.

\item[(7)] The isotropy orders of the quaternionic and intermediate
stages are, respectively,
\[
 2(q-j)\quad(0\le j\le\ell),\qquad
 2(q-j)-1\quad(0\le j<\ell).
\]
Each half-step lowers the isotropy order by one. In particular, the
initial order is \(2q\), the terminal order is \(2s\), and the
order drops by two from \(V_j\) to \(V_{j+1}\).
\end{enumerate}

Each pair has one free rational parameter, specifying the line
\(\rho_j\) in (3); the resulting noncancelling factorization is unique.
If all free data vanish, the stages are
\begin{equation}\label{eq:faithful-tower}
 \begin{aligned}
  V_j&=L_j\oplus JL_j,&&0\le j\le\ell,\\
  U_j&=L_{j+1}\oplus JL_j,&&0\le j<\ell.
 \end{aligned}
\end{equation}
Depth zero consists exactly of quaternionic mixed pairs. The positive
depth maps in this finite-isotropy construction are irreducible.
\end{proposition}

\begin{proof}
For the factorization we use \citet[Theorem~(4.7),
pp.~211--212]{bahy1991quaternionic}, in the notation
\(V_j=\phi_{2j}\), \(U_j=\phi_{2j+1}\).
Here the isotropy order is the first-return order of
Section~2(C) of that paper, which agrees with
\eqref{eq:isotropy-order}. Its Proposition~(3.2) gives the
even-order restriction and the bound \(s\le n-1\).
Lemma~(3.1), p.~205, identifies the forward and backward
return lines as orthogonal \(J\)-images of one another.
Proposition~(3.7) and Lemma~(3.9), pp.~207--208, identify
the finite-order reducible endpoint with a horizontal mixed
pair of class \(q\).

More precisely, Proposition~(4.5)(a) replaces the image of
the first forward return of an irreducible quaternionic
map of order \(2s\) and gives a complex two-plane of
order \(2s+1\) with \(G''(\phi^1)=J\phi^1\).
Proposition~(4.6)(a) then replaces the image of the first
backward return to give a quaternionic map of order \(2s+2\),
together with a distinguished holomorphic line in it.
Both operations are bijections onto the stated sets.
Their inverses, Proposition~(4.6)(b) followed by
Proposition~(4.5)(b), give (3)--(6). In particular the
second inverse is the unique non-return choice of
Lemma~(4.3) and Remark~(4.4). Iterating the two bijections
until the first reducible map gives the unique
factorization and the bound on \(\ell\).

The formulas in (4) follow from Proposition~(4.5)(b).
In the printed Theorem~(4.7)(iv), p.~212, the output of
the backward replacement should be
\(\phi_{2j+2}\), the orthogonality condition should be
against \(J\widehat\beta_j\), and the equivalent forward
replacement should use \(A'_{J\phi_{2j+1}}\).
These are precisely the two equivalent formulations
in Proposition~(4.5)(b) and give (4) above.

Reversing this order-increasing sequence gives
\[
 \operatorname{ord}(\phi_i)=2\ell+2s-i,\qquad 0\le i\le2\ell.
\]
This is the formula used in (7). The final \(+1\) in the
printed formula of Theorem~(4.7)(vii), p.~212, is inconsistent
with Theorem~(4.7)(i)--(ii) and with the order-increasing
argument on p.~211; the formula above follows directly from
Propositions~(4.5)--(4.6).

For the rational parametrization of the permitted first
selection, see Section~5(A), Theorem~(5.1) and
Algorithm~(5.2), pp.~212--215. In their notation \(A_j\)
spans the backward return line, \(JA_j/\norm{A_j}^2\)
spans the forward return line, and the permitted selected
frame is \(C_j=B_j+h_jJA_j/\norm{A_j}^2\), where
\(B_j\) is the meromorphic section in (5.3). The parameter
\(h_j\) of that algorithm is in its meromorphic gauge.
Our moment entries below are obtained instead by a
triangular graph change of coordinates. The second
selection is fixed by the quaternionic condition (5.7)--(5.9).
Finally, Example~(5.4)(iii), p.~216, gives the zero-parameter
sequence \(\phi_{2j}=L_j\oplus JL_j\) and its order
\(2(q-j)\); the corresponding first forward replacement
gives the intermediate plane in \eqref{eq:faithful-tower}.
\end{proof}

We identify the maps with their associated subbundles and call
\(V_j\) the quaternionic layers and \(U_j\) the intermediate complex
layers. Only \(V_0\) is required to be a quaternionic mixed pair;
the two lines in a general layer need not be holomorphic in the
trivial bundle. The target is \(V_\ell=\Phi\).

Throughout this section \(q=s+\ell\) denotes the seed class, whereas
\(q_i^j\) below denotes a coefficient of a local lift.
Terms with indices
outside their indicated ranges are zero. Since \(s\ge1\), we have
\(\ell<q\). Equation~\eqref{eq:short-window} therefore supplies all the
orthogonality relations between the Frenet vectors and their
\(J\)-images used below. We work on a common regular set, taking the
saturated extensions at exceptional points.

\begin{table}[H]
\centering\small
\caption{Notation retained throughout the argument.}
\label{tab:main-notation}
\begin{tabular}{@{}p{.32\linewidth}p{.62\linewidth}@{}}
\toprule
Object & Notation\\
\midrule
Seed and Frenet lines &
\(f_0,\ f_0^{(i)},\ f_i,\ L_i,\ E_k\)\\
Replacement layers &
\(V_j,\ U_j\)\\
Retained and selected lifts &
\(v_j,\ \widetilde v_j,\ u_j,\ \widetilde u_j\)\\
Deviations and coefficients &
\(x_j,\ y_j,\ p_i^j,\ q_i^j,\ \widetilde p_i^j,\ \widetilde q_i^j\)\\
Graph data &
\(S^j,\ R^j,\ w_i^j,\ W_j,\ Z_j\)\\
Jet coordinates &
\(A^j,\ h_{ik},\ \xi_k^j,\ g_i^j\)\\
Graded vectors &
\(\boldsymbol{\Sigma}_j,\ \boldsymbol{\Psi}_j\)\\
Raw norms &
\(P_j^{\mathrm{sq}},\ P_j^{\mathrm{rec}}\)\\
Saturated norms &
\(P_j^{\mathrm{sq,sat}},\ P_j^{\mathrm{rec,sat}}\)\\
Actual degrees &
\(D_j^{\mathrm{sq}},\ D_j^{\mathrm{rec}}\)\\
Mixed kernels &
\(\Lambda_j,\ B_j\)\\
Extrinsic Gram data &
\(\Omega_U\)\\
\bottomrule
\end{tabular}
\end{table}
Here \(\mathrm{sq}\) and \(\mathrm{rec}\) mean square and rectangular,
respectively. The table anticipates the notation defined below.
The superscript \(\mathrm{sat}\) always refers to independent saturation.

\subsection{Retained lines and deviations}\label{sec:deviation-structure}

We now pass from the bundle construction to local vector
representatives. For \(j\ge1\), the retained line at level \(j\) is
\(\gamma_{j-1}\) in Proposition~\ref{prop:construction-input}; at
level zero it is the seed line. Choose its monic local lift \(v_j\),
so \(v_0=f_0\) and the coefficient of \(f_j\) in \(v_j\) is one.
The highest positive Frenet component is generically nonzero and
there is no \(Jf_j\)-component. These assertions, and compatibility
of the normalization with both half-steps, will also follow from
the graph realization in Proposition~\ref{prop:actual-graph}.
In particular, monicity is a local normalization, not an
unramifiedness assumption.

In contrast to the real Grassmannian tower in
\citep{jieJiaoHyperquadrics}, the first replacement is made
along a line \(\rho_j\) which is not in general \(\mathbb C v_j\). In the affine
non-return chart, whose identification will be proved below,
write its lift as
\begin{equation}\label{eq:selected-lift}
 \widetilde v_j=v_j+x_jJv_j,\qquad \rho_j=\mathbb C \widetilde v_j
 \quad (0\le j<\ell).
\end{equation}
The selected section \(\widetilde v_j\) is induced-holomorphic, although \(v_j\)
itself need not be. Define the forward normal vector
\begin{equation}\label{eq:deviation-forward}
 \begin{aligned}
 u_j&=A'_{V_j}\widetilde v_j
      =\partial \widetilde v_j-(\partial\log\norm{\widetilde v_j}^2)\widetilde v_j-c_j J\widetilde v_j,\\
 c_j&=\frac{H(\partial \widetilde v_j,J\widetilde v_j)}{\norm{\widetilde v_j}^2}.
 \end{aligned}
\end{equation}
Indeed, \(\widetilde v_j\perp J\widetilde v_j\), their norms agree, and induced
holomorphicity of \(\widetilde v_j\) gives
\(H(\partial \widetilde v_j,\widetilde v_j)=\partial\norm{\widetilde v_j}^2\).
Thus \eqref{eq:deviation-forward} subtracts the two tangential
components. In particular, one must not replace it by the
single tangential subtraction for a holomorphic projective line.

The forward image has highest positive row \(f_{j+1}\), with
coefficient one, since projection onto \(V_j\) removes no such
row. The first replacement retains \(J\widetilde v_j\). The second
replacement retains a line in the resulting intermediate plane,
and its monic lift can therefore be written as
\begin{align}
 V_j&=\Span(v_j,Jv_j),&
 U_j&=\Span(u_j,J\widetilde v_j),\label{eq:deviation-layers}\\
 v_{j+1}&=u_j+y_jJ\widetilde v_j,&
 V_{j+1}&=\Span(v_{j+1},Jv_{j+1}).\label{eq:deviation-replacement}
\end{align}
Let \(\widetilde u_j\in U_j\) be the lift of the line
selected for the backward replacement, normalized so that
\(J\widetilde u_j\in JU_j\) has positive \(f_j\)-coefficient
one. The existence of this normalization will follow in
Proposition~\ref{prop:actual-graph}. With this convention,
\[
 A'_{JU_j}(J\widetilde u_j)=v_{j+1},
 \qquad A''_{U_j}\widetilde u_j=-Jv_{j+1}.
\]
The sign follows from \(J^2=-I\) and \eqref{eq:J-normal-forms}.
The noncancelling second half-step is the one for which the retained
line has nonzero forward component; the graph proof below identifies
it explicitly. Combining the two formulas gives the useful
two-half-step recurrence
\begin{equation}\label{eq:even-recurrence}
 v_{j+1}=\partial \widetilde v_j-(\partial\log\norm{\widetilde v_j}^2)\widetilde v_j+(y_j-c_j)J\widetilde v_j.
\end{equation}
Here \(x_j\) and \(y_j\) are smooth local deviation coefficients.
They are not two independent rational parameters: \(x_j\) specifies
the first selected line and \(y_j\) is determined by the second
half-step. The geometric graph realization below makes that dependence
explicit. All formulas for the two half-steps have \(j<\ell\);
the retained lift \(v_j\) is also defined at \(j=\ell\).

\begin{definition}\label{def:deviation}
A replacement pair is faithful if both of its half-steps coincide
with the corresponding Frenet replacements of the seed. A tower
is totally faithful if every pair is faithful; its zero-depth
version is the initial mixed pair.
\end{definition}

The totally faithful tower has \(x_j=y_j=0\) at every step.
Conversely, starting with \(v_0=f_0\), if \(x_j=y_j=0\) and
\(v_j=f_j\), then the short-window orthogonality and
\eqref{eq:frenet-equations} give
\(\widetilde v_j=f_j,\ c_j=0,\ u_j=v_{j+1}=f_{j+1}\).
Induction gives precisely \eqref{eq:faithful-tower}.
No faithfulness hypothesis is imposed on the actual tower.

\subsection{A new coordinate system}\label{sec:new-coordinates}

Write the retained lift in the Frenet window as
\begin{equation}\label{eq:v-expansion}
 v_j=\sum_{i=0}^{j}p_i^j f_i+
       \sum_{i=0}^{j-1}q_i^j Jf_i,\qquad
 p_j^j=1,\quad q_j^j=0.
\end{equation}
For \(j=0\), \(p_0^0=1,\ q_0^0=0\). We use
\begin{equation}\label{eq:chosen-coefficients}
 \widetilde p_i^j=p_i^j-x_j\overline{q_i^j},\qquad
 \widetilde q_i^j=q_i^j+x_j\overline{p_i^j}
\end{equation}
for the coefficients of \(\widetilde v_j\) in the same window. The minus sign
in \(\widetilde p_i^j\) is a consequence of \(J^2=-I\); in particular
\(\widetilde p_j^j=1,\ \widetilde q_j^j=x_j\).

\begin{lemma}[Coefficient recurrence for replacement layers]
\label{lem:coefficient-recurrence}
For \(0\le j<\ell\), the coefficients of the next retained lift are
\begin{align}
 p_i^{j+1}
 &=\partial \widetilde p_i^j+\left(\partial\log\frac{\norm{f_i}^2}{\norm{\widetilde v_j}^2}\right)\widetilde p_i^j+\widetilde p_{i-1}^j
       -(y_j-c_j)\overline{\widetilde q_i^j},
       \label{eq:p-recurrence}\\
 q_i^{j+1}
 &=\partial \widetilde q_i^j-(\partial\log\norm{\widetilde v_j}^2)\widetilde q_i^j-\lambda_i \widetilde q_{i+1}^j
       +(y_j-c_j)\overline{\widetilde p_i^j}.
       \label{eq:q-recurrence}
\end{align}
The coefficients of \(u_j\) are given by the same right-hand sides
with \(y_j=0\). In particular,
\(p_{j+1}^{j+1}=1,\ q_{j+1}^{j+1}=0\).
\end{lemma}

\begin{proof}
Substitute \eqref{eq:chosen-coefficients} in
\eqref{eq:even-recurrence}. By the Frenet equations,
\[
 \partial(\widetilde p_i^j f_i)
  =(\partial \widetilde p_i^j+(\partial\log\norm{f_i}^2)\widetilde p_i^j)f_i+\widetilde p_i^jf_{i+1},\qquad
 \partial(Jf_i)=-\lambda_{i-1}Jf_{i-1}.
\]
The positive component of \(J\widetilde v_j\) is
\(-\sum_i\overline{\widetilde q_i^j}f_i\), whereas its \(J\)-component is
\(\sum_i\overline{\widetilde p_i^j}Jf_i\). Collecting the coefficient of
\(f_i\) gives \eqref{eq:p-recurrence}; collecting that of \(Jf_i\)
gives \eqref{eq:q-recurrence}. The only contribution to
\(f_{j+1}\) is \(\widetilde p_j^j=1\), and none contributes to \(Jf_{j+1}\).
\end{proof}

Although the coefficient recurrence is triangular in the highest
Frenet row, it mixes the \(f_i\)- and \(Jf_i\)-components.
Following the graph construction for the complex hyperquadric
in \citep{jieJiaoHyperquadrics}, we introduce a basis with
prescribed positive components to absorb the second set of coefficients.
There is one important difference: the bilinear form is alternating.
For vectors of the form
\[
 w_i=f_i+\sum_k\frac{S_{ik}}{\norm{f_k}^2}Jf_k
\]
the short-window orthogonality gives
\(\omega(w_i,w_k)=S_{ik}-S_{ki}\).
Thus the graph is isotropic when its matrix is symmetric.

We shall use a single family \(S^j\) of symmetric square matrices,
one for each selected line \(\widetilde v_j\), \(j<\ell\).
The actual quaternionic layer \(V_j\) is determined by a
rectangular block of this family. At the terminal layer only the rectangle is needed.
An auxiliary row suffices for the retained lift \(v_j\).

\begin{definition}[Symmetric graph matrices and graph basis]
\label{def:S-and-w}
Let \(S^{-1}\) denote the empty matrix. For \(0\le j\le\ell\),
use the preceding square \(S^{j-1}\) and put
\begin{equation}\label{eq:S-definition}
 \begin{gathered}
 t_i^j=\norm{f_i}^2q_i^j-\sum_{k=0}^{j-1}p_k^j S_{ki}^{j-1},
                 \quad 0\le i<j,\\
 t^j=(t_0^j,\ldots,t_{j-1}^j)^{\transp},\qquad
 R^j=\left(\,S^{j-1}\ \middle|\ t^j\,\right).
 \end{gathered}
\end{equation}
In particular \(R^0\) is the empty \(0\)-by-\(1\) rectangle.
Define the actual graph rows by
\begin{equation}\label{eq:w-definition}
 w_i^j=f_i+\sum_{k=0}^j\frac{R_{ik}^j}{\norm{f_k}^2}Jf_k,
 \quad 0\le i<j,\qquad
 W_j=\Span(w_0^j,\ldots,w_{j-1}^j).
\end{equation}
Here \(W_0=0\). When \(j<\ell\), use the coefficients of \(\widetilde v_j\)
from \eqref{eq:chosen-coefficients} to define
\begin{equation}\label{eq:selected-diagonal}
 \kappa_j=\norm{f_j}^2\widetilde q_j^j-\sum_{k<j}\widetilde p_k^jt_k^j,\qquad
 S^j=
 \begin{pmatrix}
 S^{j-1}&t^j\\
 (t^j)^{\transp}&\kappa_j
 \end{pmatrix}.
\end{equation}
Thus \(S^0=(\norm{f_0}^2x_0)\) if \(\ell>0\).
The last selected row and the selected graph are
\begin{equation}\label{eq:selected-graph-basis}
 w_j^j=f_j+\sum_{k<j}\frac{t_k^j}{\norm{f_k}^2}Jf_k
                      +\frac{\kappa_j}{\norm{f_j}^2}Jf_j,\qquad
 Z_j=W_j+\mathbb C w_j^j.
\end{equation}
The notation \(R^j\) is just the first \(j\) rows of \(S^j\)
when \(j<\ell\); it does not introduce new matrix parameters.
At \(j=\ell\) only \(R^\ell\) is defined.
\end{definition}

To express the retained vector in the new coordinates, set
\begin{equation}\label{eq:retained-auxiliary-row}
 \widehat w_j^j=f_j+\sum_{k<j}\frac{t_k^j}{\norm{f_k}^2}Jf_k
                   -\frac{\sum_{k<j}p_k^jt_k^j}{\norm{f_j}^2}Jf_j .
\end{equation}
In particular \(\widehat w_0^0=f_0\).
The definition of \(t_i^j\) is forced by the \(Jf_i\)-coefficient
of the desired expansion
\begin{equation}\label{eq:v-in-w}
 v_j=\widehat w_j^j+\sum_{i<j}p_i^j w_i^j.
\end{equation}
Equivalently,
\begin{equation}\label{eq:t-pairing}
 t_i^j=\omega(v_j,w_i^{j-1}),\qquad 0\le i<j.
\end{equation}
The last coefficient of the auxiliary row is forced by
\(q_j^j=0\). In contrast to the skew graph of
\citep{jieJiaoHyperquadrics}, the selected corner
\(\kappa_j\) need not vanish: it records the
next free selection. The differential identities and the
minor gradings use the selected square and the actual rectangle,
not the auxiliary retained row.

\begin{lemma}[Algebraic properties of the graph basis]
\label{lem:graph-properties}
The matrices \(S^j\) are symmetric, and
\begin{equation}\label{eq:w-update}
 w_i^j=w_i^{j-1}+\frac{t_i^j}{\norm{f_j}^2}Jf_j,\quad i<j.
\end{equation}
The expansion \eqref{eq:v-in-w} holds, and
\(W_j\perp JW_j\), \(v_j\perp JW_j\).
For \(j<\ell\), the selected graph \(Z_j\) is isotropic
for \(\omega\), and
\begin{equation}\label{eq:graph-decomposition}
 (E_{j+1}\oplus JE_{j+1})=Z_j\oplus_H JZ_j .
\end{equation}
Here \(\oplus_H\) denotes Hermitian-orthogonal direct sum.
\end{lemma}

\begin{proof}
Symmetry follows from the block definition.
Equation \eqref{eq:w-update} follows from the first \(j\) rows
of the new array. By their prescribed positive components,
the graph rows are independent. The pairing formula preceding
Definition~\ref{def:S-and-w} gives isotropy of both the rectangle
and the selected square, and dimension gives
\eqref{eq:graph-decomposition}.
For \(i<j\), the \(Jf_i\)-coefficient of the right-hand side
of \eqref{eq:v-in-w} is
\[
 \frac{t_i^j+\sum_{k<j}p_k^j S_{ki}^{j-1}}{\norm{f_i}^2}=q_i^j.
\]
The \(Jf_j\)-coefficient is zero by \eqref{eq:retained-auxiliary-row},
and the positive components are the stated ones.
The same pairing calculation gives
\(\omega(\widehat w_j^j,w_i^j)=0\), \(i<j\);
hence \(v_j\perp JW_j\).
\end{proof}

This lemma uses only the local coefficients.
We first define the corresponding jet coordinates algebraically.
We will then justify the monic normalization and identify the
graph with the actual geometric tower, before establishing
the differential equations in either coordinate system.

\subsection{Jet coordinates of the graph}
\label{sec:symmetric-moments}

The matrices \(S^j\) and \(R^j\) have so far been defined
from the smooth Frenet coefficients of the actual replacement
tower. We introduce their jet coordinates by a change of basis.

For an integer \(j\ge0\), put \([j]=\{0,\ldots,j-1\}\),
with \([0]=\varnothing\). For row and column index sets \(I,K\),
write \(h_{I,K}=(h_{ik})_{i\in I,k\in K}\), ordered increasingly.
Let \(A^j\) be the lower
unitriangular matrix such that
\[
 (f_0,\ldots,f_j)^{\transp}
       =A^j(f_0,\ldots,f_0^{(j)})^{\transp}.
\]

\begin{definition}[Jet moment matrices]\label{def:symmetric-moments}
For \(j<\ell\) and \(1\le j\le\ell\), respectively, define
\begin{equation}\label{eq:moment-definition}
 \begin{aligned}
 h_{[j+1],[j+1]}&=(A^j)^{-1} S^j(A^j)^{-\transp},\\
 h_{[j],[j+1]}&=(A^{j-1})^{-1} R^j(A^j)^{-\transp}.
 \end{aligned}
\end{equation}
Here \(A^{-\transp}=(A^{\transp})^{-1}\).
The entries \(h_{ik}\) are defined by these two formulas, with the depth omitted.
The symmetry and nesting of the entries are algebraic
consequences of the definitions of \(S^j,R^j\) and of the
lower triangular frame changes. In particular,
\[
 h_{[j+1],[j+1]}=
 \begin{pmatrix}
 h_{[j],[j+1]}\\ h_{j0}\ \cdots\ h_{jj}
 \end{pmatrix}
 \quad (1\le j<\ell),
\]
and the leading \(j\)-square of \(h_{[j],[j+1]}\)
is \(h_{[j],[j]}\). Thus there is one compatible symmetric
array \(h=(h_{ik})\), \(0\le i,k\le\ell\), with the terminal
corner \(h_{\ell\ell}\) unspecified. For \(\ell=0\) the
array is empty.
\end{definition}

Indeed, the leading block of \(A^j\) is \(A^{j-1}\).
Left multiplication by \((A^j)^{-1}\) on the first \(j\)
rows uses only those rows, and taking the first \(j\)
columns after right multiplication by \((A^j)^{-\transp}\)
uses only the first \(j\) columns. Symmetry follows by
transposition of the square formula. We will also use the
inverse relations
\begin{equation}\label{eq:moment-graph-transform}
 \begin{aligned}
 S^j&=A^j h_{[j+1],[j+1]}(A^j)^{\transp},&& j<\ell,\\
 R^j&=A^{j-1}h_{[j],[j+1]}(A^j)^{\transp},
                                      &&1\le j\le\ell .
 \end{aligned}
\end{equation}

Set \(G^{[j+1]}=(H(f_0^{(i)},f_0^{(k)}))_{0\le i,k\le j}\).
The \(J\)-antidual frame of the jet prefix is
\begin{equation}\label{eq:antidual}
 \xi_k^j=\sum_{r=0}^j(G^{[j+1]})^{-1}_{rk}Jf_0^{(r)},\qquad
 H(\xi_k^j,Jf_0^{(i)})=\delta_{ki}.
\end{equation}
The inverse indices use the linear-first convention for \(H\).
Equivalently,
\(\xi_k^j=\sum_r A^j_{rk}Jf_r/\norm{f_r}^2\); in particular
\(\xi_j^j=Jf_j/\norm{f_j}^2\).
Define the jet graph rows by
\begin{equation}\label{eq:jet-graph}
 g_i^j=f_0^{(i)}+\sum_{k=0}^j h_{ik}\xi_k^j,\qquad 0\le i<j.
\end{equation}
When \(j<\ell\) the same formula with \(i=j\) defines the
last selected row \(g_j^j\).
By \eqref{eq:moment-graph-transform}, these rows are
related to the Frenet graph basis by
\[
 (w_0^j,\ldots,w_{j-1}^j)^{\transp}
       =A^{j-1}(g_0^j,\ldots,g_{j-1}^j)^{\transp},
\]
and the analogous identity with \(A^j\) holds for the full
selected square. The differential equations for these coordinates follow from
the graph identities below.

\subsection{Actual graph realization}
\label{sec:actual-graph-realization}

We now establish the geometric meaning of the graph
defined from the retained and selected coefficients.
The following argument uses only the two actual replacements,
the short-window orthogonality, and the non-return condition
in Proposition~\ref{prop:construction-input}.

\begin{lemma}[Leading Frenet component and the first return]
\label{lem:leading-return}
Let \(P\) be a harmonic bundle, and let \(\mathcal D\perp P\)
be a smooth subbundle on the regular set. Suppose that
\[
 \partial\mathcal D\subset\mathcal D+L_{a+1},\qquad
 \partial P\subset P+\mathcal D+L_{a+1},
\]
and that one forward normal derivative from \(P\) has
nonzero \(f_{a+1}\)-coefficient modulo \(\mathcal D\).
Assume that \(f_{a+1},\ldots,f_b\) are successively independent
modulo \(\mathcal D\), that \(L_i\perp P\) for \(a<i<b\),
and that \(\operatorname{pr}_P f_b\not\equiv0\).
Then the first nonorthogonal forward Gauss bundle occurs
at step \(b-a\) (isotropy order \(b-a-1\)). The saturated
first closing image is the extension of
\(\mathbb C\operatorname{pr}_P f_b\) from the regular set.
\end{lemma}

\begin{proof}
Put \(\mathcal D_k=\mathcal D+\Span(f_{a+1},\ldots,f_{a+k})\).
By the Frenet equations \(\partial\mathcal D_k\subset
\mathcal D_{k+1}\). The normal projection in a Gauss transform
subtracts only vectors of its source bundle. Inductively the
\(k\)-th forward Gauss bundle lies in \(\mathcal D_k\),
and hence is orthogonal to \(P\) for \(k<b-a\).
Starting with a normal derivative with nonzero leading
coefficient, its successive forward normal derivatives have
nonzero coefficients of \(f_{a+k}\): differentiation produces
that next row with coefficient equal to the preceding highest
coefficient, and projection onto the preceding Gauss bundle
cannot remove it. This argument applies to the composition
of the forward forms, not just to their image spaces.
At \(k=b-a\), projection to \(P\) kills all the preceding
rows and \(\mathcal D\) but not \(f_b\). The closing map
therefore has the stated nonzero line as its image.
\end{proof}

\begin{proposition}[Actual graph realization]
\label{prop:actual-graph}
Fix an actual tower of depth \(0\le\ell<q\) as in
Proposition~\ref{prop:construction-input}.
The monic lifts in \eqref{eq:selected-lift}--\eqref{eq:v-expansion}
exist on the common regular set. The matrices of
Definition~\ref{def:S-and-w} satisfy
\begin{equation}\label{eq:graph-plane}
 \begin{gathered}
 W_j=\Span(w_0^j,\ldots,w_{j-1}^j)
     =\Span(g_0^j,\ldots,g_{j-1}^j),\\
 V_j=(E_{j+1}\oplus JE_{j+1})\ominus(W_j\oplus JW_j).
 \end{gathered}
\end{equation}
Moreover,
\begin{equation}\label{eq:orthogonality-v-w}
 H(v_j,w_i^j)=0\ (i<j),\qquad
 H(v_j,\widehat w_j^j)=\norm{v_j}^2.
\end{equation}
For \(j<\ell\), \(Z_j=W_j\oplus_H\mathbb C \widetilde v_j\);
in particular \(\widetilde v_j=\sum_{i=0}^j\widetilde p_i^j w_i^j\), and it
is the monic orthogonal remainder of the appended jet
row \(g_j^j\) modulo \(W_j\).
The graph bundles have the derivative inclusions
\begin{equation}\label{eq:graph-derivatives}
 \begin{gathered}
 W_j\perp JW_j,\qquad
 \bar\partial W_j\subset W_j+\mathbb C Jf_{j+1},\\
 \partial W_j\subset W_j+V_j .
 \end{gathered}
\end{equation}
The backward inclusion also holds for \(Z_j\) in place
of \(W_j\).
\end{proposition}

\begin{proof}
We prove the statement by induction using the given
geometric tower. At \(j=0\), \(W_0=0\),
\(V_0=\Span(f_0,Jf_0)\) and \(v_0=f_0\).
Suppose that the graph realization, retained normalization
and the three inclusions for \(W_j\) have been established.
Assume \(j<\ell\). All Frenet coefficient calculations
are on the regular set; the extension of the bundles
is treated at the end of the proof.

\smallskip
\noindent\emph{Claim 1. The first return line and selected graph.}
By \eqref{eq:graph-derivatives} and its \(J\)-conjugate,
\[
 \partial(JW_j)\subset JW_j+L_{j+1},\qquad
 \partial V_j\subset V_j+JW_j+L_{j+1}.
\]
In fact, \(\partial V_j\subset (E_{j+1}\oplus JE_{j+1})+L_{j+1}\) follows
from the Frenet support, and differentiation of its
orthogonality to \(W_j\) excludes the \(W_j\)-component.
The normal derivative of \(v_j\) has leading
\(f_{j+1}\)-coefficient one. All the lines
\(L_{j+1},\ldots,L_{2q-j}\) are orthogonal to \((E_{j+1}\oplus JE_{j+1})\).
At the next index \(b=2q-j+1\), the positive
Frenet components of \(v_j\) are orthogonal to \(f_b\),
and all its negative components have indices \(i<j\),
so \(b+i\le2q\). In \(Jv_j\) the \(Jf_j\)-coefficient
is one, and the other pairings with \(f_b\) vanish for
the same reason. Thus
\[
 H(f_b,v_j)=0,\qquad
 H(f_b,Jv_j)=\omega(f_b,f_j)\not\equiv0.
\]
In particular,
\(\operatorname{pr}_{V_j}f_b\) spans \(\mathbb C Jv_j\)
away from the zeros of the middle pairing.
Apply Lemma~\ref{lem:leading-return} with
\(P=V_j\), \(\mathcal D=JW_j\), \(a=j\) and this \(b\).
The earlier Frenet lines are mutually orthogonal
and orthogonal to the whole old window, hence independent
modulo \(\mathcal D\). The nonzero projection of \(f_b\)
onto \(V_j\) makes it independent of their span modulo
\(\mathcal D\) as well. The lemma gives the first return
at step \(2(q-j)+1\), with saturated image equal to the
line of \(Jv_j\) on the regular set.

The actual selected line \(\rho_j\) differs from this
line by the non-return condition. It has a unique monic
representative \(\widetilde v_j=v_j+x_jJv_j\), away from isolated
failures of that chart. Its positive \(f_j\)-coefficient
is one. Because \(\widetilde v_j\) is a section of the induced-holomorphic
line \(\rho_j\), its projected backward derivative in
\(V_j\) lies in \(\mathbb C \widetilde v_j\).
The backward derivative of a section of \(V_j\) belongs
to \((E_{j+1}\oplus JE_{j+1})+\mathbb C Jf_{j+1}\), and has zero component
in \(JW_j\) by the displayed inclusion for \(\partial(JW_j)\).
Hence
\[
 \bar\partial \widetilde v_j\in W_j+\mathbb C \widetilde v_j+\mathbb C Jf_{j+1}.
\]
The coefficient of \(f_j\) in \(\bar\partial \widetilde v_j\) is zero,
because the leading positive coefficient of \(\widetilde v_j\) is
constant and the backward Frenet derivative lowers the
positive index. Neither \(W_j\) nor \(Jf_{j+1}\) has
such a coefficient. It follows that \(\widetilde v_j\) is itself an
induced-holomorphic frame of \(\rho_j\) in \(V_j\).

Put \(Z=W_j\oplus_H\mathbb C \widetilde v_j\).
It is isotropic, since \(W_j\) is isotropic,
\(\widetilde v_j\in V_j\), and \(V_j\perp JW_j\).
Indeed, the projections of the rows of \(W_j\) are
\(f_0,\ldots,f_{j-1}\), while the projection of
\(\widetilde v_j\) has \(f_j\)-coefficient one.
These form a basis of \(E_{j+1}\), proving that the
positive projection of \(Z\) is an isomorphism.
Subtracting \(\sum_{i<j}\widetilde p_i^j w_i^j\)
from \(\widetilde v_j\) gives the unique last row
with positive component \(f_j\).
The vanishing of its symplectic pairing with \(w_i^j\)
fixes its \(Jf_i\)-coefficient as
\(t_i^j/\norm{f_i}^2\) for \(i<j\).
Its \(Jf_j\)-coefficient is exactly
\(\kappa_j/\norm{f_j}^2\) by
\eqref{eq:selected-diagonal}. Thus \(Z=Z_j\) in the
coefficient construction, and
\(\widetilde v_j=\sum_i \widetilde p_i^j w_i^j\).
The backward inclusion just proved for \(\widetilde v_j\), together
with that of \(W_j\), gives
\[
 \bar\partial Z_j\subset Z_j+\mathbb C Jf_{j+1}.
\]

Set \(u_j=A'_{V_j}\widetilde v_j\).
It has leading \(f_{j+1}\)-coefficient one and no
\(Jf_{j+1}\)-component. Moreover \(u_j\perp Z_j\):
it is orthogonal to \(\widetilde v_j\) by normal projection, and to
\(W_j\) by the backward inclusion for \(W_j\).
Thus \(u_j\in JZ_j+L_{j+1}\).
Since \(u_j\perp V_j\) and \(JV_j=V_j\), also
\(Ju_j\perp V_j\). Applying \(J\) to the preceding
inclusion gives \(Ju_j\in Z_j+JL_{j+1}\).
The \(Z_j\)-component is orthogonal to \(\widetilde v_j\)
and hence belongs to \(W_j\). Therefore
\begin{equation}\label{eq:intermediate-leading-negative}
 Ju_j-Jf_{j+1}\in W_j .
\end{equation}
In particular \(Ju_j\) has zero positive \(f_j\)-coefficient.
The first replacement gives
\[
 U_j=\Span(J\widetilde v_j,u_j),\qquad P:=JU_j=\Span(\widetilde v_j,Ju_j).
\]
As \(V_j\) is harmonic and \(\widetilde v_j\) is induced-holomorphic,
the normal section \(u_j\) is induced-holomorphic in
\(V_j^\perp\) by Lemma~\ref{lem:harmonic-forms}.
Consequently \(\bar\partial u_j\in V_j\).

\smallskip
\noindent\emph{Claim 2. The second return line and the next retained lift.}
Put
\[
 B=Z_j+\mathbb C Jf_{j+1},\qquad M=B\ominus P.
\]
The bundle \(B\) is isotropic, \(P\subset B\), and
\(U_j\perp B\). These facts follow from the support of
\(u_j,Ju_j\), the isotropy of \(Z_j\), and short-window
orthogonality. We have the orthogonal decomposition
\begin{equation}\label{eq:intermediate-complement}
 (E_{j+2}\oplus JE_{j+2})=M\oplus_H P\oplus_H JZ_j\oplus_H L_{j+1},
 \qquad P=B\ominus M.
\end{equation}
We describe \(M\) explicitly. A vector of \(B\) has the
form \(a+cJf_{j+1}\), \(a\in Z_j\).
Orthogonality to \(\widetilde v_j\) means \(a\in W_j\).
Since \(H(Jf_{j+1},Ju_j)=\norm{f_{j+1}}^2\), the additional
orthogonality to \(Ju_j\) is equivalent to
\[
 c=-\frac{H(a,Ju_j)}{\norm{f_{j+1}}^2}.
\]
Consequently the projection of \(M\) to the old window
is bijective onto \(W_j\), with inverse
\[
 a\longmapsto a-
 \frac{H(a,Ju_j)}{\norm{f_{j+1}}^2}Jf_{j+1}.
\]

We identify the second excluded return line without
using the next graph. The backward inclusion for \(Z_j\)
gives \(\partial(JZ_j)\subset JZ_j+L_{j+1}\).
Also \(\partial \widetilde v_j\in P+JZ_j+L_{j+1}\), and
\(\partial(Ju_j)=J\bar\partial u_j\in V_j\subset P+JZ_j\).
Hence
\[
 \partial P\subset P+JZ_j+L_{j+1}.
\]
The forward normal derivative of \(\widetilde v_j\) in \(P\) has
leading \(f_{j+1}\)-coefficient one. The lines
\(L_{j+1},\ldots,L_{2q-j-1}\) are orthogonal to \(P\)
and \(JZ_j\). For \(b=2q-j\), one has \(b>j+1\) and \(b+j=2q\).
Thus \(f_b\perp Z_j\) and \(f_b\perp JZ_j\).
By \eqref{eq:intermediate-leading-negative},
\[
 H(f_b,\widetilde v_j)=0,\qquad
 H(f_b,Ju_j)=H(f_b,Jf_{j+1})
              =\omega(f_b,f_{j+1})\not\equiv0 .
\]
Here \(b+j+1=2q+1\), so the last assertion is precisely
the first nonzero anti-diagonal in \eqref{eq:short-window}.
For \(j+1\le i<b\), the inequalities \(i+j+1\le2q\)
and \(i>j\) give orthogonality of \(L_i\) to \(P\) and
\(JZ_j\). The lines \(L_{j+1},\ldots,L_b\) are mutually
orthogonal and orthogonal to \(JZ_j\), so they are
independent modulo \(JZ_j\).
The two generators \(\widetilde v_j,Ju_j\) of \(P\) are
orthogonal, since \(Ju_j\perp V_j\). In particular
\[
 \operatorname{pr}_P f_b=
 \frac{\omega(f_b,f_{j+1})}{\norm{u_j}^2}Ju_j .
\]
Lemma~\ref{lem:leading-return}, with \(a=j\),
\(b=2q-j\) and \(\mathcal D=JZ_j\), gives the first
return at step \(2(q-j)\). Its image is the line
\(\mathbb C Ju_j=\mathbb C\operatorname{pr}_P Jf_{j+1}\).
By \eqref{eq:intermediate-leading-negative} this is
exactly the kernel of the positive \(f_j\)-coefficient
on \(P\).

Let \(J\widetilde u_j\) be the monic representative of the
actual second selected line in \(P=JU_j\). The non-return
condition and \eqref{eq:intermediate-leading-negative}
show that \(J\widetilde u_j-\widetilde v_j\) is a
section of \(\mathbb C Ju_j\).
Its perpendicular line cannot have zero
\(Jf_{j+1}\)-coefficient, since the kernel of this
coefficient on \(P\) is \(\mathbb C\widetilde v_j\),
which is not perpendicular to \(J\widetilde u_j\).
Thus the retained line in \(U_j\) has a unique monic
lift, and the closure condition gives
\[
 \mathbb C Jv_{j+1}=P\ominus\mathbb C J\widetilde u_j,\qquad
 v_{j+1}=u_j+y_jJ\widetilde v_j,\qquad
 V_{j+1}=\Span(v_{j+1},Jv_{j+1}).
\]
The highest coefficients of \(v_{j+1}\) at \(f_{j+1}\)
and \(Jf_{j+1}\) are one and zero.
Moreover, \(\partial(Ju_j)\in V_j\), and differentiation
of \(\widetilde v_j\) gives \(f_{j+1}\) with coefficient
one. The projection onto \(P\subset B\) subtracts no
\(f_{j+1}\)-component. Hence
\(A'_P(J\widetilde u_j)\) has leading coefficient one.
By quaternionic closure its image lies in
\(\mathbb C v_{j+1}\), proving the precise normalization
\(A'_P(J\widetilde u_j)=v_{j+1}\) used in
\eqref{eq:deviation-replacement}. 
\smallskip
\noindent\emph{Claim 3. Identification of the next graph.}

Define \(\mathcal W=M\oplus_H\mathbb C J\widetilde u_j\).
It is a rank \(j+1\) subbundle of the isotropic bundle \(B\),
orthogonal to \(v_{j+1},Jv_{j+1}\): it is orthogonal to \(U_j\)
and to \(Jv_{j+1}\) by construction. Equivalently, \(\mathcal W=B\ominus\mathbb C Jv_{j+1}\).
Since \(Jv_{j+1}\) has \(Jf_{j+1}\)-coefficient one,
each vector \(a\in Z_j\) has a unique lift to \(\mathcal W\)
with that old-window component, namely
\[
 a-\frac{H(a,Jv_{j+1})}{\norm{f_{j+1}}^2}Jf_{j+1}.
\]
Taking \(a=w_i^j\) for \(0\le i\le j\) produces the
basis
\[
 \check w_i=w_i^j+\frac{c_i}{\norm{f_{j+1}}^2}Jf_{j+1},
 \qquad
 c_i=-H(w_i^j,Jv_{j+1})
     =\omega(v_{j+1},w_i^j).
\]
In particular,
\[
 \begin{aligned}
 \omega(v_{j+1},\check w_i)
 &=\omega(v_{j+1},w_i^j)-c_i=0,\\
 c_i&=\norm{f_i}^2q_i^{j+1}
        -\sum_{k=0}^j p_k^{j+1}S_{ki}^j
       =t_i^{j+1}.
 \end{aligned}
\]
The first equality uses
\(\omega(v_{j+1},Jf_{j+1})=-\norm{f_{j+1}}^2\);
the second line is the pairing in \eqref{eq:t-pairing}
expanded in the orthogonal Frenet window. Thus every
row is exactly \(w_i^{j+1}\) in
\eqref{eq:w-definition}, proving \(\mathcal W=W_{j+1}\).
The old square \(S^j\) is unchanged in these rows.
The isotropy of \(B\) gives \(W_{j+1}\perp JW_{j+1}\).
Since \(V_{j+1}\) is \(J\)-invariant and orthogonal to
\(W_{j+1}\), it is orthogonal to \(JW_{j+1}\) as well.
The orthogonal sum of these three bundles has rank
\((j+1)+(j+1)+2=2(j+2)\), equal to the rank of the new
window. This is \eqref{eq:graph-plane} at \(j+1\).
The expression for the second deviation is also immediate:
\begin{equation}\label{eq:second-deviation}
 y_j=-\frac{\omega(u_j,g_j^{j+1})}
                 {\omega(J\widetilde v_j,g_j^{j+1})}
     =-\frac{\omega(u_j,g_j^{j+1})}{\norm{\widetilde v_j}^2}.
\end{equation}
Here the projection of the last jet row \(g_j^{j+1}\)
to \((E_{j+1}\oplus JE_{j+1})\) is \(g_j^j\) by the compatible triangular
frame change, and \(\omega(J\widetilde v_j,g_j^j)=H(g_j^j,\widetilde v_j)=\norm{\widetilde v_j}^2\).
This uses only the algebraic nesting of the moment
matrices, not a moment differential equation.

\smallskip
\noindent\emph{Claim 4. Derivative inclusions at the next layer.}
It remains to verify the two differential properties for
the actual next graph. The backward inclusion for \(Z_j\)
and the Frenet equations give
\[
 \bar\partial B\subset B+\mathbb C Jf_{j+2}.
\]
Inside \(B\) the orthogonal complement of \(W_{j+1}\)
is \(\mathbb C Jv_{j+1}\). Since \(J\widetilde u_j\) is an
induced-holomorphic line in \(P\),
\(H(\partial(Jv_{j+1}),J\widetilde u_j)=0\). By
\(\partial P\subset P+JZ_j+L_{j+1}\), the same
derivative is orthogonal to \(M\).
Differentiating the orthogonality to \(Jv_{j+1}\) thus yields
\[
 \bar\partial W_{j+1}
       \subset W_{j+1}+\mathbb C Jf_{j+2}.
\]

For the forward inclusion, it suffices to prove that
\(\omega(\partial W_{j+1},W_{j+1})=0\), since
\(\partial W_{j+1}\subset (E_{j+2}\oplus JE_{j+2})\) by Frenet support.
The rows \(\check w_i\) with \(i<j\) span \(M\).
Indeed, the lift to \(M\) has the
same projection to \(W_j\) as \(\check w_i\) and
belongs to \(\mathcal W\); uniqueness of the lift in
Claim~3 identifies these vectors.
The old contact condition
\(\omega(\partial w_i^j,w_k^j)=0\) holds for \(i,k<j\)
by the induction hypothesis. Moreover,
\[
 \omega(\partial w_i^j,Jf_{j+1})=0,\qquad
 \omega(\partial(Jf_{j+1}),w_k^j)=0
                         \quad(i,k<j).
\]
The first follows from \(\partial w_i^j\in W_j+V_j\);
the second from
\(\partial(Jf_{j+1})=-\lambda_j Jf_j\) and the
positive component \(f_k\) of \(w_k^j\).
Also \(\omega(\partial(Jf_{j+1}),Jf_{j+1})=0\).
To see explicitly that the old rows retain contact, put
\(a_i=c_i/\norm{f_{j+1}}^2\) in this calculation.
Then
\[
 \begin{aligned}
 \omega(\partial\check w_i,\check w_k)
 &=\omega(\partial w_i^j,w_k^j)
   +a_k\omega(\partial w_i^j,Jf_{j+1})\\
 &\quad+a_i\omega(\partial(Jf_{j+1}),w_k^j)
   +a_i a_k\omega(\partial(Jf_{j+1}),Jf_{j+1})\\
 &\quad+(\partial a_i)\omega(Jf_{j+1},\check w_k)
 =0 \qquad(i,k<j).
 \end{aligned}
\]
The last pairing vanishes by the isotropy of \(B\).
It follows that \(\omega(\partial M,M)=0\).

For the new direction \(J\widetilde u_j\),
Claim~2 gives
\(\partial(J\widetilde u_j)\in P+\mathbb C v_{j+1}\).
For any section \(b\) of \(W_{j+1}\), both contributions
pair to zero with \(b\): \(P\subset B\) and \(B\) is
isotropic, while \(\omega(v_{j+1},b)=0\) by Claim~3.
In particular the mixed pairings with differentiated
\(J\widetilde u_j\) and its self-pairing vanish.
For a section \(a\) of \(M\), differentiation of
\(\omega(a,J\widetilde u_j)=0\) gives
\[
 \omega(\partial a,J\widetilde u_j)
 =-\omega(a,\partial(J\widetilde u_j))=0 .
\]
These exhaust the contact pairings for
\(W_{j+1}=M\oplus_H\mathbb C J\widetilde u_j\).
The derivative has support in the new window and
is orthogonal to \(JW_{j+1}\). Claim~3 then yields
\(\partial W_{j+1}\subset W_{j+1}+V_{j+1}\).
This completes the induction.

Finally the algebraic expansion \eqref{eq:v-in-w}
and the complement identity imply
\eqref{eq:orthogonality-v-w}; the selected expansion
and the positive leading coefficient one show that
\(\widetilde v_j=g_j^j-\operatorname{pr}_{W_j}g_j^j\).

\smallskip
\noindent\emph{Extension at exceptional points.}
The saturated Frenet lines and the geometric bundles
and selected and retained lines in
Proposition~\ref{prop:construction-input} are smooth
subbundles of constant rank on the sphere. On the
regular set the first-return lines just identified
are the saturated images of the first closing maps.
The selected lines and the excluded return lines are
holomorphic for the respective induced connections
(the backward selection is conjugated by \(J\)).
Their coincidence loci are discrete, since locally the
wedge of holomorphic generators is holomorphic and
not identically zero. The Frenet rank-drop loci and
zeros of the first nonzero symplectic pairing are
also discrete, by the saturated Frenet equations and
\eqref{eq:short-window}. These are the points at which
we may have to discard the monic charts.

The graph subbundles extend independently of these
charts. Starting with \(W_0=0\), use the geometric
identities of Claims~1--3 in the form
\begin{equation}\label{eq:graph-saturated-extension}
 \begin{aligned}
 Z_j&=W_j\oplus_H\rho_j,\\
 B&=Z_j\oplus_H JL_{j+1},\\
 W_{j+1}&=B\ominus J\gamma_j.
 \end{aligned}
\end{equation}
Here \(\rho_j,\gamma_j\) are the actual selected and
retained lines in Proposition~\ref{prop:construction-input}.
Inductively, the orthogonality and containment relations
in these formulas hold everywhere by continuity from the
regular set. Each sum or orthogonal complement therefore
has constant rank and gives a smooth subbundle across
the exceptional points. In particular, no limiting choice
of an affine graph coordinate is needed.
The complement identity and the derivative inclusions
\eqref{eq:graph-plane}, \eqref{eq:graph-derivatives}
extend as bundle identities: their projected derivative
forms in the smooth, saturated windows vanish on a
dense set and hence everywhere. In particular \(W_j\)
and \(Z_j\) are holomorphic subbundles for the induced
connection on their respective windows, since the
backward external term is in \(JL_{j+1}\), orthogonal
to the window. The graph rows are local frames only
where the indicated projections are invertible.
Their jet-coordinate continuation is established
below in Corollary~\ref{cor:moment-recurrence}.
\end{proof}

\subsection{Connection and contact identities}
\label{sec:graph-equations}

The geometric derivative inclusions in
Proposition~\ref{prop:actual-graph} now give the
differential equations of the Frenet graph matrices.

\begin{lemma}[Graph connection and contact identities]
\label{lem:graph-connection-contact}
For \(1\le j\le\ell\), the actual rectangle satisfies
\begin{equation}\label{eq:S-connection}
 \bar\partial R_{ik}^j
 =-\lambda_{i-1}R_{i-1,k}^j-\lambda_{k-1}R_{i,k-1}^j,
                \quad 0\le i<j,\quad 0\le k\le j.
\end{equation}
For \(0\le j<\ell\) the same formula holds for \(S^j\) on
\(0\le i,k\le j\). Equivalently, for the corresponding
rows,
\begin{equation}\label{eq:w-backward-derivative}
 \bar\partial w_i^j=-\lambda_{i-1}w_{i-1}^j
                         +\frac{R_{ij}^j}{\norm{f_j}^2}Jf_{j+1},
\end{equation}
with \(S_{ij}^j\) in place of \(R_{ij}^j\) in the selected
square. Absent-index terms are zero.
The actual graph has the contact condition
\begin{equation}\label{eq:contact-condition}
 \omega(\partial w_i^j,w_k^j)=0,\qquad i,k<j,
\end{equation}
or equivalently
\begin{equation}\label{eq:S-contact}
 \partial R_{ik}^j=\left(\partial\log(\norm{f_i}^2\norm{f_k}^2)\right)R_{ik}^j+
                 R_{k,i+1}^j+R_{i,k+1}^j,\qquad i,k<j.
\end{equation}
The last column is included in the right-hand side.
These formulas do not involve the auxiliary retained row.
\end{lemma}

\begin{proof}
By \eqref{eq:graph-derivatives}, the backward derivative
of each actual graph row lies in
\(W_j+\mathbb C Jf_{j+1}\).
Its positive component is exactly
\(-\lambda_{i-1}f_{i-1}\) by the Frenet equations.
Since the graph rows have prescribed positive components,
the part in \(W_j\) is therefore
\(-\lambda_{i-1}w_{i-1}^j\).
The same reasoning works for the selected square \(Z_j\).
The external term follows from the formula
\[
 \bar\partial\left(\frac{R_{ik}^j}{\norm{f_k}^2}Jf_k\right)
 =\frac{\bar\partial R_{ik}^j}{\norm{f_k}^2}Jf_k
       +\frac{R_{ik}^j}{\norm{f_k}^2}Jf_{k+1}.
\]
For \(k>0\), the interior \(Jf_k\)-coefficient of the
backward derivative is
\((\bar\partial R_{ik}^j+\lambda_{k-1}R_{i,k-1}^j)/\norm{f_k}^2\).
Comparing it with the \(Jf_k\)-coefficient of
\(-\lambda_{i-1}w_{i-1}^j\) gives
\eqref{eq:S-connection}, with the same formula at \(k=0\)
using the zero convention. This proves the connection
identity directly in Frenet coordinates.

The forward inclusion in \eqref{eq:graph-derivatives},
together with the isotropy of \(W_j\) and
\(V_j\perp JW_j\), gives \eqref{eq:contact-condition}.
Differentiating the rows using
\(\partial f_i=f_{i+1}+(\partial\log\norm{f_i}^2)f_i\) and
\(\partial(Jf_r)=-\lambda_{r-1}Jf_{r-1}\), the pairing
in \eqref{eq:contact-condition} becomes
\[
 \partial R_{ik}^j-\left(\partial\log(\norm{f_i}^2\norm{f_k}^2)\right)R_{ik}^j
                  -R_{i,k+1}^j-R_{k,i+1}^j.
\]
The first two terms include the differentiation of
\(\norm{f_k}^{-2}\); the remaining terms come from the two
Frenet shifts, using symmetry on the leading square.
Its vanishing is precisely \eqref{eq:S-contact}.
\end{proof}

\subsection{Meromorphic moments and their rational parametrization}

We return to the moment entries of
Definition~\ref{def:symmetric-moments}. The connection
equation and the contact equation imply their
holomorphicity and recurrence, respectively.
We separate the local calculation from the meromorphic
extension at exceptional points.

\begin{corollary}[Holomorphicity and recurrence of the moments]
\label{cor:moment-recurrence}
The jet moment entries of every actual tower satisfy,
on the common regular set,
\begin{equation}\label{eq:moment-recurrence}
 \begin{gathered}
 h_{ik}=h_{ki},\qquad \bar\partial h_{ik}=0,\\
 \partial h_{ik}=h_{i+1,k}+h_{i,k+1}
                          \quad(0\le i,k<\ell).
 \end{gathered}
\end{equation}
The first line concerns all the defined entries; the
second line includes the edge entries at index \(\ell\).
In a primitive polynomial seed gauge they extend as
meromorphic functions on \(\CP^1\), hence are rational.
The full array is determined by its \(\ell\) diagonal
functions \(h_{00},\ldots,h_{\ell-1,\ell-1}\).
\end{corollary}

\begin{proof}
Let \(\mathsf L_j\) be the strictly lower triangular
matrix of size \(j+1\) with entries
\((\mathsf L_j)_{i,i-1}=\lambda_{i-1}\) and all other
entries zero. The holomorphicity of the jets and
the backward Frenet equations give
\(\bar\partial A^j=-\mathsf L_j A^j\).
By \eqref{eq:S-connection} and the algebraic identity
\eqref{eq:moment-graph-transform},
\[
 \begin{aligned}
 A^{j-1}(\bar\partial h_{[j],[j+1]})
                                  (A^j)^{\transp}
   &=\bar\partial R^j+\mathsf L_{j-1}R^j+
                          R^j\mathsf L_j^{\transp}=0,\\
 A^j(\bar\partial h_{[j+1],[j+1]})(A^j)^{\transp}
   &=\bar\partial S^j+\mathsf L_j S^j+
                          S^j\mathsf L_j^{\transp}=0 .
 \end{aligned}
\]
The second equation is used only for \(j<\ell\).
All triangular factors are invertible. Thus
\(\bar\partial h_{ik}=0\) on the regular set.
The two conditions are equivalent by the same frame change.

To convert the contact equation, differentiate the
antidual identities \eqref{eq:antidual}.
The derivative \(\partial \xi_a^j\) lies in \(JE_{j+1}\);
for \(k<j\),
\[
 H(\partial \xi_a^j,Jf_0^{(k)})=-\delta_{a,k+1}.
\]
Using the symmetry of the moments and
\(\partial f_0^{(i)}=f_0^{(i+1)}\) gives, for \(i,k<j\),
\begin{equation}\label{eq:jet-graph-contact}
 \omega(\partial g_i^j,g_k^j)
             =\partial h_{ik}-h_{i+1,k}-h_{i,k+1}.
\end{equation}
The contact matrix of the differentiated Frenet rows
is \(A^{j-1}\mathcal C(A^{j-1})^{\transp}\), where
\(\mathcal C\) is the matrix of the right-hand side of
\eqref{eq:jet-graph-contact}. Indeed, the derivatives of
the triangular frame change multiply zero pairings,
by isotropy of the graph. Since the Frenet contact
matrix vanishes by Lemma~\ref{lem:graph-connection-contact},
invertibility gives \(\mathcal C=0\).
This proves the recurrence at every depth, including
the final edge. Conversely that recurrence is exactly
the Frenet contact equation in jet coordinates.

For later use, note that the recurrence determines the
next column of the actual rectangle once its leading
square is given. The diagonal equation gives
\[
 h_{i,i+1}=\tfrac12 h'_{ii}.
\]
For \(i<k-1\) one obtains successively
\(h_{ik}=h'_{i,k-1}-h_{i+1,k-1}\).
Thus it is enough to prove the meromorphic extension
of each new diagonal.

We do this by induction. At depth \(j\), suppose that
the current rectangle is meromorphic, which is vacuous
at \(j=0\). Let \(g_j^{j,0}\) be the appended row with
diagonal zero and with the other entries of its last
row fixed by symmetry. Define
\[
 \widetilde v_j^{\,0}=\operatorname{pr}_{V_j}g_j^{j,0},\qquad
 \xi=\operatorname{pr}_{V_j}\xi_j^j.
\]
The two vectors before projection are orthogonal to
\(JW_j\) by symmetry and the antidual identities.
The projections therefore subtract only their
\(W_j\)-components. The highest positive
\(f_j\)-coefficient is one for \(\widetilde v_j^{\,0}\) and zero for
\(\xi\). In addition
\(\omega(\widetilde v_j^{\,0},\xi)=-1\) by the antidual identities
and orthogonality to \(JW_j\). Thus they are independent,
and \(\xi\) spans the excluded return line
\(\mathbb C Jv_j\).

Since \(\partial(Jf_0^{(i)})=0\), differentiation by
\(\bar\partial\) of \eqref{eq:antidual} gives
\(H(\bar\partial \xi_k^j,Jf_0^{(i)})=0\).
The derivative \(\bar\partial \xi_k^j\) is therefore
in \(\mathbb C Jf_{j+1}\). For a jet graph row,
the more general identity is
\begin{equation}\label{eq:jet-graph-connection}
 \operatorname{pr}_{E_{j+1}\oplus JE_{j+1}}\bar\partial g_i^j
       =\sum_k(\bar\partial h_{ik})\xi_k^j.
\end{equation}
This follows by differentiating the row, since the
\(f_0^{(i)}\) are holomorphic. Thus \(g_j^{j,0},\xi_j^j\)
have backward derivatives normal to \((E_{j+1}\oplus JE_{j+1})\), by the
holomorphicity of the already known edge entries.
Removing their \(W_j\)-components preserves this
projected backward normality in \(V_j\) by
\eqref{eq:graph-derivatives}.
Consequently \(\widetilde v_j^{\,0},\xi\) are induced-holomorphic
sections in \(V_j\) on the regular set.
By the actual selected graph realization,
\begin{equation}\label{eq:nonreturn-moment-chart}
 \widetilde v_j=\widetilde v_j^{\,0}+h_{jj}\xi .
\end{equation}
Here the affine coefficient is exactly the diagonal
of \eqref{eq:moment-definition}, not an additional
parameter.

We check the growth at an exceptional point using a
local coordinate \(\zeta\) vanishing there. The entries of
the jet Gram matrix in \eqref{eq:antidual} have at most
finite power growth in \(|\zeta|^{-1}\). At a finite point,
the jet wedge is a holomorphic vector, nonzero generically.
Writing it as \(\zeta^k\) times a holomorphic vector
nonzero at the point shows that its squared norm is
\(|\zeta|^{2k}\) times a smooth positive function.
The same argument at infinity applies after clearing
the finite poles of the polynomial jets expressed in
\(\zeta=1/z\). By the adjugate formula the inverse Gram
matrix also has at most finite power growth.
The previously established meromorphicity of the rectangle
then gives a bound \(O(|\zeta|^{-N})\), for some integer
\(N\ge0\), for \(g_j^{j,0}\) and \(\xi_j^j\), and hence
for \(\widetilde v_j^{\,0}\) and \(\xi\), since orthogonal
projections have norm at most one.

Take a nowhere-degenerate local induced-holomorphic
frame of the actual bundle \(V_j\) across the point.
On a smaller disc the inverse frame map is bounded
on the fibers of \(V_j\), so the coefficients of
\(\widetilde v_j^{\,0}\) and \(\xi\) in this frame obey
the same type of bound. They are holomorphic on the
punctured disc, by the projected connection calculation
above. Multiplying them by a sufficiently high power
of \(\zeta\) makes them bounded holomorphic functions;
the removable singularity theorem proves that the
original coefficients are meromorphic. The two sections
therefore give a meromorphic frame of \(V_j\), since
their determinant is nonzero on the regular set.
In this frame any local nonvanishing holomorphic
generator of the saturated line \(\rho_j\) has
meromorphic coefficients, say \(a,b\), with
\(a\not\equiv0\) by the non-return condition.
Equation \eqref{eq:nonreturn-moment-chart} identifies
\(h_{jj}=b/a\), proving meromorphicity even at
points at which the affine chart fails.
It follows that \(h_{jj}\) is meromorphic everywhere
on the sphere. The recurrence already proved then
extends the next rectangle meromorphically.
Induction proves the global assertion.
\end{proof}

\begin{remark}[Meromorphic frames and the affine moment]
\label{rem:meromorphic-moment-frame}
The finite-growth argument above is applied to sections
which are already holomorphic for the induced connection.
A bound on a smooth projection alone would not imply
meromorphicity. The combination of holomorphicity,
a nondegenerate local frame, and finite power growth
is what permits meromorphic continuation. In particular,
the continuation of the affine coordinate does not require
the monic graph chart to remain invertible at the
exceptional point.

One can also compare the diagonal moment with the
meromorphic parameter in the construction of
\citet[Theorem~(5.1)]{bahy1991quaternionic}.
For this comparison only, write \((B_j,R_j)\) for a
meromorphic frame of \(V_j\) adapted to the forward
return line, so \(R_j\) spans that line and the selected
line has representative \(B_j+\eta_jR_j\).
Both this frame and \((\widetilde v_j^{\,0},\xi)\)
are now known to be meromorphic. Since \(R_j\) and
\(\xi\) span the same return line, their change of
frame has the triangular form
\[
 B_j=a\widetilde v_j^{\,0}+b\xi,\qquad R_j=c\xi,
 \qquad ac\not\equiv0 ,
\]
with meromorphic \(a,b,c\). It follows that
\(h_{jj}=(b+c\eta_j)/a\). This identifies the two
affine coordinates in their respective gauges;
the local connection and contact identities were
established before making this comparison.
\end{remark}

\begin{proposition}[Rational parametrization of actual towers]
\label{prop:moment-parametrization}
Fix the primitive polynomial seed of class \(q\) and
\(0\le\ell<q\). The towers of
Proposition~\ref{prop:construction-input} are parametrized
by the \(\ell\) rational diagonal functions
\(h_{00},\ldots,h_{\ell-1,\ell-1}\).
Conversely, prescribing these functions and recovering
the other entries by \eqref{eq:moment-recurrence}
gives the moment array of a permitted tower.
\end{proposition}

\begin{proof}
The preceding corollary proves necessity for an actual
tower. For the converse, proceed inductively from the
mixed pair, using its actual graph at each depth.
Suppose the given diagonals up to index \(j-1\) have
been realized. The corresponding rectangle is fixed
by the recurrence. In the meromorphic frame \(\widetilde v_j^{\,0},\xi\)
of the corollary's proof, the line
\(\mathbb C(\widetilde v_j^{\,0}+h_{jj}\xi)\) defined by the prescribed
rational function is induced-holomorphic after saturation
and is not identically the return line \(\mathbb C\xi\).
Perform the permitted first replacement and the
quaternionic closing replacement of
Proposition~\ref{prop:construction-input}.
The geometric graph realization applies to the resulting
actual layer, and \eqref{eq:nonreturn-moment-chart}
identifies its selected diagonal with the prescribed
one. Lemma~\ref{lem:graph-connection-contact} and
Corollary~\ref{cor:moment-recurrence} then force its
next rectangle to equal the one recovered from the
prescribed diagonals. This proves existence by induction.
The first selected line is unique for a fixed affine
coordinate, and the second replacement is unique
by the external construction theorem.
Hence the parametrization is one-to-one, with the
usual saturated extension at the exceptional points.
\end{proof}

The following examples illustrate the two coordinate systems.

\begin{example}[The first replacement pair]\label{ex:first-layer-frame}
Let \(\ell\ge1\), so \(q\ge2\). For the first rational datum
\(h_{00}\) put
\begin{equation}\label{eq:first-layer-notation}
 t_0^1=\tfrac12h_{00}'-h_{00}\partial\log\norm{f_0}^2,\qquad
 P_1^{\mathrm{sq}}=\norm{f_0}^4+|h_{00}|^2.
\end{equation}
Then \(x_0=h_{00}/\norm{f_0}^2\) and \(S^0=(h_{00})\).
The first selected section and the second selected section in
\(JU_0\) are
\begin{equation}\label{eq:first-halfstep-frames}
 \widetilde v_0=f_0+\frac{h_{00}}{\norm{f_0}^2}Jf_0,\qquad
 J\widetilde u_0=\widetilde v_0+\frac{t_0^1}{\norm{f_1}^2}Jf_1.
\end{equation}
Their normal images are \(u_0=f_1\) and
\begin{equation}\label{eq:first-layer-output}
 v_1=f_1+\frac{t_0^1}{P_1^{\mathrm{sq}}}(\norm{f_0}^2Jf_0-\overline{h_{00}} f_0).
\end{equation}
In fact, \(\partial Jf_0=0\), so \(A'_{V_0}\widetilde v_0=f_1\) and
\(U_0=\Span(J\widetilde v_0,f_1)\), \(JU_0=\Span(\widetilde v_0,Jf_1)\).
From \(\Delta\log \norm{f_0}^2=\lambda_0\) one has
\(\bar\partial t_0^1=-h_{00}\lambda_0\).
The Frenet equations yield
\[
 \bar\partial J\widetilde u_0=\frac{t_0^1}{\norm{f_1}^2}Jf_2,\qquad
 \partial J\widetilde u_0=f_1+(\partial\log\norm{f_0}^2)f_0+\frac{h_{00}'}{2\norm{f_0}^2}Jf_0
                  +\partial\left(\frac{t_0^1}{\norm{f_1}^2}\right)Jf_1.
\]
The backward derivative is normal to \(JU_0\), so \(J\widetilde u_0\) is
induced-holomorphic in that plane. Projecting the forward
derivative away from \(\widetilde v_0,Jf_1\) leaves
\[
 f_1+\frac{t_0^1\norm{f_0}^2}{P_1^{\mathrm{sq}}}J\widetilde v_0.
\]
This proves \eqref{eq:first-layer-output} with no additional
scalar multiplier. Also
\[
 Jv_1=Jf_1-\frac{\overline{t_0^1} \norm{f_0}^2}{P_1^{\mathrm{sq}}}\widetilde v_0,\qquad H(Jv_1,J\widetilde u_0)=0.
\]
Thus the second forward replacement in \(JU_0\) gives
\(V_1=\Span(v_1,Jv_1)\), exactly as required by quaternionic closure.
The second deviation is \(y_0=t_0^1\norm{f_0}^2/P_1^{\mathrm{sq}}\).

The expansion coefficients and the graph edge are
\[
 p_0^1=-\frac{t_0^1\overline{h_{00}}}{P_1^{\mathrm{sq}}},\qquad
 q_0^1=\frac{t_0^1\norm{f_0}^2}{P_1^{\mathrm{sq}}},\qquad
 t_0^1=\norm{f_0}^2q_0^1-p_0^1h_{00}.
\]
Hence the actual graph rectangle and the auxiliary retained row are
\begin{equation}\label{eq:example-S1}
 R^1=(h_{00},\ t_0^1),
 \qquad
 \begin{aligned}
 w_0^1&=f_0+\frac{h_{00}}{\norm{f_0}^2}Jf_0+\frac{t_0^1}{\norm{f_1}^2}Jf_1,\\
 \widehat w_1^1&=f_1+\frac{t_0^1}{\norm{f_0}^2}Jf_0+
                         \frac{(t_0^1)^2\overline{h_{00}}}{P_1^{\mathrm{sq}}\norm{f_1}^2}Jf_1 .
 \end{aligned}
\end{equation}
In particular \(w_0^1=J\widetilde u_0\),
\(v_1=\widehat w_1^1+p_0^1w_0^1\), and
\(V_1=(E_2\oplus JE_2)\ominus\Span(w_0^1,Jw_0^1)\).
If the tower continues, its next selected matrix is
\(S^1=\left(\begin{smallmatrix}h_{00}&t_0^1\\t_0^1&\kappa_1\end{smallmatrix}\right)\);
\(\kappa_1\) is determined by the next selected line and is
not in general \((t_0^1)^2\overline{h_{00}}/P_1^{\mathrm{sq}}\).
In the jet frame the actual rectangle is
\((h_{00},\tfrac12h_{00}')\), since the Frenet change replaces the second
entry by \(\tfrac12h_{00}'-(\partial\log\norm{f_0}^2)h_{00}=t_0^1\).
\end{example}

\begin{example}[The second graph layer]\label{ex:graph-l2}
Let \(\ell\ge2\). The two free diagonal moments are \(h_{00}\)
and \(h_{11}\). Equation~\eqref{eq:moment-recurrence} gives
\begin{equation}\label{eq:example-rectangle2}
 h_{[2],[3]}=
 \begin{pmatrix}
 h_{00}&\tfrac12 h_{00}'&\tfrac12 h_{00}''-h_{11}\\
 \tfrac12 h_{00}'&h_{11}&\tfrac12h_{11}'
 \end{pmatrix}.
\end{equation}
The first two triangular changes of frame are
\[
 A^1=\begin{pmatrix}1&0\\-\partial\log\norm{f_0}^2&1\end{pmatrix}.
\]
The last row of \(A^2\) is
\[
 \begin{aligned}
 A^2_{20}
 &= (\partial\log\norm{f_0}^2)(\partial\log\norm{f_1}^2)
       -\partial^2\log\norm{f_0}^2,\\
 A^2_{21}&=-\partial\log(\norm{f_0}^2\norm{f_1}^2),
 \qquad A^2_{22}=1 .
 \end{aligned}
\]
Its leading block is \(A^1\). Thus the Frenet-coordinate rectangle is
\begin{equation}\label{eq:example-S2-rectangle}
 R^2=A^1 h_{[2],[3]}(A^2)^{\transp}
 =\begin{pmatrix}
 \kappa_0&t_0^1&t_0^2\\
 t_0^1&\kappa_1&t_1^2
 \end{pmatrix}.
\end{equation}
In particular \(\kappa_0=h_{00}\), and
\[
 \begin{aligned}
 t_0^1&=\tfrac12h_{00}'-h_{00}\partial\log\norm{f_0}^2,\\
 \kappa_1&=h_{11}-h_{00}'\partial\log\norm{f_0}^2
               +h_{00}(\partial\log\norm{f_0}^2)^2,\\
 t_0^2&=A^2_{20}h_{00}+\tfrac12 A^2_{21}h_{00}'
                      +\tfrac12h_{00}''-h_{11},\\
 t_1^2&=A^2_{20}t_0^1+
       A^2_{21}(h_{11}-\tfrac12h_{00}'\partial\log\norm{f_0}^2)\\
      &\quad+\tfrac12h_{11}'
          -(\tfrac12h_{00}''-h_{11})\partial\log\norm{f_0}^2.
 \end{aligned}
\]
The leading square of \(R^2\) is \(S^1\), and the actual graph
\(W_2=\Span(w_0^2,w_1^2)\) has rows
\[
 \begin{aligned}
 w_0^2&=f_0+\frac{\kappa_0}{\norm{f_0}^2}Jf_0
           +\frac{t_0^1}{\norm{f_1}^2}Jf_1
           +\frac{t_0^2}{\norm{f_2}^2}Jf_2,\\
 w_1^2&=f_1+\frac{t_0^1}{\norm{f_0}^2}Jf_0
           +\frac{\kappa_1}{\norm{f_1}^2}Jf_1
           +\frac{t_1^2}{\norm{f_2}^2}Jf_2.
 \end{aligned}
\]
The coefficients \(p_i^2,q_i^2\) follow from
\eqref{eq:p-recurrence}--\eqref{eq:q-recurrence}, or by
normalizing the retained line in the orthogonal complement
\eqref{eq:graph-plane}. Thus
\[
 \begin{gathered}
 v_2=\widehat w_2^2+p_0^2 w_0^2+p_1^2 w_1^2,\\
 \widehat w_2^2=f_2+\frac{t_0^2}{\norm{f_0}^2}Jf_0
           +\frac{t_1^2}{\norm{f_1}^2}Jf_1
           -\frac{p_0^2 t_0^2+p_1^2 t_1^2}{\norm{f_2}^2}Jf_2 .
 \end{gathered}
\]
There is no third diagonal in the actual rectangle, whereas
\(h_{11}\) was essential to selecting the first half-step at depth one.
\end{example}

These examples also show why the retained section at a general
quaternionic layer cannot simply be treated as an induced-meromorphic
projective lift. The conjugate section divided by its squared norm
is the induced-meromorphic one in the convention of
\citep[Remark~(5.3)(iii)]{bahy1991quaternionic}. The jet graph
and the symmetric moment recurrence provide the meromorphic
algebraic representatives without imposing that condition on the
retained sections themselves. In the next section we use the
square and rectangular exterior gradings of the moment matrix;
these, rather than the smooth coefficient functions, supply the
rational norm identities.

\section{Rational Minor Data and Independent Saturation}
\label{sec:graded-data}

The graph matrices of Section~\ref{sec:replacement} encode the
deviations of the canonical tower. Our purpose in this section is
to represent their Gram determinants as squared norms of meromorphic
vectors in fixed Hermitian spaces. In the hyperquadric case the skew
graph leads to Pfaffian gradings. Here the symmetric graph leads to
two families of complementary-minor gradings: one associated with
the selected square, and the other with the actual rectangle.

The two families have distinct roles in the proof. The rectangular
norm determines the actual metric, while the square vectors provide
the adjacent Hermitian pairings used in the rigidity argument.
Their meromorphic projective classes also determine the two families
of saturated degrees used in the global degree estimates and the
rigidity argument.

Since the jet moments are meromorphic by
Corollary~\ref{cor:moment-recurrence}, the graded vectors can be
defined directly in the holomorphic jet frame. We first establish
their covariance and norm decomposition, then derive the four raw
norm and source equations by determinant identities. Finally we
saturate the two families independently for the global argument.

\subsection{Square and rectangular minor gradings}
\label{subsec:minor-gradings}

The entries of the graph matrices in Definition~\ref{def:S-and-w}
are smooth in the monic Frenet frame. By
\eqref{eq:moment-graph-transform}, the actual rectangles and the
selected squares are triangular transforms of symmetric meromorphic
moments. We define the graded vectors in the ordinary holomorphic
jet frame \((f_0^{(i)})\), where the moments satisfy
\eqref{eq:moment-recurrence}. Their equivalent Frenet expressions
will follow from the covariance formula below.

If \(I\) is an ordered subset, let
 \(
 f_{0,I}=\bigwedge_{i\in I}f_0^{(i)},\qquad
 f_I=\bigwedge_{i\in I}f_i
 \),
in increasing order, and set
\(f_{0,\varnothing}=f_\varnothing=1\). The determinant of a zero-by-zero matrix is
one. Exterior powers carry their induced Hermitian products, and tensor
products and direct sums carry the corresponding product and orthogonal
sum metrics.

\begin{definition}[Square and rectangular gradings]
\label{def:graded-system}
For \(0\le j\le\ell\) and \(0\le\nu\le j\), define
\begin{align}
 \Sigma_{j,\nu}
 &=\sum_{\substack{I,K\subset[j]\\|I|=|K|=\nu}}
 (-1)^{\sum I+\sum K}\det h_{I,K}\,
 f_{0,[j]\setminus I}\otimes f_{0,[j]\setminus K},
 \label{eq:square-grading}\\
 \Psi_{j,\nu}
 &=\sum_{\substack{I\subset[j],\ K\subset[j+1]\\|I|=|K|=\nu}}
 (-1)^{\sum I+\sum K}\det h_{I,K}\,
 f_{0,[j]\setminus I}\otimes f_{0,[j+1]\setminus K}.
 \label{eq:rectangular-grading}
\end{align}
Let
\begin{equation}\label{eq:graded-norms}
 \boldsymbol{\Sigma}_j=\bigoplus_{\nu=0}^j\Sigma_{j,\nu},\quad
 \boldsymbol{\Psi}_j=\bigoplus_{\nu=0}^j\Psi_{j,\nu},\quad
 P_j^{\mathrm{sq}}=\norm{\boldsymbol{\Sigma}_j}^2,\quad P_j^{\mathrm{rec}}=\norm{\boldsymbol{\Psi}_j}^2.
\end{equation}
In particular, \(\boldsymbol{\Sigma}_0=1\), \(P_0^{\mathrm{sq}}=1\), \(\boldsymbol{\Psi}_0=f_0\),
and \(P_0^{\mathrm{rec}}=\norm{f_0}^2\).
Gradings outside the indicated ranges are understood to be zero.
\end{definition}

The exterior bidegrees are
\[
 \Sigma_{j,\nu}\in\bigwedge^{j-\nu}V\otimes\bigwedge^{j-\nu}V,
 \qquad
 \Psi_{j,\nu}\in\bigwedge^{j-\nu}V\otimes\bigwedge^{j+1-\nu}V.
\]
The top grades are the ordinary exterior tensors
\[
 \Sigma_{j,0}=\mathcal F_j\otimes\mathcal F_j,\qquad
 \Psi_{j,0}=\mathcal F_j\otimes\mathcal F_{j+1}.
\]
In the square grading the indices run through the first \(j\) jets
on both sides. In the rectangular grading one additional jet is
present on the right. Thus the last column of the rectangle enters the actual layer.
The square at index \(j\ge1\) uses the selected matrix
\(S^{j-1}\) of the preceding half-step; the rectangle at
index \(j\) uses \(R^j\). When \(j<\ell\), \(R^j\) is the
first \(j\) rows of the selected square \(S^j\).
No selected square at \(j=\ell\) is required.

To compare different depths, place every square vector in the fixed
orthogonal sum
\[
 \bigoplus_{a=0}^{\ell+1}
   (\bigwedge^aV\otimes\bigwedge^aV),
\]
and every rectangular vector in the fixed orthogonal sum
\[
 \bigoplus_{a=0}^{\ell}
   (\bigwedge^aV\otimes\bigwedge^{a+1}V).
\]
Unused components are zero. Besides the squared norms \(P_j^{\mathrm{sq}},P_j^{\mathrm{rec}}\)
in \eqref{eq:graded-norms}, we define the adjacent mixed pairings
\begin{equation}\label{eq:mixed-kernels}
 \Lambda_j=H(\boldsymbol{\Sigma}_j,\boldsymbol{\Sigma}_{j-1}),\qquad
 B_j=-H(\boldsymbol{\Psi}_j,\boldsymbol{\Psi}_{j-1}),\qquad B_0=0.
\end{equation}
Only equal exterior bidegrees are paired. Equal values of the index
\(\nu\) at adjacent levels do not have equal exterior bidegrees;
this is why a common ambient space is specified before mixed pairings
are taken.

The square ambient space also allows a formal vector
\(\boldsymbol{\Sigma}_{\ell+1}\), obtained by completing the
terminal rectangle with one diagonal entry. This vector will be
used only in the terminal rigidity argument, not as an additional
actual layer.

The four scalar quantities \(P_j^{\mathrm{sq}},P_j^{\mathrm{rec}},\Lambda_j,B_j\) retain the
norm and mixed-pairing information of the graded vectors.
Their equations will be derived directly from determinant minors.
We keep the vector representatives because independent saturation,
the degree bounds, and the orthogonal projections in the final
rigidity argument require the underlying holomorphic curves and
their Hermitian pairings.

\begin{example}[Minor gradings at depths one and two]\label{ex:minor-l1}\label{ex:minor-l2}
With \(h_{00}\), the nonzero graded blocks at depth one are
\begin{equation}\label{eq:depth-one-gradings}
 \boldsymbol{\Sigma}_1=(f_0\otimes f_0,h_{00}),\qquad
 \boldsymbol{\Psi}_1=\left(f_0\otimes(f_0\wedge f_0'),\ h_{00}f_0'-\tfrac12h_{00}'f_0\right).
\end{equation}
Consequently
\[
 P_1^{\mathrm{sq}}=\norm{f_0}^4+|h_{00}|^2,\qquad
 P_1^{\mathrm{rec}}=\norm{f_0}^2\norm{f_0\wedge f_0'}^2+
                  \norm{h_{00}f_0'-\tfrac12h_{00}'f_0}^2.
\]
These are the algebraic vectors associated with
Example~\ref{ex:first-layer-frame}.
\smallskip
\noindent\emph{Depth two.}
Use the moment rectangle \(h_{[2],[3]}\) in
\eqref{eq:example-rectangle2}. The jet wedge notation introduced above
will be used for each ordered index set.
The square gradings are
\[
  \begin{aligned}
 \Sigma_{2,0}&=f_{0,\{0,1\}}\otimes f_{0,\{0,1\}},\\
 \Sigma_{2,1}&=h_{00}f_0^{(1)}\otimes f_0^{(1)}
       -h_{01}(f_0^{(1)}\otimes f_0+f_0\otimes f_0^{(1)})
       +h_{11}f_0\otimes f_0,\\
 \Sigma_{2,2}&=h_{00}h_{11}-h_{01}^2.
 \end{aligned}
\]
For the rectangle,
\begin{equation}\label{eq:depth-two-gradings}
 \begin{aligned}
 \Psi_{2,0}&=f_{0,\{0,1\}}\otimes f_{0,\{0,1,2\}},\\
 \Psi_{2,1}&=f_0^{(1)}\otimes(h_{00}f_{0,\{1,2\}}-h_{01}f_{0,\{0,2\}}+h_{02}f_{0,\{0,1\}})\\
           &\quad+f_0\otimes(-h_{01}f_{0,\{1,2\}}+h_{11}f_{0,\{0,2\}}-h_{12}f_{0,\{0,1\}}),\\
 \Psi_{2,2}&=(h_{00}h_{11}-h_{01}^2)f_0^{(2)}\\
       &\quad-(h_{00}h_{12}-h_{01}h_{02})f_0^{(1)}
                  +(h_{01}h_{12}-h_{11}h_{02})f_0.
 \end{aligned}
\end{equation}
The last expression contains all three maximal minors of the
two-by-three rectangle. Keeping them in the same grade is essential:
their linear combination, not three independent squared norms in
the nonorthogonal jet frame, is the corresponding vector.
\end{example}

\smallskip
\noindent\emph{A computational remark.}
The two families can also be generated by adjoining one column
and then one row. Write \(\Gamma_{a,b,\nu}\) for the expression in
\eqref{eq:rectangular-grading} with prefixes \([a]\), \([b]\);
thus \(\Sigma_{j,\nu}=\Gamma_{j,j,\nu}\) and
\(\Psi_{j,\nu}=\Gamma_{j,j+1,\nu}\).
Let \(R_i(\xi)=\xi\wedge f_0^{(i)}\), and let
\(\iota_{h_{\cdot b}}\) and \(\iota_{h_{a\cdot}}\) denote the
interior products on the corresponding jet prefixes with values
\(h_{ib}\) on \(f_0^{(i)}\), \(i<a\), and \(h_{ak}\) on \(f_0^{(k)}\), \(k<b\),
respectively. Expansion along the new last column or row gives
\[
 \begin{aligned}
 \Gamma_{a,b+1,\nu}
 &= (1\otimes R_b)\Gamma_{a,b,\nu}
    +(-1)^{b+\nu-1}(\iota_{h_{\cdot b}}\otimes1)
                                  \Gamma_{a,b,\nu-1},\\
 \Gamma_{a+1,b,\nu}
 &= (R_a\otimes1)\Gamma_{a,b,\nu}
    +(-1)^{a+\nu-1}(1\otimes\iota_{h_{a\cdot}})
                                  \Gamma_{a,b,\nu-1}.
 \end{aligned}
\]
For example, if the new column is selected, its determinant
cofactor at the \(r\)-th selected row \(i\) has sign
\((-1)^{r+\nu}\); combining the change of shuffle sign
\((-1)^{i+b}\) with the contraction sign
\((-1)^{i-r+1}\) gives the first displayed sign.
The row expansion is analogous. Negative grades are zero.
These identities give the computational update
\(\boldsymbol{\Sigma}_j\to\boldsymbol{\Psi}_j
\to\boldsymbol{\Sigma}_{j+1}\) whenever the next square is defined.
They are useful for explicit calculations but are not needed
in the norm and source equations below.

\subsubsection{Covariance and the Frenet expressions}

We next identify the jet expressions with the expressions in
the orthogonal Frenet frame. This is needed for the norm calculation
and also gives their common transition weights.

\begin{lemma}[Complementary-minor covariance]
\label{lem:minor-covariance}
Let \(b=Ae\), where \(A\) is a lower triangular invertible
matrix and \(e\) is a frame adapted to all prefixes in use. Set
\(\widehat h=A^{-1}hA^{-\transp}\). Then
\begin{equation}\label{eq:triangular-covariance}
 \begin{split}
 \boldsymbol{\Sigma}_j(b,h)&=(\det A_j)^2\boldsymbol{\Sigma}_j(e,\widehat h),\\
 \boldsymbol{\Psi}_j(b,h)&=\det A_j\det A_{j+1}\boldsymbol{\Psi}_j(e,\widehat h),
 \end{split}
\end{equation}
where \(A_j\) is the leading \(j\)-by-\(j\) block. In particular,
under a seed change \(f_0\mapsto\chi f_0\) and a coordinate change
\(z=z(\zeta)\), the common weights are
\begin{equation}\label{eq:common-weights}
 \begin{aligned}
 \boldsymbol{\Sigma}_j&\mapsto\chi^{2j}
                \left(\frac{dz}{d\zeta}\right)^{j(j-1)}\boldsymbol{\Sigma}_j,\\
 \boldsymbol{\Psi}_j&\mapsto\chi^{2j+1}
              \left(\frac{dz}{d\zeta}\right)^{j^2}\boldsymbol{\Psi}_j.
 \end{aligned}
\end{equation}
All components of a given graded vector have the same weight.
\end{lemma}

\begin{proof}
In an exterior product a change of frame acts on its complementary
minor by the inverse compound matrix times the full determinant.
Apply this identity separately to the two exterior factors in
\eqref{eq:square-grading}. The inverse compound factors contract
with the selected minors of \(A\widehat hA^{\transp}\).
Cauchy--Binet leaves one factor \(\det A_j\) from each side,
which proves the square formula. For the rectangle the two full
prefix sizes are \(j\) and \(j+1\), so exactly the same
calculation gives the two different determinants in the second formula.
This proves the identities for each grade, not only after taking norms.

For ordinary jets, the chain rule and Leibniz rule make \(A\)
lower triangular, with diagonal entries
\(\chi(dz/d\zeta)^i\), \(0\le i<j\), on the first
\(j\) jets. Hence
\[
 \det A_j=\chi^j\left(\frac{dz}{d\zeta}\right)^{j(j-1)/2}.
\]
Substitution proves \eqref{eq:common-weights}. The argument is
algebraic in a triangular matrix, so it also applies to a meromorphic
triangular change from raw jets to a holomorphic saturated prefix
frame; the diagonal is not required to be nonvanishing at the point
under consideration.
\end{proof}

\begin{corollary}[Frenet expressions and meromorphicity]
\label{cor:frenet-gradings}
For \(1\le j\le\ell\), the square grades in
\eqref{eq:square-grading} are unchanged if one replaces the jets
by \(f_0,\ldots,f_{j-1}\) and the moment square by \(S^{j-1}\).
The rectangular grades in \eqref{eq:rectangular-grading} are
unchanged if one uses the corresponding Frenet prefixes and
the rectangle \(R^j\). Each grade, and hence both direct-sum
vectors, is meromorphic in a rational seed trivialization.
\end{corollary}

\begin{proof}
The frame changes in \eqref{eq:moment-graph-transform}
are unitriangular, so \eqref{eq:triangular-covariance} gives
both Frenet expressions grade by grade with scalar factor one.
Meromorphicity is immediate from the jet definitions:
the \(h_{ik}\) are meromorphic by
Corollary~\ref{cor:moment-recurrence}, and the \(f_0^{(i)}\)
are holomorphic in a holomorphic seed gauge.
\end{proof}

\subsection{Decomposition of the norms}
\label{subsec:minor-norms}

The point of the complementary-minor construction is the following
norm formula. The norm of the square records the first half-step,
and the norm of the rectangle records the retained section after
the second half-step.

\begin{lemma}[Graph determinants and graded norms]
\label{lem:graph-norms}
On the common regular set,
\begin{align}
 P_j^{\mathrm{sq}}&=\tau_j\det\Gram(w_0^{j-1},\ldots,
                              w_{j-1}^{j-1}),
                 &&1\le j\le\ell,\label{eq:square-graph-norm}\\
 P_j^{\mathrm{rec}}&=\tau_{j+1}\det\Gram(w_0^j,\ldots,w_{j-1}^j),
                 &&0\le j\le\ell.\label{eq:graph-norm-determinant}
\end{align}
The empty determinant at \(j=0\) is one, and \(P_0^{\mathrm{sq}}=1\).
The square formula also applies to a selected square at the
next index whenever that square is part of the actual tower.
\end{lemma}

\begin{proof}
Use Corollary~\ref{cor:frenet-gradings} to work in the
orthogonal Frenet frame. For prefixes of sizes \(a,b\), let
\(M=(M_{ik})_{0\le i<a,\ 0\le k<b}\) denote the transformed
moment block. The graph row is
\(f_i+\sum_{k<b}M_{ik}Jf_k/\norm{f_k}^2\).
The \(f_i\) and \(Jf_k\) are mutually orthogonal in the
short window. In the wedge of the \(a\) graph rows, choosing
the antidual components in rows \(I\) and columns \(K\)
therefore contributes, to the squared norm,
\[
 |\det M_{I,K}|^2
       \prod_{i\in[a]\setminus I}\norm{f_i}^2
       \prod_{k\in K}\norm{f_k}^{-2}.
\]
Distinct choices of \(I,K\) give orthogonal wedges, and all
choices are accounted for by the complementary-minor expansion.
After multiplying by \(\tau_b=\prod_{k<b}\norm{f_k}^2\), the sum becomes
\[
 \sum_{\nu,I,K}|\det M_{I,K}|^2
       \prod_{i\in[a]\setminus I}\norm{f_i}^2
       \prod_{k\in[b]\setminus K}\norm{f_k}^2.
\]
This is the sum of the squared norms of the Frenet-form gradings.
Taking \((a,b)=(j,j)\) and \((j,j+1)\) proves the two formulas.
In the nonorthogonal jet frame it would not be correct to treat
the terms of a fixed grade as orthogonal; covariance is what
permits the calculation in the orthogonal frame.
\end{proof}

\begin{theorem}[Norm decomposition along the replacement tower]
\label{thm:minor-norm-decomposition}
For the monic lifts \(v_j\) and the selected lifts \(\widetilde v_j\)
of Section~\ref{sec:deviation-structure},
\begin{equation}\label{eq:minor-norm-ratios}
 P_j^{\mathrm{rec}}=P_j^{\mathrm{sq}}\norm{v_j}^2\quad(0\le j\le\ell),
 \qquad
 P_{j+1}^{\mathrm{sq}}=P_j^{\mathrm{rec}}\norm{\widetilde v_j}^2\quad(0\le j<\ell).
\end{equation}
Equivalently,
\begin{equation}\label{eq:minor-norm-products}
 P_j^{\mathrm{sq}}=\prod_{i=0}^{j-1}\norm{v_i}^2\norm{\widetilde v_i}^2,\qquad
 P_j^{\mathrm{rec}}=\norm{v_j}^2
                  \prod_{i=0}^{j-1}\norm{v_i}^2\norm{\widetilde v_i}^2 .
\end{equation}
\end{theorem}

\begin{proof}
The relation at \(j=0\) is \(P_0^{\mathrm{rec}}=\norm{f_0}^2\). For \(j\ge1\),
normalize the old Frenet vectors as \(e_i=f_i/\norm{f_i}\),
and set, for \(0\le i,k<j\),
\[
 K_{ki}=\frac{S_{ki}^{j-1}}{\norm{f_i}\norm{f_k}},
 \qquad r_i=\frac{t_i^j}{\norm{f_i}\norm{f_j}}.
\]
The old graph rows divided by \(\norm{f_i}\) are
\(e_i+\sum_{k<j}K_{ki}Je_k\).
Since \(K\) is symmetric, their Gram matrix, in the
linear-first convention, is \(I+KK^*\).
By \eqref{eq:w-update}, the normalized new rows acquire
the component \(r_iJe_j\). Their Gram matrix is
\(I+KK^*+rr^*\).

Write
\[
 \frac{v_j}{\norm{f_j}}
 =e_j+\sum_{i<j}(\alpha_i e_i+\gamma_i Je_i).
\]
Orthogonality to \(W_j\) in
\eqref{eq:orthogonality-v-w} gives
\(\alpha+K^*\gamma=0\).
The definition of \(t_i^j\) in \eqref{eq:S-definition}
gives \(r=\gamma-K\alpha\).
Combining these two equations yields
\[
 r=(I+KK^*)\gamma,\qquad
 \frac{\norm{v_j}^2}{\norm{f_j}^2}
  =1+\norm{\alpha}^2+\norm{\gamma}^2
  =1+r^*(I+KK^*)^{-1}r.
\]
The matrix determinant lemma identifies the last quantity with the
ratio of the new and old normalized graph Gram determinants.
The prefactors \(\tau_{j+1}/\tau_j=\norm{f_j}^2\) in
Lemma~\ref{lem:graph-norms} then give \(P_j^{\mathrm{rec}}/P_j^{\mathrm{sq}}=\norm{v_j}^2\).

For the other half-step, the selected square is obtained by
adjoining its last row to \(W_j\). Its monic orthogonal
remainder is \(\widetilde v_j\), by Proposition~\ref{prop:actual-graph}.
Passing from the jet rows to the monic graph rows is
unitriangular, so this remainder is unchanged. Gram--Schmidt
therefore multiplies the determinant of \(W_j\) by
\(\norm{\widetilde v_j}^2\). Both graded norm prefactors are
\(\tau_{j+1}\). This proves \(P_{j+1}^{\mathrm{sq}}/P_j^{\mathrm{rec}}=\norm{\widetilde v_j}^2\).
Starting at \(P_0^{\mathrm{sq}}=1\) and alternating the two ratios gives
\eqref{eq:minor-norm-products}.
\end{proof}

Unlike the single product in the hyperquadric setting,
\eqref{eq:minor-norm-products} contains the lengths of both the
selected and the retained sections. This is why the two families
of gradings cannot be replaced by one square norm alone.

\subsection{Transition weights and source lines}
\label{subsec:minor-covariance}

\begin{lemma}[Transition of the monic replacement data]
\label{lem:monic-transition}
Under \(f_0^{\mathrm{new}}=\chi f_0\) and \(z=z(\zeta)\),
the following formulas hold on the common regular set:
\begin{align}
 f_i^{\mathrm{new}}&=\chi\left(\frac{dz}{d\zeta}\right)^if_i,&
 v_j^{\mathrm{new}}&=\chi\left(\frac{dz}{d\zeta}\right)^jv_j,\label{eq:monic-transition}\\
 \widetilde v_j^{\mathrm{new}}&=\chi\left(\frac{dz}{d\zeta}\right)^j\widetilde v_j,&
 u_j^{\mathrm{new}}&=\chi\left(\frac{dz}{d\zeta}\right)^{j+1}u_j,\label{eq:chosen-transition}\\
 x_j^{\mathrm{new}}
 &=\frac{\chi\left(\frac{dz}{d\zeta}\right)^j}{\overline\chi\,\overline{\left(\frac{dz}{d\zeta}\right)}^{\,j}}x_j,&
 y_j^{\mathrm{new}}
 &=\frac{\chi\left(\frac{dz}{d\zeta}\right)^{j+1}}{\overline\chi\,\overline{\left(\frac{dz}{d\zeta}\right)}^{\,j}}y_j .
 \label{eq:deviation-transition}
\end{align}
The actual rectangle and the selected square transform by
\begin{equation}\label{eq:graph-transition}
 (R_{ik}^j)^{\mathrm{new}}=\chi^2\left(\frac{dz}{d\zeta}\right)^{i+k}R_{ik}^j,\qquad
 (S_{ik}^j)^{\mathrm{new}}=\chi^2\left(\frac{dz}{d\zeta}\right)^{i+k}S_{ik}^j .
\end{equation}
Here all formulas involving a selected line are used only for
\(j<\ell\). In particular faithfulness does not depend on
the local coordinate or seed lift.
\end{lemma}

\begin{proof}
The Frenet recursion removes the tangential derivative of
the scalar multiplier, proving the first formula by induction.
The retained and selected lines are unchanged geometrically;
their monic highest coefficients therefore give the stated
multipliers for \(v_j\) and \(\widetilde v_j\).
The same monic normalization gives
\((J\widetilde u_j)^{\mathrm{new}}=
\chi(dz/d\zeta)^j J\widetilde u_j\).
The normal derivative of \(\widetilde v_j^{\mathrm{new}}\) is
\(\chi\left(\frac{dz}{d\zeta}\right)^{j+1}A'_{V_j}\widetilde v_j\), because the derivative of
the multiplier is tangential. This proves the formula for \(u_j\).
Comparing the \(Jv_j\)-components of \eqref{eq:selected-lift}
and the \(J\widetilde v_j\)-components of \eqref{eq:deviation-replacement}
gives the two deviation weights.

The actual rectangular graph and the selected square graph
are unchanged as subspaces. In the monic graph frame each
basis vector has prescribed positive component \(f_i\); hence
its multiplier is \(\chi\left(\frac{dz}{d\zeta}\right)^i\). The antidual vector
\(Jf_k/\norm{f_k}^2\) has multiplier \((\chi\left(\frac{dz}{d\zeta}\right)^k)^{-1}\).
Comparing its coefficients proves \eqref{eq:graph-transition}
for the actual rectangle and the selected square.
The sum \(-\sum_{k<j}p_k^jt_k^j\) in the auxiliary row
has multiplier \(\chi^2\left(\frac{dz}{d\zeta}\right)^{2j}\), since
\((p_k^j)^{\mathrm{new}}=\left(\frac{dz}{d\zeta}\right)^{j-k}p_k^j\).
It follows that the auxiliary vector in
\eqref{eq:retained-auxiliary-row} transforms by
\(\chi\left(\frac{dz}{d\zeta}\right)^j\), as required.
The zero conventions at depth zero agree with these rules.
\end{proof}

The entry weights in \eqref{eq:graph-transition} agree with
the common weights of all grades in
Lemma~\ref{lem:minor-covariance}: each index of either prefix occurs exactly once, either in the
selected minor or in the corresponding complementary wedge.
For use in the global degree argument, we also record the
bundle interpretation of those weights.

In bundle language the raw source lines are
\begin{equation}\label{eq:raw-source-lines}
 \begin{gathered}
 L_0^{2j}\otimes(T^{1,0}\CP^1)^{j(j-1)},\\
 L_0^{2j+1}\otimes(T^{1,0}\CP^1)^{j^2},
 \end{gathered}
\end{equation}
for the square and rectangular vectors, respectively.
The graded vectors give meromorphic homomorphisms from these lines
to their fixed ambient spaces. The moment entries change along with
the jets; they are not scalar functions invariant under arbitrary
seed trivializations. At depth one the rule is \(h_{00}\mapsto\chi^2h_{00}\),
so \(h_{00}\) is a meromorphic section of \(L_0^{-2}\).

\subsection{Actual energies and exact raw equations}
\label{sec:kernel-identities}

The two norm products describe the local lifts, but in general
one cannot read the quaternionic metric from the retained projective
line alone. We now compute it from the graph connection,
and then derive the coupled adjacent equations in the original
jet gauge.

\begin{lemma}[Actual energy of a quaternionic layer]
\label{lem:actual-metric}
For \(0\le j\le\ell\), on the common regular set the
actual forward energy and the induced metric coefficient satisfy
\begin{equation}\label{eq:actual-metric}
 \norm{A'_{V_j}}_{\mathrm{HS}}^2=\Delta\log P_j^{\mathrm{rec}},\qquad
 e_G(V_j)=2\norm{A'_{V_j}}_{\mathrm{HS}}^2.
\end{equation}
\end{lemma}

\begin{proof}
The case \(j=0\) follows from \eqref{eq:faithful-layer-metric-prelim},
since \(P_0^{\mathrm{rec}}=\norm{f_0}^2\).
For \(j>0\), use the determinant expression
\eqref{eq:graph-norm-determinant}.
Use the jet rows \(g_i^j\) as a frame of \(W_j\).
They are induced-holomorphic by
\eqref{eq:jet-graph-connection} and
Corollary~\ref{cor:moment-recurrence}.
The unitriangular change to \(w_i^j\) preserves the Gram
determinant. Hence the trace curvature identity
\eqref{eq:trace-curvature} and \eqref{eq:graph-derivatives} give
\[
 \Delta\log\det\Gram(W_j)
 =\norm{A'_{W_j,V_j}}_{\mathrm{HS}}^2
  -\norm{A''_{W_j,\mathbb C Jf_{j+1}}}_{\mathrm{HS}}^2.
\]
For the ordinary jet prefix,
\(\Delta\log\det G^{[j+1]}=\lambda_j\), by
\eqref{eq:prefix-curvature}. Adding this to the displayed
identity gives \(\Delta\log P_j^{\mathrm{rec}}\).

For the actual forward form, use the orthogonal decomposition
\[
 E_{j+1}\oplus JE_{j+1}=W_j\oplus JW_j\oplus V_j.
\]
The forward derivative of the left-hand side has only the
external component in \(L_{j+1}\), with squared norm
\(\lambda_j\), by the Frenet equations and short-window
orthogonality. Its restriction to \(W_j\) vanishes by
\eqref{eq:graph-derivatives}. By \(J\)-symmetry its
restriction to \(JW_j\) has squared norm
\(\norm{A''_{W_j,JL_{j+1}}}_{\mathrm{HS}}^2\).
Additivity of the squared Hilbert--Schmidt norm on the
orthogonal splitting therefore gives
\[
 \norm{A'_{V_j,L_{j+1}}}_{\mathrm{HS}}^2
 =\lambda_j-\norm{A''_{W_j,JL_{j+1}}}_{\mathrm{HS}}^2.
\]
Also \(\partial V_j\) has no component in \(W_j\),
by the backward inclusion in \eqref{eq:graph-derivatives}
and the adjoint relation. Its component in \(JW_j\) satisfies
\[
 \norm{A'_{V_j,JW_j}}_{\mathrm{HS}}^2
 =\norm{A''_{JW_j,V_j}}_{\mathrm{HS}}^2
 =\norm{A'_{W_j,V_j}}_{\mathrm{HS}}^2
\]
by \eqref{eq:normal-adjoint} and \eqref{eq:J-normal-forms}.
These two components exhaust \(A'_{V_j}\), so
\begin{equation}\label{eq:actual-energy-decomposition}
 \begin{aligned}
 \norm{A'_{V_j}}_{\mathrm{HS}}^2
 &=\lambda_j-\norm{A''_{W_j,JL_{j+1}}}_{\mathrm{HS}}^2
       +\norm{A'_{W_j,V_j}}_{\mathrm{HS}}^2\\
 &=\Delta\log P_j^{\mathrm{rec}}.
 \end{aligned}
\end{equation}
Quaternionic symmetry makes the backward norm equal to
the forward norm, proving \eqref{eq:actual-metric}.

\end{proof}

\subsubsection{Polarization and the adjacent kernel identities}

We use the four pairings defined in \eqref{eq:graded-norms}
and \eqref{eq:mixed-kernels}, with the polarization convention
\eqref{eq:polarization}. In particular, \((P_j^{\mathrm{sq}})^*=P_j^{\mathrm{sq}}\) and
\((P_j^{\mathrm{rec}})^*=P_j^{\mathrm{rec}}\). All equations are in the raw jet gauge, with
independent variables \(z,w\).

The proof does not require separate differential formulas
for the graded vectors. We represent the four polarized
pairings by complementary minors of a single matrix, and
differentiate those determinants using the moment recurrence
\eqref{eq:moment-recurrence}.

\begin{proposition}[Raw norm and source equations]
\label{prop:adjacent-identities}
For \(1\le j\le\ell\), the following identities hold in
the raw jet gauge:
\begin{align}
 P_{j-1}^{\mathrm{sq}}P_j^{\mathrm{sq}}&=(P_{j-1}^{\mathrm{rec}})^2+\Lambda_j\Lambda_j^*,
       \label{eq:algebraic-norm}\\
 P_j^{\mathrm{sq}}(P_j^{\mathrm{sq}})_{zw}-(P_j^{\mathrm{sq}})_z(P_j^{\mathrm{sq}})_w
       &=2P_{j-1}^{\mathrm{rec}}P_j^{\mathrm{rec}}+2B_jB_j^*,
       \label{eq:differential-norm}\\
 P_j^{\mathrm{sq}}(\Lambda_j)_z-(P_j^{\mathrm{sq}})_z\Lambda_j
       &=2P_{j-1}^{\mathrm{rec}}B_j,
       \label{eq:source-plus}\\
 P_{j-1}^{\mathrm{sq}}(\Lambda_j)_w-(P_{j-1}^{\mathrm{sq}})_w\Lambda_j
       &=-2P_{j-1}^{\mathrm{rec}}B_{j-1}.
       \label{eq:source-minus}
\end{align}
The last identity also holds at a formal next square \(j=\ell+1\)
formed from the existing terminal rectangle and an arbitrary corner
\(h_{\ell\ell}\). That use does not require a new actual layer.
\end{proposition}

\begin{proof}
\textup{Step 1.} \emph{Determinant representatives and signs.}
Put
\begin{equation}\label{eq:two-color-matrix}
 \mathcal K=\begin{pmatrix}G&h\\-h^*&G^{\transp}\end{pmatrix},
 \qquad G_{ik}=H(f_0^{(i)},f_0^{(k)})(z,w).
\end{equation}
Use positive indices \(p_i\) and negative indices \(n_i\)
for its rows and columns. In \(D(P,N;C,E)\) the sets
\(P,N\) specify positive and negative rows and \(C,E\)
positive and negative columns, all in increasing order
and positive before negative. Table~\ref{tab:kernel-minors}
gives the representatives of the four kernels.

\begin{table}[H]
\centering\small
\caption{Determinant representatives of the polarized kernels.}
\label{tab:kernel-minors}
\begin{tabular}{@{}ccccccl@{}}
\toprule
Kernel & \(P\) & \(N\) & \(C\) & \(E\) & Phase\\
\midrule
\(P_j^{\mathrm{sq}}\)&\([j]\)&\([j]\)&\([j]\)&\([j]\)&\(1\)\\
\(P_j^{\mathrm{rec}}\)&\([j]\)&\([j+1]\)&\([j]\)&\([j+1]\)&\(1\)\\
\(\Lambda_j\)&\([j]\)&\([j-1]\)&\([j-1]\)&\([j]\)&\((-1)^{j-1}\)\\
\(B_j\)&\([j+1]\)&\([j-1]\)&\([j]\)&\([j]\)&\((-1)^{j-1}\)\\
\bottomrule
\end{tabular}
\end{table}

To verify the signs, expand a determinant along the two
off-diagonal blocks. Suppose \(k\) entries are selected
in the \(h\)-block and \(l\) in the \(-h^*\)-block.
Write \(I,K\) for the selected row and column sets of
the first block, and \(J,L\) for the row and column sets
of the second block, using zero-based positions within
the corresponding prefixes. Put \(a=|P|\), \(c=|C|\).
The cardinality condition is \(k-l=a-c=|E|-|N|\).
Reordering rows and columns to the four complementary
blocks, and including the sign of \(\det(-h^*)_{J,L}\),
gives the exponent
\[
 \sum I+\sum K+\sum J+\sum L+k(a-1)+lc+kl
 \pmod 2 .
\]
The remaining determinants are Gram minors of the two
jet wedges. The last three terms of the exponent are
even for the two norms (\(k=l,\ a=c\)). For \(\Lambda_j\)
they are congruent to \(j-1\) (\(k=l+1,\ a=j,\ c=j-1\)).
For the rectangular mixed pairing they are congruent to
\(j\) (\(k=l+1,\ a=j+1,\ c=j\)); here symmetry of \(h\)
permits transposing both rectangular gradings, interchanging
their tensor factors. The additional minus sign in the
definition of \(B_j\) gives the stated phase.
The Gram determinant formula for exterior pairings now
gives Table~\ref{tab:kernel-minors}.

We use two symmetries and a derivative rule throughout
the proof. Simultaneously exchanging \(p_i\) with \(n_i\)
and transposing \(\mathcal K\) leaves it unchanged.
Conjugate transposition with interchange of \(z,w\)
leaves its diagonal blocks unchanged and reverses the
signs of both off-diagonal blocks. Equivalently,
\[
 \mathcal K^*=
 \begin{pmatrix}I&0\\0&-I\end{pmatrix}
 \mathcal K
 \begin{pmatrix}I&0\\0&-I\end{pmatrix},
\]
where the matrix star here includes transposition and
entrywise polarized conjugation.
By \eqref{eq:moment-recurrence}, differentiation with
respect to \(z\) shifts each positive row and each negative
column once, summing the resulting determinants.
Differentiation with respect to \(w\) shifts each negative
row and each positive column. A shift inside a prefix
duplicates an index and vanishes. In the square and
mixed determinants the two surviving boundary shifts
are equal by the exchange-transpose symmetry.

For Steps 2--4 use the common ordered list and boundary indices
\[
 \begin{gathered}
 \mathcal I=(p_0,\ldots,p_{j-2},n_0,\ldots,n_{j-2}),\\
 a=p_{j-1},\quad b=n_{j-1},\quad c=p_j,\quad d=n_j .
 \end{gathered}
\]
If \(X,Y\) are ordered lists, write \(D_{\mathcal I}(X;Y)\)
for the determinant with rows \((\mathcal I,X)\) and
columns \((\mathcal I,Y)\). An empty list is denoted by
\(\varnothing\). In these coordinates the phase factors
in Table~\ref{tab:kernel-minors} are absorbed by the reordering:
\begin{align*}
 P_{j-1}^{\mathrm{sq}}&=D_{\mathcal I}(\varnothing;\varnothing),&
 P_{j-1}^{\mathrm{rec}}&=D_{\mathcal I}(a;a)=D_{\mathcal I}(b;b),\\
 P_j^{\mathrm{sq}}&=D_{\mathcal I}(a,b;a,b),&
 \Lambda_j&=D_{\mathcal I}(a;b),\\
 B_j&=D_{\mathcal I}(a,c;a,b),&
 -\Lambda_j^*&=D_{\mathcal I}(b;a),\\
 B_j^*&=D_{\mathcal I}(b,d;a,b).
\end{align*}
For example, the last equality follows from the star
symmetry (one negative index difference), followed by
the exchange-transpose symmetry and interchange of
\(a,b\) in the column list. All the displayed lists
specify determinants in the indicated order.

\smallskip
\noindent\textup{Step 2.} \emph{Algebraic norm equation.}
The Desnanot--Jacobi identity on the common block
\(\mathcal I\) gives
\[
 \begin{split}
 &D_{\mathcal I}(\varnothing;\varnothing)
    D_{\mathcal I}(a,b;a,b)\\
 &\quad=D_{\mathcal I}(a;a)D_{\mathcal I}(b;b)
          -D_{\mathcal I}(a;b)D_{\mathcal I}(b;a).
 \end{split}
\]
Substitution of the preceding representatives proves
\eqref{eq:algebraic-norm}.

\smallskip
\noindent\textup{Step 3.} \emph{Differential norm equation.}
For the four boundary minors use the notation
\[
 \begin{array}{ll}
 \mathcal A=D_{\mathcal I}(c,b;a,b),&
 \mathcal C=D_{\mathcal I}(a,b;c,b),\\
 \mathcal D=D_{\mathcal I}(c,b;c,b),&
 \mathcal E=D_{\mathcal I}(c,d;a,b).
 \end{array}
\]
The derivative rule gives
\begin{equation}\label{eq:square-boundary-derivatives}
 \begin{gathered}
 (P_j^{\mathrm{sq}})_z=2\mathcal A,\qquad
 (P_j^{\mathrm{sq}})_w=2\mathcal C,\qquad
 (P_j^{\mathrm{sq}})_{zw}=2(\mathcal D+\mathcal E).
 \end{gathered}
\end{equation}
Indeed, the \(w\)-derivative of the \(z\)-shifted minor
\(\mathcal A\) shifts either its last negative row
\(b\mapsto d\) or its last positive column \(a\mapsto c\).
Apply Desnanot--Jacobi with the common block
\((\mathcal I,b)\) and the two extra indices \(a,c\).
It gives
\[
 P_j^{\mathrm{sq}}\mathcal D-\mathcal A\mathcal C
   =P_{j-1}^{\mathrm{rec}}\,
     D_{\mathcal I}(a,c,b;a,c,b)
   =P_{j-1}^{\mathrm{rec}}P_j^{\mathrm{rec}}.
\]
The final equality uses the exchange of the two colors.
Next fix the columns \((\mathcal I,a,b)\). The two-row
Pl\"ucker relation for the four boundary rows \(a,b,c,d\)
gives
\[
 \begin{split}
 P_j^{\mathrm{sq}}\mathcal E-\mathcal A\mathcal C
 &=D_{\mathcal I}(a,c;a,b)D_{\mathcal I}(b,d;a,b)\\
 &=B_jB_j^*,
 \end{split}
\]
where \(\mathcal C=D_{\mathcal I}(a,d;a,b)\) by the
exchange-transpose symmetry. Adding the two identities
and using \eqref{eq:square-boundary-derivatives} proves
\eqref{eq:differential-norm}.

\smallskip
\noindent\textup{Step 4.} \emph{The two source equations.}
For the \(z\)-source the shifted mixed minor is
\(D_{\mathcal I}(c;b)\); thus
\((\Lambda_j)_z=2D_{\mathcal I}(c;b)\).
On the open set where the common block
\(\mathcal K_{\mathcal I,\mathcal I}\) is invertible,
let \(s_{uv}\) denote the entries of its Schur complement.
The case of an empty block uses \(\mathcal K\) itself.
The common determinant is \(P_{j-1}^{\mathrm{sq}}\).
Each bordered minor is this determinant times the
corresponding Schur-complement minor. Consequently
\[
 \begin{aligned}
 &P_j^{\mathrm{sq}}D_{\mathcal I}(c;b)-\mathcal A\Lambda_j\\
 &=(P_{j-1}^{\mathrm{sq}})^2\{(s_{aa}s_{bb}-s_{ab}s_{ba})s_{cb}
            -(s_{ca}s_{bb}-s_{cb}s_{ba})s_{ab}\}\\
 &=(P_{j-1}^{\mathrm{sq}})^2s_{bb}(s_{aa}s_{cb}-s_{ab}s_{ca})\\
 &=P_{j-1}^{\mathrm{rec}}B_j.
 \end{aligned}
\]
Together with the factor two in the derivative rules
this proves \eqref{eq:source-plus}.

For the \(w\)-source, use \(j\ge2\) and choose
\[
 \begin{gathered}
 \mathcal I=(p_0,\ldots,p_{j-3},n_0,\ldots,n_{j-3}),\\
 a=p_{j-2},\quad b=n_{j-2},\quad c=p_{j-1},\quad d=n_{j-1}.
 \end{gathered}
\]
Adjoin \(a\) to the common list, and denote the resulting
bordered determinants by \(D_{\mathcal I,a}\).
Then
\[
 \begin{aligned}
 P_{j-1}^{\mathrm{sq}}&=D_{\mathcal I,a}(b;b),&
 \Lambda_j&=D_{\mathcal I,a}(b,c;b,d),\\
 \tfrac12(P_{j-1}^{\mathrm{sq}})_w
   &=D_{\mathcal I,a}(d;b),&
 \tfrac12(\Lambda_j)_w
   &=D_{\mathcal I,a}(d,c;b,d),\\
 P_{j-1}^{\mathrm{rec}}&=D_{\mathcal I,a}(b,d;b,d),&
 B_{j-1}&=D_{\mathcal I,a}(c;b).
 \end{aligned}
\]
Notice that the shifted mixed determinant retains the
row order \(d,c\), not \(c,d\). This fixes the sign of
the backward source. The common block \((\mathcal I,a)\) has determinant
\(P_{j-2}^{\mathrm{rec}}\). Let \(s_{uv}\) be its
Schur-complement entries. We obtain
\[
 \begin{aligned}
 &\tfrac12\{P_{j-1}^{\mathrm{sq}}(\Lambda_j)_w
            -(P_{j-1}^{\mathrm{sq}})_w\Lambda_j\}\\
 &=(P_{j-2}^{\mathrm{rec}})^2\{s_{bb}(s_{db}s_{cd}-s_{dd}s_{cb})
           -s_{db}(s_{bb}s_{cd}-s_{bd}s_{cb})\}\\
 &=-(P_{j-2}^{\mathrm{rec}})^2s_{cb}(s_{bb}s_{dd}-s_{bd}s_{db})\\
 &=-P_{j-1}^{\mathrm{rec}}B_{j-1}.
 \end{aligned}
\]
This is \eqref{eq:source-minus}. At \(j=1\), it reduces
to \((h_{00})_w=0\), with \(P_0^{\mathrm{sq}}=1\) and
\(B_0=0\). The Schur-complement calculations are polynomial
determinant identities after multiplication by the common
determinants; equivalently they are instances of the
bordered-minor identities. They therefore hold as rational
identities even at singular blocks.

\smallskip
\noindent\textup{Step 5.} \emph{The formal next square.}
For \(\ell=0\) the boundary assertion is the \(j=1\)
case just proved. For \(\ell\ge1\), in the last calculation take \(j=\ell+1\). The common
list then ends at index \(\ell-2\) and the boundary
indices are \(\ell-1,\ell\). The mixed minor
\(\Lambda_{\ell+1}\) contains positive rows and negative
columns through \(\ell\), but negative rows and positive
columns only through \(\ell-1\). A \(w\)-derivative shifts
only the latter two lists. In the lower-left block it
differentiates moments with both indices below \(\ell\),
so their derivatives use only the existing edge moments.
The new corner \(h_{\ell\ell}(z)\) in the upper-right
block is not differentiated. The derivative rule and
Step 4 apply to this formal square without introducing
any further jets. This proves the boundary assertion.
\end{proof}

At depth one the four kernels admit direct scalar formulas;
see Appendix~\ref{app:depth-one}.

\subsection{Independent saturation}
\label{subsec:minor-saturation}

The coupled equations have been established for the raw vectors.
For the degree and rigidity arguments, we now pass to their
saturated projective curves. The grade-zero components
\(\mathcal F_j\otimes\mathcal F_j\) and
\(\mathcal F_j\otimes\mathcal F_{j+1}\) show that both raw
vectors are generically nonzero. By
Corollary~\ref{cor:frenet-gradings} and
Lemma~\ref{lem:primitive-representatives}, they determine
global holomorphic projective curves.

\begin{definition}[Saturated vectors and actual degrees]
\label{def:saturated-vectors}
Let \(\mathscr L_j^{\mathrm{sq}},\mathscr L_j^{\mathrm{rec}}\) denote the saturated
tautological lines of the square and rectangular vectors,
respectively. Set
\begin{equation}\label{eq:saturated-degrees}
 D_j^{\mathrm{sq}}=-\deg\mathscr L_j^{\mathrm{sq}}=\deg[\boldsymbol{\Sigma}_j],
 \qquad
 D_j^{\mathrm{rec}}=-\deg\mathscr L_j^{\mathrm{rec}}=\deg[\boldsymbol{\Psi}_j].
\end{equation}
In a fixed affine coordinate, choose primitive polynomial
lifts \(\boldsymbol{\Sigma}_j^{\mathrm{sat}}\) and
\(\boldsymbol{\Psi}_j^{\mathrm{sat}}\) of the respective curves.
By Lemma~\ref{lem:primitive-representatives},
\begin{equation}\label{eq:independent-gauges}
 \deg\boldsymbol{\Sigma}_j^{\mathrm{sat}}=D_j^{\mathrm{sq}},\qquad
 \deg\boldsymbol{\Psi}_j^{\mathrm{sat}}=D_j^{\mathrm{rec}}.
\end{equation}
Write the raw vectors and squared norms as
\begin{equation}\label{eq:saturation-gauges}
 \begin{aligned}
 \boldsymbol{\Sigma}_j^{\mathrm{sat}}&=\chi_j^{\mathrm{sq}}
                              \boldsymbol{\Sigma}_j,
 &\boldsymbol{\Psi}_j^{\mathrm{sat}}&=\chi_j^{\mathrm{rec}}
                              \boldsymbol{\Psi}_j,\\
 P_j^{\mathrm{sq,sat}}&=\norm{\boldsymbol{\Sigma}_j^{\mathrm{sat}}}^2,
 &P_j^{\mathrm{rec,sat}}&=\norm{\boldsymbol{\Psi}_j^{\mathrm{sat}}}^2,\\
 P_j^{\mathrm{sq}}&=\frac{P_j^{\mathrm{sq,sat}}}{|\chi_j^{\mathrm{sq}}|^2},
 &P_j^{\mathrm{rec}}&=\frac{P_j^{\mathrm{rec,sat}}}{|\chi_j^{\mathrm{rec}}|^2} .
 \end{aligned}
\end{equation}
The nonzero rational scalars \(\chi_j^{\mathrm{sq}},\chi_j^{\mathrm{rec}}\)
are determined independently for each representative.
In a primitive polynomial seed gauge we take
\(\boldsymbol{\Sigma}_0^{\mathrm{sat}}=1\) and
\(\boldsymbol{\Psi}_0^{\mathrm{sat}}=f_0\).
\end{definition}

The two saturation factors need not agree, either at a fixed
depth or between adjacent depths. Under polarization the
denominators \(|\chi|^2\) become \(\chi(z)\chi^*(w)\). In
particular, the mixed pairings satisfy
\[
 \begin{aligned}
 \Lambda_j
 &=\frac{H(\boldsymbol{\Sigma}_j^{\mathrm{sat}},
   \boldsymbol{\Sigma}_{j-1}^{\mathrm{sat}})}
   {\chi_j^{\mathrm{sq}}(\chi_{j-1}^{\mathrm{sq}})^*},\\
 B_j
 &=-\frac{H(\boldsymbol{\Psi}_j^{\mathrm{sat}},
   \boldsymbol{\Psi}_{j-1}^{\mathrm{sat}})}
   {\chi_j^{\mathrm{rec}}(\chi_{j-1}^{\mathrm{rec}})^*}. 
 \end{aligned}
\]
Consequently, one cannot replace the raw pairings by saturated
pairings in the coupled equations without accounting for these
factors. We use raw quantities in the coupled identities,
saturated degrees in the global estimates, and saturated norms
when computing smooth curvature forms.

\begin{proposition}[Saturated curvature equals actual energy]
\label{prop:saturated-energy}
For every actual quaternionic layer,
\begin{equation}\label{eq:saturated-energy}
 \Delta\log P_j^{\mathrm{rec,sat}}=\norm{A'_{V_j}}_{\mathrm{HS}}^2,\qquad
 \int_{\mathbb C}\norm{A'_{V_j}}_{\mathrm{HS}}^2\,dx\,dy=\pi D_j^{\mathrm{rec}} .
\end{equation}
The quotient \(P_j^{\mathrm{rec,sat}}/(1+|z|^2)^{D_j^{\mathrm{rec}}}\)
is a smooth positive function on the sphere.
\end{proposition}

\begin{proof}
By \eqref{eq:saturation-gauges}, the difference between the
two logarithmic curvatures vanishes away from the divisor of
the rational scalar. Lemma~\ref{lem:actual-metric} gives the
actual energy there. The saturated norm is the norm of a local
nonvanishing holomorphic representative, and the actual map is
smooth. Thus both curvature forms extend smoothly over all
exceptional points, and their equality extends there as well.
No divisor mass is part of this smooth curvature identity.
The degree integral follows from Lemma~\ref{lem:polynomial-degree},
with the exact degree of the primitive rectangular lift. In the
coordinate \(\zeta=1/z\), the nonzero lift
\(\zeta^{D_j^{\mathrm{rec}}}\boldsymbol{\Psi}_j^{\mathrm{sat}}(1/\zeta)\) shows that the stated quotient
extends smoothly and positively at infinity.
\end{proof}

The actual energy is therefore controlled by the rectangular
saturated degree. The square saturated degrees will be used
for a different purpose: their gaps bound the mixed projections
that occur in the rigidity argument.

\section{Effective Divisors and Growth of the Actual Degrees}
\label{sec:degree-growth}

The degree argument must accommodate three different sources of
exceptional points: ramification of the seed, poles of the rational
moments, and common zeros of the raw graded vectors. None of these
is excluded by smoothness of the target map. We first obtain a
ramification-sensitive estimate from the middle symplectic pairing.
Next we normalize the moments in saturated prefix frames and identify
the exact effective divisors. This gives the two strict degree gaps
needed for rigidity. Appendix~\ref{app:depth-one} gives the
corresponding direct degree calculation at depth one.

\subsection{The adjacent middle pairing}

\begin{lemma}[Middle pairing and the seed degree]
\label{lem:middle-pairing}
Suppose the seed has finite symplectic class \(q\). The restriction
of \(\omega\) to \(L_q\otimes L_{q+1}\) is a nonzero
holomorphic section of \((L_q\otimes L_{q+1})^*\). If its zero
divisor is \(Z_q\), then
\begin{equation}\label{eq:middle-degree}
 d=2q+1+\sum_{i=0}^{q-1}\epsilon_{i}
          +\frac{\epsilon_{q}+\deg Z_q}{2}.
\end{equation}
In particular,
\begin{equation}\label{eq:negative-frenet-lines}
 -\deg L_i=d-2i-\sum_{a<i}\epsilon_{a}
             \ge2q-2i+1>0\quad(0\le i\le q),
\end{equation}
and \(\epsilon_{0}\le d-2q-1\).
\end{lemma}

\begin{proof}
On the common regular set, \eqref{eq:short-window} gives
\[
 \omega(f_q,f_{q+1})=(-1)^q\omega(f_0,f_0^{(2q+1)})\not\equiv0.
\]
The pairing is therefore nonzero. To check holomorphicity, use
induced-holomorphic frames for the saturated Frenet lines. Their
\(\bar\partial\)-derivatives, modulo their own connection terms,
lie in the preceding Frenet lines. The derivative of the pairing
therefore has possible extra terms only of the forms
\(\omega(L_{q-1},L_{q+1})\) and \(\omega(L_q,L_q)\).
Both vanish by the short-window identities. Hence the pairing is
holomorphic for the induced tensor-product structure. Since the
Frenet lines are smooth and the ambient form is constant, this
holomorphic section extends over the isolated ramification points.

Its zero divisor consequently has degree
\[
 \deg Z_q=-\deg L_q-\deg L_{q+1}.
\]
Iteration of \eqref{eq:frenet-degrees} gives
\[
 \deg L_q=-d+2q+\sum_{i=0}^{q-1}\epsilon_{i},\qquad
 \deg L_{q+1}=-d+2q+2+\sum_{i=0}^{q}\epsilon_{i}.
\]
Substituting these two expressions and solving for \(d\) proves
\eqref{eq:middle-degree}. For \(i\le q\), substitute the same
formula into \(-\deg L_i\); the result is
\[
 2q-2i+1+\sum_{a=i}^{q-1}\epsilon_{a}
                   +\frac{\epsilon_{q}+\deg Z_q}{2}.
\]
All the extra terms are nonnegative. This proves
\eqref{eq:negative-frenet-lines}, including the asserted bound
on the first ramification divisor. No Frenet homomorphism has been
assumed to be unramified.
\end{proof}

The middle pairing is adjacent rather than a square: the alternating
form vanishes on \(L_q\otimes L_q\). This accounts for the
shift from the middle square in the real Grassmannian argument
of \citep{jieJiaoHyperquadrics} to the constant \(2q+1\)
in \eqref{eq:middle-degree}.
It also ensures that all prefix increments used below are strictly
positive throughout the permitted range \(j\le\ell<q\).

\subsection{Saturated prefixes and effective pole divisors}

At an arbitrary point choose a holomorphic frame
\(e_0,\ldots,e_\ell\) simultaneously adapted to the saturated
prefixes \(E_1\subset\cdots\subset E_{\ell+1}\). Express the
raw jets by a lower triangular meromorphic matrix \(b=Ae\), and
normalize the moments as in Lemma~\ref{lem:minor-covariance}.

For the leading square \(\widehat h_{[j],[j]}\), define
\(\mathcal M_j^{\mathrm{sq}}\) pointwise to be the largest pole order of any of its
minors, including the zero-by-zero minor. For the rectangle
\(\widehat h_{[j],[j+1]}\), define \(\mathcal M_{j}^{\mathrm{rec}}\) in the same way.
The zero-by-zero minor makes both pole orders nonnegative. These
orders are unchanged by holomorphic invertible changes of adapted
frame, because the exterior coordinate changes and their inverses
are holomorphic. They define effective divisors, also denoted by
\(\mathcal M_j^{\mathrm{sq}},\mathcal M_{j}^{\mathrm{rec}}\). Set \(\mathcal M_0^{\mathrm{sq}}=\mathcal M_{0}^{\mathrm{rec}}=0\).

\begin{lemma}[Exact saturated degree formulas]
\label{lem:exact-degrees}
With the preceding conventions,
\begin{equation}\label{eq:exact-saturated-degrees}
 D_j^{\mathrm{sq}}=2\delta_{j-1}+\deg \mathcal M_j^{\mathrm{sq}},\qquad
 D_j^{\mathrm{rec}}=\delta_{j-1}+\delta_j+\deg \mathcal M_{j}^{\mathrm{rec}}.
\end{equation}
The effective divisors satisfy, pointwise,
\begin{equation}\label{eq:divisor-inclusions}
 \mathcal M_{j-1}^{\mathrm{sq}}\le \mathcal M_j^{\mathrm{sq}},\qquad \mathcal M_{j-1}^{\mathrm{rec}}\le \mathcal M_j^{\mathrm{sq}}\le \mathcal M_{j}^{\mathrm{rec}}.
\end{equation}
Thus all raw common zero contributions have been included in
\eqref{eq:exact-saturated-degrees}; no additional zero divisor is
silently discarded.
\end{lemma}

\begin{proof}
The covariance formula gives
\[
 \boldsymbol{\Sigma}_j(b,h)=(\det A_j)^2\boldsymbol{\Sigma}_j(e,\widehat h),\qquad
 \boldsymbol{\Psi}_j(b,h)=\det A_j\det A_{j+1}\boldsymbol{\Psi}_j(e,\widehat h).
\]
The determinants of \(A\) contain the zeros caused by ramification
of the raw jets. Passing to \(e\) removes them without imposing
any condition on their orders. The source lines of the normalized
vectors are, respectively,
\((\det E_j)^2\) and \(\det E_j\otimes\det E_{j+1}\).

In the adapted frame, every complementary exterior tensor in a fixed
grade is a distinct member of an exterior tensor frame. Its coefficient
is the corresponding signed minor of \(\widehat h\).
Consequently, after multiplication by the local equation of \(\mathcal M_j^{\mathrm{sq}}\),
at least one square coefficient is a unit if the maximal pole order
is positive. If that order is zero, the grade-zero coefficient is
one and its exterior tensor is nonzero. Hence there is no residual
common zero. The identical argument applies to the rectangular vector
with \(\mathcal M_{j}^{\mathrm{rec}}\). Different grades lie in a direct sum, so their
coordinates cannot cancel each other.

The saturated image lines are therefore isomorphic to
\[
 (\det E_j)^2\otimes\mathcal O(-\mathcal M_j^{\mathrm{sq}}),\qquad
 \det E_j\otimes\det E_{j+1}\otimes\mathcal O(-\mathcal M_{j}^{\mathrm{rec}}).
\]
Taking negatives of their degrees proves
\eqref{eq:exact-saturated-degrees}. This calculation uses a local
nonvanishing saturated frame at every point, including infinity.
It therefore includes both the apparent scalar poles in an affine
trivialization and the genuine bundle poles.

Finally, because \(A\) is lower triangular, all leading normalized
blocks are restrictions of the same normalized moment array. Every
minor of the previous square is a minor of the new square. Every
minor of the previous rectangle is also a minor of the new square,
and every square minor is a minor of the new rectangle. Taking the
largest pole order gives \eqref{eq:divisor-inclusions} at each
point. This proves both the nesting and the exact accounting of the
divisors.
\end{proof}

\begin{proposition}[Strict growth with all divisors retained]
\label{prop:strict-growth}
For every actual layer \(1\le j\le\ell<q\),
\begin{align}
 D_j^{\mathrm{sq}}-D_{j-1}^{\mathrm{sq}}&\ge2(2q-2j+3)>0,
       \label{eq:square-growth}\\
 D_j^{\mathrm{sq}}-D_{j-1}^{\mathrm{rec}}&\ge2q-2j+3>0,
       \label{eq:interlaced-growth}\\
 D_j^{\mathrm{rec}}-D_j^{\mathrm{sq}}&\ge2q-2j+1>0.
       \label{eq:rectangular-growth}
\end{align}
In particular the degrees interlace strictly:
\(D_{j-1}^{\mathrm{sq}}<D_{j-1}^{\mathrm{rec}}<D_j^{\mathrm{sq}}<D_j^{\mathrm{rec}}\), without
unramifiedness or a pole-free condition on the moments.
\end{proposition}

\begin{proof}
The determinant of a prefix is the tensor product of its successive
Frenet quotients. Hence
\[
 \delta_i-\delta_{i-1}=-\deg L_i\ge2q-2i+1
       \quad(i\le q),
\]
by Lemma~\ref{lem:middle-pairing}. Subtract the two square
degree formulas in \eqref{eq:exact-saturated-degrees}. The divisor
difference \(\deg \mathcal M_j^{\mathrm{sq}}-\deg \mathcal M_{j-1}^{\mathrm{sq}}\) is nonnegative, giving
\[
 D_j^{\mathrm{sq}}-D_{j-1}^{\mathrm{sq}}\ge2(\delta_{j-1}-\delta_{j-2})
                  \ge2(2q-2j+3).
\]
The intermediate gap follows by the same subtraction:
\[
 D_j^{\mathrm{sq}}-D_{j-1}^{\mathrm{rec}}=\delta_{j-1}-\delta_{j-2}
                      +\deg \mathcal M_j^{\mathrm{sq}}-\deg \mathcal M_{j-1}^{\mathrm{rec}}
                 \ge2q-2j+3.
\]
Similarly,
\[
 D_j^{\mathrm{rec}}-D_j^{\mathrm{sq}}=\delta_j-\delta_{j-1}
                         +\deg \mathcal M_{j}^{\mathrm{rec}}-\deg \mathcal M_j^{\mathrm{sq}}
              \ge2q-2j+1.
\]
The strict positivity follows from \(j\le\ell<q\),
with the initial gap \(D_0^{\mathrm{rec}}=d>0=D_0^{\mathrm{sq}}\).
Every discarded term is the degree of an effective divisor or a
nonnegative ramification contribution, rather than an unrecorded
exceptional-point correction.
\end{proof}

There are two distinct uses of this growth. The terminal inequality
\(D_\ell^{\mathrm{rec}}>D_\ell^{\mathrm{sq}}\) exceeds the rational height of a mixed
projection. The inequalities \(D_j^{\mathrm{sq}}>D_{j-1}^{\mathrm{sq}}\) make the backward
projection homomorphisms have negative degree. Neither use can be
replaced by a formal degree of the unsaturated raw jets.

\section{Constant Curvature and Raw Backward Rigidity}
\label{sec:rigidity}

We now assume that the actual terminal map \(V_\ell=\Phi\) is a
conformal minimal immersion of constant Gaussian curvature. The essential difficulty is that constant curvature controls only
the terminal rectangular norm, whereas the moments occur in two
independently saturated families. Roundness of the former gives
no separate roundness of the square norm or the individual
minor grades. Instead, the strict inequality
\(D_\ell^{\mathrm{rec}}>D_\ell^{\mathrm{sq}}\) provides a degree
obstruction: a mixed projection onto the terminal square line
has bounded rational height, but its derivative contains the
round rectangular norm as a factor. The coupled identities first
bound the possible cancellation order of that factor and then
force the terminal mixed kernel to vanish. Negative-degree
holomorphic projections eliminate the remaining moments.

\subsection{Terminal rounding}

\begin{lemma}[Round rational holomorphic kernel]
\label{lem:terminal-rounding}
There is a spherical affine coordinate \(z\), a constant \(c>0\),
and a nonzero rational function \(r\) such that
\begin{equation}\label{eq:terminal-round-kernel}
 P_\ell^{\mathrm{rec,sat}}(z,w)=c(1+zw)^{D_\ell^{\mathrm{rec}}},\qquad
 P_\ell^{\mathrm{rec}}(z,w)=r(z)r^*(w)P_\ell^{\mathrm{rec,sat}}(z,w).
\end{equation}
Here \(r^*(w)=\overline{r(\bar w)}\). In this coordinate,
\begin{equation}\label{eq:terminal-degree-curvature}
 g_G=\frac{2D_\ell^{\mathrm{rec}}}{(1+|z|^2)^2}|dz|^2,\qquad K_G=\frac2{D_\ell^{\mathrm{rec}}}.
\end{equation}
\end{lemma}

\begin{proof}
An immersed constant-curvature metric on the sphere has positive
curvature by Gauss--Bonnet. Its developing local isometries to the
round sphere extend globally because the metric is complete and the
sphere is simply connected. Choose the global isometry
to be orientation preserving (composing with a reflection
of the round sphere if necessary). Since the induced
metric is conformal to the original complex structure,
this isometry is biholomorphic for the corresponding
sphere complex structures. Its affine coordinate is
therefore a M\"obius coordinate on the original \(\CP^1\).
The metric is
\(c_0(1+|z|^2)^{-2}|dz|^2\).

Let \(\boldsymbol{\Psi}_\ell^{\mathrm{sat}}\) be the primitive polynomial lift of the
saturated rectangular curve. Proposition~\ref{prop:saturated-energy}
shows that the area is \(2\pi D_\ell^{\mathrm{rec}}\).
The area of the displayed round metric is \(\pi c_0\), so
\(c_0=2D_\ell^{\mathrm{rec}}\). Consequently
\[
 \Delta\log\frac{\norm{\boldsymbol{\Psi}_\ell^{\mathrm{sat}}}^2}{(1+|z|^2)^{D_\ell^{\mathrm{rec}}}}=0.
\]
The quotient is a positive smooth function on the sphere, since
both factors have the same transition weight at infinity. Its
logarithm is globally harmonic and therefore constant. Polarization
gives
\[
 H(\boldsymbol{\Psi}_\ell^{\mathrm{sat}}(z),
   \boldsymbol{\Psi}_\ell^{\mathrm{sat}}(\bar w))
       =c(1+zw)^{D_\ell^{\mathrm{rec}}}.
\]
Taking \(r=1/\chi_\ell^{\mathrm{rec}}\) in
\eqref{eq:saturation-gauges} proves
\eqref{eq:terminal-round-kernel}. The curvature follows either
from \eqref{eq:curvature-convention} or Gauss--Bonnet.
\end{proof}

\subsection{Raw valuation bounds and rational flatness}
\label{subsec:valuation-bounds}

Put \(Q=1+zw\), and let \(\nu_Q\) be the valuation along the
irreducible divisor \(Q=0\) in \(\mathbb C(z,w)\).
The polynomial \(Q\) is irreducible, for its quotient ring is
\(\mathbb C[z,z^{-1}]\). Every nonzero one-variable rational
function is a unit at the generic point of this divisor. Thus raw
and saturated kernels have the same \(Q\)-valuation, although their
ordinary divisors need not agree. The involution \(*\) preserves
\(Q\), so \(\nu_Q(R^*)=\nu_Q(R)\).

We shall use the following elementary rules. For a nonzero rational
function regular generically along \(Q\),
\begin{equation}\label{eq:valuation-rules}
 \nu_Q(R_z)\ge\nu_Q(R)-1,\qquad
 \nu_Q(R_w)\ge\nu_Q(R)-1.
\end{equation}
If \(\nu_Q(R)=v>0\), write \(R=Q^v r_0\), where \(r_0\)
is a unit at the generic point of \(Q=0\).
Since \(Q_zQ_w=Q-1\) and \(Q_{zw}=1\), differentiation
gives the exact identity
\[
 \begin{aligned}
 RR_{zw}-R_zR_w
 &=vQ^{2v-2}r_0^2
   +Q^{2v}(r_0r_{0,zw}-r_{0,z}r_{0,w}).
 \end{aligned}
\]
The derivatives of \(r_0\) are regular at the generic
point of \(Q=0\), as differentiation of a rational
function with denominator prime to \(Q\) preserves
this property. Thus the second term has order at
least \(2v\), whereas the first has order \(2v-2\).
Consequently
\begin{equation}\label{eq:logarithmic-leading-order}
 \nu_Q(RR_{zw}-R_zR_w)=2v-2.
\end{equation} Finally, if \(A,B\) have different nonnegative orders
\(a,b\), then
\begin{equation}\label{eq:wronskian-order}
 \nu_Q(AB_w-A_wB)=a+b-1.
\end{equation}
The leading coefficient is \((b-a)Q_wa_0b_0\), so cancellation
is impossible. All uses of an exact derivative order below will
include these hypotheses.

\subsubsection{A bounded rational flatness principle}

\begin{lemma}[Bounded rational flatness]\label{lem:rational-flatness}
Let \(w_0=-1/z\), and let
\(R\in\mathbb C(z)(w)\) be regular at \(w_0\). Suppose \(R\)
can be represented by a numerator and denominator of degrees at most
\(L\) in \(w\). If
\begin{equation}\label{eq:flatness-bound}
 \nu_Q(R_w)+1>L,
\end{equation}
then \(R\in\mathbb C(z)\), or equivalently \(R_w=0\).
\end{lemma}

\begin{proof}
Cancel the common factors of a numerator and denominator over
\(\mathbb C(z)\). Since \(R\) is regular at \(w_0\), its reduced
denominator is nonzero there. Write it as \(P/B\), with
\(\deg P,\deg B\le L\). If \(R\) is not constant in \(w\),
then
\[
 R-R(w_0)=\frac{P(w)B(w_0)-P(w_0)B(w)}{B(w)B(w_0)}
\]
has a nonzero numerator of degree at most \(L\). In characteristic
zero its order at \(w_0\) is \(\nu_Q(R_w)+1\). This cannot
exceed the degree of that numerator, contradicting
\eqref{eq:flatness-bound}. The local parameter \(w-w_0\)
differs from \(Q\) by the unit \(z\), so the orders used here
are exactly the \(Q\)-orders.
\end{proof}

This principle is a degree obstruction, not a maximum principle for
the target map. Its usefulness depends on a bound for the actual
rational height after all scalar cancellations, rather than a formal
degree assigned to an unsaturated source expression.

\subsection{Valuation descent and terminal vanishing}

For the all-depth argument write
\begin{equation}\label{eq:all-depth-orders}
 \mu_j^{\mathrm{sq}}=\nu_Q(P_j^{\mathrm{sq}}),\qquad \mu_j^{\mathrm{rec}}=\nu_Q(P_j^{\mathrm{rec}}),\qquad
 b_j^{\mathrm{rec}}=\nu_Q(B_j)\quad\hbox{when }B_j\ne0.
\end{equation}
For \(\Lambda_j\ne0\), we similarly put
\(b_j^{\mathrm{sq}}=\nu_Q(\Lambda_j)\).
These are raw-kernel orders, not the actual degrees \(D_j^{\mathrm{sq}},D_j^{\mathrm{rec}}\).
They are finite and nonnegative when the relevant kernel is nonzero,
since all raw denominators separate into factors of a single variable.
In particular \(\mu_0^{\mathrm{sq}}=0\), and the terminal rounding gives
\(\mu_\ell^{\mathrm{rec}}=D_\ell^{\mathrm{rec}}\).

\begin{lemma}[Terminal deviation order]\label{lem:valuation-descent}
If \(\mu_j^{\mathrm{rec}}>\mu_j^{\mathrm{sq}}\) and \(B_j\ne0\), then
\begin{equation}\label{eq:deviation-order-bound}
 b_j^{\mathrm{rec}}\ge \mu_j^{\mathrm{sq}}-1.
\end{equation}
\end{lemma}

\begin{proof}
Suppose instead that \(b_j^{\mathrm{rec}}\le \mu_j^{\mathrm{sq}}-2\). Then \(\mu_j^{\mathrm{sq}}\ge2\).
The left side of \eqref{eq:differential-norm} has exact order
\(2\mu_j^{\mathrm{sq}}-2\), whereas the term \(2B_jB_j^*\) has the smaller
order \(2b_j^{\mathrm{rec}}\). It must cancel with the other right-hand term.
Consequently
\begin{equation}\label{eq:descent-first-relation}
 \mu_{j-1}^{\mathrm{rec}}+\mu_j^{\mathrm{rec}}=2b_j^{\mathrm{rec}},\qquad
 0\le \mu_{j-1}^{\mathrm{rec}}<b_j^{\mathrm{rec}}<\mu_j^{\mathrm{sq}}<\mu_j^{\mathrm{rec}}.
\end{equation}

The source-plus equation has nonzero right side, so
\(\Lambda_j\ne0\), so \(b_j^{\mathrm{sq}}\) is finite.
The derivative lower bounds in \eqref{eq:valuation-rules} imply
\[
 \mu_{j-1}^{\mathrm{rec}}+b_j^{\mathrm{rec}}\ge \mu_j^{\mathrm{sq}}+b_j^{\mathrm{sq}}-1,
 \qquad
 b_j^{\mathrm{sq}}\le \mu_{j-1}^{\mathrm{rec}}+b_j^{\mathrm{rec}}-\mu_j^{\mathrm{sq}}+1\le \mu_{j-1}^{\mathrm{rec}}-1.
\]
If the last upper bound is negative there is already a contradiction.
Otherwise \(b_j^{\mathrm{sq}}<\mu_{j-1}^{\mathrm{rec}}\), so in
\eqref{eq:algebraic-norm} the term
\(\Lambda_j\Lambda_j^*\) is the unique lowest-order term.
It follows that
\[
 \mu_{j-1}^{\mathrm{sq}}+\mu_j^{\mathrm{sq}}=2b_j^{\mathrm{sq}}.
\]
In view of \eqref{eq:descent-first-relation}, this yields
\(\mu_{j-1}^{\mathrm{sq}}<b_j^{\mathrm{sq}}<\mu_{j-1}^{\mathrm{rec}}\).

The two orders on the left of the source-minus equation are now
different before differentiation. Formula
\eqref{eq:wronskian-order} makes their difference have exact
order \(\mu_{j-1}^{\mathrm{sq}}+b_j^{\mathrm{sq}}-1\). In particular its right-hand side
is nonzero, and
\[
 B_{j-1}\ne0,\qquad
 b_{j-1}^{\mathrm{rec}}=\mu_{j-1}^{\mathrm{sq}}+b_j^{\mathrm{sq}}-1-\mu_{j-1}^{\mathrm{rec}}\le \mu_{j-1}^{\mathrm{sq}}-2,
 \qquad \mu_{j-1}^{\mathrm{rec}}>\mu_{j-1}^{\mathrm{sq}}.
\]
Thus the entire contrary hypothesis propagates to the preceding
layer, with the same strict inequalities. Iterating reaches the
source-minus equation at \(j=1\), which would require
\(B_0\ne0\). This contradicts its definition. Hence
\eqref{eq:deviation-order-bound} holds.
\end{proof}

The role of this descent is to control the loss of vanishing
order caused by division by the square norm. In particular,
the bound applies at the terminal layer by strict degree
growth and terminal rounding.

\subsubsection{The formal next square}

The source-minus equation naturally differentiates a mixed
projection between successive square lines. At the terminal
layer there is no next actual square, but adjoining one
arbitrary holomorphic corner to the terminal rectangle
gives the requisite algebraic minor. Its projection
onto the terminal square line has \(w\)-height at most
\(D_\ell^{\mathrm{sq}}\), regardless of the degree of the
new corner. Moreover its \(w\)-derivative contains
\(P_\ell^{\mathrm{rec}}B_\ell\). This is the point at which
the strict degree gap between the two families enters
the rigidity proof.

\begin{theorem}[Terminal rational flatness]
\label{thm:terminal-vanishing}
For a constant-curvature immersed terminal map of any finite depth,
\begin{equation}\label{eq:terminal-B-zero}
 B_\ell\equiv0.
\end{equation}
At depth zero we use the convention \(B_0=0\).
\end{theorem}

\begin{proof}
Assume \(\ell\ge1\). By strict degree growth and terminal rounding,
\begin{equation}\label{eq:terminal-gap}
 \mu_\ell^{\mathrm{rec}}=D_\ell^{\mathrm{rec}}>D_\ell^{\mathrm{sq}}.
\end{equation}
Complete the terminal rectangle to a formal square by setting
\(h_{\ell\ell}=0\), and form the auxiliary rational vector
\(\boldsymbol{\Sigma}_{\ell+1}\) in the square ambient space. Define
\begin{equation}\label{eq:formal-projection}
 \mathcal W=\frac{\Lambda_{\ell+1}}{P_\ell^{\mathrm{sq}}}
       =\frac{H(\boldsymbol{\Sigma}_{\ell+1},\boldsymbol{\Sigma}_\ell)}{P_\ell^{\mathrm{sq}}}.
\end{equation}
Changing the new corner changes \(\Lambda_{\ell+1}\) by
that change times \(P_\ell^{\mathrm{sq}}\), by expansion at
the corner in Table~\ref{tab:kernel-minors}. Thus it changes
\(\mathcal W\) by a function of \(z\) alone.
The boundary case of \eqref{eq:source-minus} gives the exact source
\begin{equation}\label{eq:formal-projection-source}
 \mathcal W_w=-\frac{2P_\ell^{\mathrm{rec}} B_\ell}{(P_\ell^{\mathrm{sq}})^2}.
\end{equation}
By Proposition~\ref{prop:adjacent-identities}, this identity
uses only the existing jets \(f_0,\ldots,f_0^{(\ell)}\) and edge
moments. It remains valid at the maximal depth \(\ell=q-1\),
without any additional isotropy condition.

Let \(\boldsymbol{\Sigma}_\ell^{\mathrm{sat}}\) be the primitive polynomial square lift of
degree \(D_\ell^{\mathrm{sq}}\) from \eqref{eq:independent-gauges}.
Since \(\boldsymbol{\Sigma}_\ell\) is a rational scalar multiple of
\(\boldsymbol{\Sigma}_\ell^{\mathrm{sat}}\), cancellation in the second slot of
\eqref{eq:formal-projection} gives
\begin{equation}\label{eq:projection-height}
 \mathcal W=
 \frac{H(\boldsymbol{\Sigma}_{\ell+1}(z),\boldsymbol{\Sigma}_\ell^{\mathrm{sat}}(\bar w))}
      {H(\boldsymbol{\Sigma}_\ell(z),\boldsymbol{\Sigma}_\ell^{\mathrm{sat}}(\bar w))}.
\end{equation}
As a function in \(\mathbb C(z)(w)\), its numerator and
denominator have degrees at most \(D_\ell^{\mathrm{sq}}\). The degree of the formal
new square affects only coefficients in \(\mathbb C(z)\),
not this \(w\)-height. This is the essential advantage of using
a mixed projection rather than its norm.

Suppose \(B_\ell\ne0\), and use the orders \(\mu_\ell^{\mathrm{sq}}=\nu_Q(P_\ell^{\mathrm{sq}})\) and \(b_\ell^{\mathrm{rec}}=\nu_Q(B_\ell)\).
The polynomial-degree lemma gives \(0\le \mu_\ell^{\mathrm{sq}}\le D_\ell^{\mathrm{sq}}<D_\ell^{\mathrm{rec}}\), and
Lemma~\ref{lem:valuation-descent} gives \(b_\ell^{\mathrm{rec}}\ge \mu_\ell^{\mathrm{sq}}-1\).
Therefore \eqref{eq:formal-projection-source} implies
\begin{equation}\label{eq:projection-derivative-order}
 \nu_Q(\mathcal W_w)=D_\ell^{\mathrm{rec}}+b_\ell^{\mathrm{rec}}-2\mu_\ell^{\mathrm{sq}}\ge D_\ell^{\mathrm{rec}}-\mu_\ell^{\mathrm{sq}}-1\ge0.
\end{equation}
A rational function with a pole at \(w_0=-1/z\) has a derivative
with a pole there in characteristic zero. Thus \(\mathcal W\)
is regular at that point.

The denominator in \eqref{eq:projection-height} has exact
\(Q\)-order \(\mu_\ell^{\mathrm{sq}}\); its numerator must consequently contain
at least \(Q^{\mu_\ell^{\mathrm{sq}}}\). Cancel these factors. The numerator and
denominator then have degrees at most \(D_\ell^{\mathrm{sq}}-\mu_\ell^{\mathrm{sq}}\), and the latter
does not vanish at \(w_0\). By
\eqref{eq:projection-derivative-order},
\[
 \nu_Q(\mathcal W_w)+1\ge D_\ell^{\mathrm{rec}}-\mu_\ell^{\mathrm{sq}}>D_\ell^{\mathrm{sq}}-\mu_\ell^{\mathrm{sq}}.
\]
Bounded rational flatness forces \(\mathcal W_w=0\), in
contradiction with the nonzero right side of
\eqref{eq:formal-projection-source}. This proves
\eqref{eq:terminal-B-zero}.
\end{proof}

\subsection{Reverse rigidity in the raw gauge}

\begin{lemma}[Negative-degree backward projection]
\label{lem:backward-projection}
If \(B_j=0\) at a layer with \(D_j^{\mathrm{sq}}>D_{j-1}^{\mathrm{sq}}\), then
\(\Lambda_j=0\) and \(B_{j-1}=0\).
\end{lemma}

\begin{proof}
Consider the orthogonal projection from the saturated square line
\(\mathscr L_{j-1}^{\mathrm{sq}}\) to \(\mathscr L_j^{\mathrm{sq}}\). In raw frames
its coefficient is
\[
 \frac{H(\boldsymbol{\Sigma}_{j-1},\boldsymbol{\Sigma}_j)}{P_j^{\mathrm{sq}}}
       =\frac{\Lambda_j^*}{P_j^{\mathrm{sq}}}.
\]
The source-plus equation, with \(B_j=0\), says
\(\partial_z(\Lambda_j/P_j^{\mathrm{sq}})=0\). Its conjugate says that the
displayed projection coefficient is holomorphic wherever the raw
frames are valid. Multiplication by the nonvanishing holomorphic
changes to primitive frames preserves that holomorphicity.

The projection between the two smooth saturated lines is globally
smooth. Thus in a nonvanishing holomorphic frame near an exceptional
point its coefficient is bounded and holomorphic off the point;
the removable singularity theorem extends it holomorphically across
the point. It is a global holomorphic section of
\(\Hom(\mathscr L_{j-1}^{\mathrm{sq}},\mathscr L_j^{\mathrm{sq}})\), whose degree is
\[
 \deg\mathscr L_j^{\mathrm{sq}}-\deg\mathscr L_{j-1}^{\mathrm{sq}}=D_{j-1}^{\mathrm{sq}}-D_j^{\mathrm{sq}}<0.
\]
A negative-degree holomorphic line on \(\CP^1\) has no nonzero
holomorphic sections. The projection is therefore zero, so
\(\Lambda_j=0\). The source-minus equation then gives
\(P_{j-1}^{\mathrm{rec}}B_{j-1}=0\). The norm kernel \(P_{j-1}^{\mathrm{rec}}\) is not
identically zero, which proves \(B_{j-1}=0\).
\end{proof}

\begin{theorem}[Reverse rigidity in the raw gauge]\label{thm:backward-rigidity}
Every finite-isotropy constant-curvature conformal minimal immersion
has a totally faithful canonical tower. In the moment coordinates,
all free diagonal data and all entries in every actual moment
rectangle vanish. Equivalently,
\begin{equation}\label{eq:all-deviations-zero}
 B_j=\Lambda_j=0\quad(1\le j\le\ell),\qquad
 V_j=\Span(f_j,Jf_j)\quad(0\le j\le\ell).
\end{equation}
\end{theorem}

\begin{proof}
The terminal vanishing theorem starts the induction with
\(B_\ell=0\). Proposition~\ref{prop:strict-growth} supplies
the strict square degree inequality at every stage, so
Lemma~\ref{lem:backward-projection} iterates to give all the
kernel vanishings in \eqref{eq:all-deviations-zero}.

To translate this statement into actual parameters, first note that
\(\Lambda_1=h_{00}\), so the first diagonal is zero. Suppose
the diagonals through \(h_{j-2,j-2}\) have already vanished.
The moment recurrence then makes every entry of the leading
\(j\)-square vanish except possibly \(h_{j-1,j-1}\): an entry
off that corner is a differential expression in diagonals of smaller
index. In the square grading the only component that can pair with
the grade-zero vector \(\boldsymbol{\Sigma}_{j-1}\) is consequently
\[
 h_{j-1,j-1}\,
 f_{0,[j-1]}\otimes f_{0,[j-1]}.
\]
Its sign is positive, and hence
\[
 \Lambda_j=h_{j-1,j-1}\tau_{j-1}^2.
\]
On the regular set \(\tau_{j-1}\ne0\); thus the next diagonal
is zero as well. Induction eliminates all free diagonals. The same
recurrence eliminates the edge column of each actual rectangle.

With zero moments, \(W_j\) is the ordinary prefix
\(\Span(f_0,\ldots,f_0^{(j-1)})\). Its orthogonal complement in
\((E_{j+1}\oplus JE_{j+1})\), after adjoining its \(J\)-image, is exactly
\(\Span(f_j,Jf_j)\). Proposition~\ref{prop:actual-graph}
then identifies both half-steps with the faithful Frenet replacements.
The statement also covers depth zero, where there are no free
diagonals to eliminate.
\end{proof}

At depth two the successive vanishing statements reduce to
\(B_2=0\), then \(\Lambda_2=B_1=0\), and finally
\(\Lambda_1=0\). In the moment rectangle
\eqref{eq:example-rectangle2}, this gives
\(h_{00}=\Lambda_1=0\) and
\(h_{11}\tau_1^2=\Lambda_2=0\).
For depth one, Appendix~\ref{app:depth-one} gives a direct
scalar proof of rigidity.

\section{Veronese Representation and Automatic Unramifiedness}
\label{sec:veronese}

After raw backward rigidity, the terminal quaternionic plane is
\(\Span(f_\ell,Jf_\ell)\). We must still identify the holomorphic
seed. Constant curvature of a general quaternionic plane did not
justify applying a complex projective rigidity theorem to a retained
line. Instead, faithfulness now expresses the actual rectangular
potential as a product of two ordinary osculating norms. Unique
factorization and the prefix Jacobi identity descend from that product
to the seed itself.

\subsection{From the terminal product to the seed kernel}

\begin{lemma}[Descent of round osculating kernels]
\label{lem:round-prefix-descent}
Suppose a faithful tower has an immersed terminal map of constant
curvature.
In its terminal spherical coordinate, the primitive holomorphic seed
lift satisfies
\begin{equation}\label{eq:round-seed}
 H(f_0(z),f_0(\bar w))=C(1+zw)^d,\qquad C>0.
\end{equation}
In particular, the roundness of the seed is a consequence, not an
input, of the terminal metric condition.
\end{lemma}

\begin{proof}
When all moments vanish, only grade zero remains in the rectangular
vector. Thus
\begin{equation}\label{eq:faithful-rectangular-norm}
 \boldsymbol{\Psi}_\ell=\mathcal F_\ell\otimes\mathcal F_{\ell+1},\qquad
 P_\ell^{\mathrm{rec}}=\tau_\ell\tau_{\ell+1}.
\end{equation}
If \(\ell=0\), this says \(P_0^{\mathrm{rec}}=\tau_1=\norm{f_0}^2\),
and terminal rounding proves the assertion directly. Assume
\(\ell\ge1\).

Independently saturate the two exterior factors in
\eqref{eq:faithful-rectangular-norm}. Their primitive polynomial
lifts are nonvanishing, including in the appropriate frame at
infinity, so their tensor product is also primitive. Locally, the
common zero divisor of the raw tensor product is exactly the sum
of the two common zero divisors. Therefore the saturated terminal
norm is, up to a positive constant, the product of the two saturated
prefix norms. By Lemma~\ref{lem:terminal-rounding}, this product
is a power of \(Q=1+zw\).

The two saturated norms are Hermitian polynomials of bidegrees
\((\delta_{\ell-1},\delta_{\ell-1})\) and
\((\delta_\ell,\delta_\ell)\). Since \(Q\) is irreducible
in \(\mathbb C[z,w]\), unique factorization makes each of them
a positive constant times the corresponding integral power of \(Q\).
Restoring the separate raw scalars gives
\[
 \tau_k=c_k r_k(z)r_k^*(w)Q^{\delta_{k-1}}
       \quad(k=\ell,\ell+1).
\]

We next descend using the polarized identity
\begin{equation}\label{eq:polarized-prefix-jacobi}
 \tau_k(\tau_k)_{zw}-(\tau_k)_z(\tau_k)_w
       =\tau_{k-1}\tau_{k+1}.
\end{equation}
This is the rational continuation of
\eqref{eq:prefix-curvature}, or the two-by-two Jacobi identity
for the jet Gram determinant. If
\(\tau_k=c r(z)r^*(w)Q^{\delta_{k-1}}\), its left side is
\begin{equation}\label{eq:round-prefix-jacobi}
 c^2\delta_{k-1}\,r(z)^2r^*(w)^2Q^{2\delta_{k-1}-2}.
\end{equation}
The exponent \(\delta_{k-1}\) is positive throughout the
prefix range in question: its successive increments are positive
by \eqref{eq:negative-frenet-lines}. The left side is therefore
nonzero. If \(\tau_{k+1}\) has only the mixed irreducible factor
\(Q\), then division in \eqref{eq:polarized-prefix-jacobi}
shows that \(\tau_{k-1}\) also has no other mixed factor.
One-variable factors are kept as separate rational scalars.
Starting with \(k=\ell\) and continuing downward reaches
\(\tau_1\).

For completeness, a primitive Hermitian polynomial norm cannot have
a nonconstant one-variable factor. If \(z-z_0\) divided that
norm, its value at \(z_0\) would pair the vector \(f_0(z_0)\)
to zero with every coefficient vector of \(f_0\). Since
\(f_0(z_0)\) belongs to their span, it would have norm zero.
This contradicts primitivity. Conjugation excludes the corresponding
\(w\)-factors, and the homogeneous interpretation gives the same
statement at infinity. Thus the primitive seed norm is a constant
times a pure power of \(Q\). Its exact bidegree is \((d,d)\),
so that power is \(d\), proving \eqref{eq:round-seed}.
\end{proof}

\begin{theorem}[Veronese representation in the seed span]
\label{thm:veronese-representation}
Let \(\Phi:\mathbb S^2\to\HP^{n-1}\) be a constant-curvature
conformal minimal immersion of finite isotropy order \(2s\), with
canonical depth \(\ell\). If \(\CP^m\) is the projective span
of its holomorphic seed, then the seed degree equals \(m\).
There are a spherical affine coordinate and a complex linear
isometric embedding \(U:\mathbb C^{m+1}\hookrightarrow V\) such
that
\begin{equation}\label{eq:veronese-seed}
 f_0=\sqrt C\,UV_0^{(m)},
\end{equation}
where \(V_0^{(m)}\) is the standard Veronese lift
\eqref{eq:standard-veronese-seed}, and
\begin{equation}\label{eq:quaternionic-veronese}
 \begin{aligned}
  V_j&=\Span(UV_j^{(m)},JUV_j^{(m)}),&&0\le j\le\ell,\\
  U_j&=\Span(UV_{j+1}^{(m)},JUV_j^{(m)}),&&0\le j<\ell.
 \end{aligned}
\end{equation}
Here \(V_j^{(m)}\), distinguished by its superscript from the
plane \(V_j\), is the monic Frenet vector of \(V_0^{(m)}\).
The embedded seed retains the class condition
\eqref{eq:seed-class}, and
\begin{equation}\label{eq:veronese-dimension-range}
 2(s+\ell)+1\le m\le2n-1.
\end{equation}
\end{theorem}

\begin{proof}
Theorem~\ref{thm:backward-rigidity} makes the tower faithful.
Lemma~\ref{lem:round-prefix-descent} then gives the seed norm
\(C(1+zw)^d\). Lemma~\ref{lem:recognize-veronese}
identifies the projective span with \(\CP^d\), so \(m=d\),
and gives the constant complex linear isometric embedding \(U\)
in \eqref{eq:veronese-seed}. In particular, in a primitive
polynomial lift \(f_0=\sum_{i=0}^m u_i z^i\) the coefficient
relations are
\begin{equation}\label{eq:veronese-coefficients}
 H(u_i,u_k)=C\binom mi\delta_{ik}.
\end{equation}
The Frenet recursion gives \(f_j=\sqrt C\,UV_j^{(m)}\).
Faithfulness now implies \eqref{eq:quaternionic-veronese}.

The lower bound in \eqref{eq:veronese-dimension-range} follows
from \eqref{eq:middle-degree}, with \(q=s+\ell\); the upper
bound follows from the existence of \(m+1\) orthogonal nonzero
vectors in \(V\). Finally, \(U\) has been obtained from the
original seed, not chosen arbitrarily. Consequently its symplectic
pairings still satisfy the original finite-class condition.
The restrictions on this embedding will be made algebraic in
Section~\ref{sec:symplectic-gram}.
\end{proof}

\subsection{Frenet norms, actual degrees, and curvature}

\begin{proposition}[Veronese metric and automatic seed unramifiedness]
\label{prop:veronese-metric}
For the monic normalization in \eqref{eq:veronese-seed},
\begin{equation}\label{eq:veronese-norms}
 \norm{f_j}^2=C\frac{m!\,j!}{(m-j)!}
                     (1+|z|^2)^{m-2j},\qquad
 \lambda_j=\frac{(j+1)(m-j)}{(1+|z|^2)^2}.
\end{equation}
Every nonterminal map of the seed Frenet sequence is unramified.
The actual graded degrees of the faithful tower are
\begin{equation}\label{eq:faithful-degrees}
 D_j^{\mathrm{sq}}=2j(m-j+1),\qquad
 D_j^{\mathrm{rec}}=(2j+1)m-2j^2.
\end{equation}
The terminal metric and both curvature normalizations are
\begin{equation}\label{eq:final-metric}
 g_G=\frac{2\bigl((2\ell+1)m-2\ell^2\bigr)}
                 {(1+|z|^2)^2}|dz|^2,
\end{equation}
\begin{equation}\label{eq:final-curvature}
 \boxed{K_G=\frac2{(2\ell+1)m-2\ell^2},\qquad
 K_{\mathbb H}=\frac4{(2\ell+1)m-2\ell^2}.}
\end{equation}
\end{proposition}

\begin{proof}
By Proposition~\ref{prop:standard-veronese} and
Theorem~\ref{thm:veronese-representation}, the recovered
seed satisfies \eqref{eq:veronese-norms}, and every one of
its nonterminal Frenet arrows is unramified.
This is a conclusion of the rigidity argument, not an
assumption on the original seed.
Corollary~\ref{cor:unramified-prefix-degrees} gives
\(\deg L_i=-m+2i\) and \(\delta_{j-1}=j(m-j+1)\).
All moments vanish, hence the pole divisors \(\mathcal M_j^{\mathrm{sq}},\mathcal M_{j}^{\mathrm{rec}}\) vanish.
Substitution in \eqref{eq:exact-saturated-degrees} gives
\eqref{eq:faithful-degrees}.

Finally \(P_\ell^{\mathrm{rec}}=\tau_\ell\tau_{\ell+1}\), and
\eqref{eq:prefix-curvature} gives
\[
 e_G=2(\lambda_{\ell-1}+\lambda_\ell)
 =\frac{2\bigl(\ell(m-\ell+1)+(\ell+1)(m-\ell)\bigr)}
              {(1+|z|^2)^2}.
\]
The expression in parentheses is
\((2\ell+1)m-2\ell^2\), proving \eqref{eq:final-metric}.
Equation \eqref{eq:curvature-convention} and the scaling
\eqref{eq:normalizations} prove \eqref{eq:final-curvature}.
\end{proof}

\begin{proposition}[Automatic target unramifiedness]
\label{prop:target-automatic-unramifiedness}
Let a harmonic sphere \(\Phi\) be given by the Veronese
representation
\[
 \Phi=\Span(UV_\ell^{(m)},JUV_\ell^{(m)})
\]
with seed of finite symplectic class \(q>\ell\). Write \(L_i=[UV_i^{(m)}]\)
and \(\Phi_\alpha=G^{(\alpha)}(\Phi)\). The actual forward
Gauss sequence is
\begin{align}
 \Phi_\alpha&=L_{\ell+\alpha}\oplus JL_{\ell-\alpha},
    &&0\le\alpha\le\ell,\label{eq:target-gauss-pairs}\\
 \Phi_{\ell+h}&=L_{2\ell+h},
    &&1\le h\le m-2\ell,\label{eq:target-gauss-tail}
\end{align}
and \(\Phi_{m-\ell+1}=0\). The backward sequence is
\(\Phi_{-\alpha}=J\Phi_\alpha\). All nonterminal arrows
in both sequences are unramified in the sense of
Definition~\ref{def:unramified}; in particular the target
\(\Phi\) is totally unramified.
\end{proposition}

\begin{proof}
By the assumed representation,
\(\Phi_0=L_\ell\oplus JL_\ell\).
Since \(\ell<q\), we have \(2\ell+1\le2q\) and
\(2\ell+1<m\). For a layer in
\eqref{eq:target-gauss-pairs}, put \(a=\ell+\alpha\),
\(b=\ell-\alpha\). Then \(a+b=2\ell\).
The short-window orthogonality
\eqref{eq:short-window} makes \(f_{a+1}\) orthogonal to
\(Jf_b\), and, when \(b>0\), makes \(Jf_{b-1}\)
orthogonal to \(f_a\). The two new lines are also
orthogonal to one another, since their indices sum
to \(2\ell\). Thus the Frenet equations give the actual
forward normal columns
\[
 A'_{\Phi_\alpha}f_a=f_{a+1},\qquad
 A'_{\Phi_\alpha}(Jf_b)=-\lambda_{b-1}Jf_{b-1}
\]
with the second column zero for \(b=0\). This proves
\eqref{eq:target-gauss-pairs} inductively and gives
\(\Phi_{\ell+1}=L_{2\ell+1}\). The remaining forward
sequence is the ordinary rank-one Frenet tail, giving
\eqref{eq:target-gauss-tail} and the zero terminal bundle.

In unitary frames the squared singular values of the
rank-two arrows are
\(\lambda_{\ell+\alpha}\) and
\(\lambda_{\ell-\alpha-1}\), for \(0\le\alpha<\ell\).
At \(\alpha=\ell\) the rank-one arrow has squared
singular value \(\lambda_{2\ell}\). Each later
nonterminal arrow has squared singular value
\(\lambda_{\ell+\alpha}\).
All these densities are positive in both affine charts
by the standard Veronese formulas
\eqref{eq:standard-veronese-norms}.
Thus their full-row-rank determinant densities in
\eqref{eq:unramified-density} are nowhere zero; the
rank drop from two to one is not a ramification point.
Finally \eqref{eq:J-Gauss-sequences} and
\eqref{eq:J-normal-forms} give the same assertion
for the backward arrows. This proves total
unramifiedness of the target, including depth zero.
\end{proof}

\begin{remark}[Unramified arrows and first returns]
\label{rem:return-map-zeros}
Total unramifiedness in Definition~\ref{def:unramified}
concerns the ranks of the Gauss arrows. The first return map
may still vanish at isolated points. Indeed, put
\(r=2(q-\ell)\). All the nonterminal forward arrows up to
\(\Phi_{r+1}\) are surjective by
Proposition~\ref{prop:target-automatic-unramifiedness}.
Thus the first closing map \(c'_r(\Phi)\) in
\eqref{eq:closing-map} vanishes at a point precisely when
the projection of \(\Phi_{r+1}\) onto \(\Phi_0\) is zero there.
By \eqref{eq:target-gauss-pairs}--\eqref{eq:target-gauss-tail},
the only possibly nonzero pairing in this projection is
\[
 \omega(f_{2q-\ell+1},f_\ell).
\]
If the return stage is still of rank two, its negative
Frenet line is orthogonal to \(\Phi_0\) by the short-window
identities. The displayed pairing equals
\(\omega(f_q,f_{q+1})\) up to sign in the monic frames,
by \eqref{eq:short-window}. Since the Veronese seed is
unramified, these local frames are nonvanishing in
adapted affine charts. Hence the return vanishes precisely
on the support of the middle-pairing divisor \(Z_q\).
By \eqref{eq:middle-degree} and \(d=m\), this divisor has degree
\[
 \deg Z_q=2(m-2q-1).
\]
In particular, when \(m>2q+1\), the first return has zeros,
although all the Gauss arrows are unramified. Its
saturated image line remains well defined.
This divisor description agrees with the first-return norm
calculation in \citet[Section~5, Theorem~5.1]{jiao2022minimal},
where the exponent \(2d-4p-6\) becomes \(2(m-2q-1)\)
under \(d=m,\ p=q-1\).
\end{remark}

\subsection{The recovered horizontal projective line}

\begin{corollary}[Horizontal projective realization]
\label{cor:horizontal-realization}
The complex line \(\mathbb C UV_\ell^{(m)}\) is horizontal for
the twistor projection. It is a conformal minimal immersion in the
projective span of the seed, and its twistor projection is the
original quaternionic map.
\end{corollary}

\begin{proof}
The recovered seed is \(f_0=\sqrt C\,UV_0^{(m)}\) and
retains its symplectic class \(q=s+\ell>\ell\).
Lemma~\ref{lem:horizontal-frenet-layers} therefore applies
to \(L_\ell=\mathbb C UV_\ell^{(m)}\).
By Proposition~\ref{prop:standard-veronese}, this line is
a conformal minimal immersion in the projective span of
the seed; its induced metric is positive everywhere.
Faithfulness and \eqref{eq:twistor-projection} give
\(\pi(L_\ell)=\Span(f_\ell,Jf_\ell)=V_\ell=\Phi\).

\end{proof}

\begin{corollary}[Automatic seed contact]\label{cor:seed-contact}
In the terminal spherical coordinate the primitive seed kernel has
exact contact
\begin{equation}\label{eq:automatic-seed-contact}
 \nu_Q\bigl(H(f_0(z),f_0(\bar w))\bigr)=m
       \ge2q+1\ge2\ell+3.
\end{equation}
\end{corollary}

\begin{proof}
The round seed kernel is \(C Q^m\), by
Theorem~\ref{thm:veronese-representation}. A change back to a
raw seed lift multiplies it by separated rational factors, which
are units along \(Q\), so the contact remains \(m\).
The dimension bound gives \(m\ge2q+1\); since
\(q=s+\ell\) and \(s\ge1\), this is at least \(2\ell+3\).

\end{proof}

\section{Symplectic Gram Data, Converse, and Examples}
\label{sec:symplectic-gram}

The intrinsic seed is now a Veronese curve, but the isometric
embedding \(U\) is not arbitrary. Its position relative to \(J\)
controls the first symplectic return and quaternionic fullness.
Skew-symmetric compressions of the symplectic form and
their singular-value constraints were studied systematically
in \citep{jiao2022minimal}, where the horizontal Veronese
constructions include irreducible layers.
For completeness, we formulate their algebraic conditions
using polynomial kernels and doubled Gram matrices,
in a form adapted to the rigidity theorem. This also
parallels the real Gram description in
\citet[Section~8]{jieJiaoHyperquadrics}.
We then give the converse, conclude the classification,
and compare the low-depth consequences with earlier results.

\subsection{Finite class as divisibility of a polynomial kernel}

Choose a standard unitary basis of \(V\) in which
\begin{equation}\label{eq:standard-J}
 Jv=\Omega\overline v,\qquad
 \Omega=\begin{pmatrix}0&-I_n\\ I_n&0\end{pmatrix}.
\end{equation}
Then \(\omega(v,w)=v^{\transp}\Omega w\). For a complex
isometric embedding \(U:\mathbb C^{m+1}\hookrightarrow V\), set
\begin{equation}\label{eq:symplectic-gram}
 \Omega_U=U^{\transp}\Omega U.
\end{equation}
This convention uses ordinary transpose, not Hermitian adjoint.

\begin{proposition}[Symplectic Gram criterion]
\label{prop:symplectic-gram}
The matrix \(\Omega_U\) is skew-symmetric and is a contraction:
\begin{equation}\label{eq:skew-contraction}
 \Omega_U^{\transp}=-\Omega_U,\qquad
 \Omega_U^*\Omega_U\le I_{m+1}.
\end{equation}
The finite symplectic class condition on
\(UV_0^{(m)}\) is equivalent to
\begin{equation}\label{eq:gram-divisibility}
 (t-z)^{2q+1}\mid\mathcal K_{\Omega_U}(z,t),\qquad
 (t-z)^{2q+2}\nmid\mathcal K_{\Omega_U}(z,t),
\end{equation}
where
\begin{equation}\label{eq:gram-polynomial-kernel}
 \mathcal K_{\Omega_U}(z,t)
 =(V_0^{(m)}(z))^{\transp}\Omega_U V_0^{(m)}(t).
\end{equation}
These are finite algebraic vanishing and nonvanishing conditions
on the entries of \(\Omega_U\).
\end{proposition}

\begin{proof}
Skew-symmetry follows from \(\Omega^{\transp}=-\Omega\).
The operator \(\overline U\) is an isometric embedding, so
\(U^{\transp}=(\overline U)^*\) has operator norm one. Since
\(\Omega\) is unitary,
\(\norm{U^{\transp}\Omega U}_{\mathrm{op}}\le1\), proving
\eqref{eq:skew-contraction}. The defining identity is
\[
 \omega(Uu,Uv)=u^{\transp}\Omega_U v.
\]

Taylor expansion in the second variable gives
\[
 \left.\partial_t^i\mathcal K_{\Omega_U}(z,t)\right|_{t=z}
 =\omega(UV_0^{(m)}(z),\partial_z^iUV_0^{(m)}(z)).
\]
Thus the vanishing for all \(i\le2q\) is precisely divisibility
by \((t-z)^{2q+1}\). The nonidentity at order \(2q+1\) says that
the next power does not divide. The ordinary derivative conditions
and the corresponding Frenet conditions agree because the change
to monic Frenet vectors is triangular with leading coefficient one.
This proves the equivalence with \eqref{eq:seed-class}.

The polynomial \(\mathcal K_{\Omega_U}\) has degree at most
\(m\) in each variable, so the divisibility is checked by finitely
many coefficient equations. Skew-symmetry gives
\(\mathcal K_{\Omega_U}(t,z)=-\mathcal K_{\Omega_U}(z,t)\).
Consequently the first nonzero order on the diagonal is odd, as
required by the finite class condition. In particular \(m\ge2q+1\), in
agreement with the geometric degree bound.
\end{proof}

The Hermitian Veronese norm and the skew Gram constraints
describe the intrinsic and extrinsic data, respectively.
In the notation of \citet[Lemma~2.5]{jiao2022minimal},
the space \(AS_{m,p}\) consists of skew-symmetric matrices
\(A\) satisfying
\((V_p^{(m)})^{\transp}AV_{p+1}^{(m)}\equiv0\).
Their higher-order horizontality criterion and the Taylor
calculation above identify this space with the matrices
whose polynomial kernel is divisible by
\((t-z)^{2p+3}\).
Consequently \eqref{eq:gram-divisibility} is the exact-class
condition
\[
 \Omega_U\in AS_{m,q-1}\setminus AS_{m,q}.
\]
The sign difference between their standard symplectic
matrix and \(\Omega\) does not affect these spaces.
The polynomial formulation records the first nonzero
order directly.

\subsection{Realizability and quaternionic fullness}

For a skew-symmetric matrix \(\Omega_U\) of size \(m+1\),
define its doubled Hermitian Gram matrix
\begin{equation}\label{eq:doubled-gram}
 \mathcal G_{\mathbb H}(\Omega_U)
 =\begin{pmatrix}I_{m+1}&\Omega_U\\
                 \Omega_U^*&I_{m+1}\end{pmatrix}.
\end{equation}
We use the convention that a Hermitian Gram matrix has entries
\(H(v_i,v_j)\), linear in the first vector. For the ordered
columns \((Ue_0,\ldots,Ue_m,JUe_0,\ldots,JUe_m)\), this is
exactly \eqref{eq:doubled-gram}. The lower-left block is
\(\Omega_U^*=-\overline{\Omega_U}\).

\begin{proposition}[Realization of the symplectic Gram data]
\label{prop:gram-realization}
A skew-symmetric matrix \(\Omega_U\) is realized by a complex
linear isometric embedding \(U:\mathbb C^{m+1}\hookrightarrow
\mathbb C^{2n}\) with \(U^{\transp}\Omega U=\Omega_U\)
if and only if
\begin{equation}\label{eq:gram-realizability}
 \Omega_U^*\Omega_U\le I,
 \qquad \rank\mathcal G_{\mathbb H}(\Omega_U)\le2n.
\end{equation}
For a realized Veronese layer, quaternionic linear fullness is
equivalent to
\begin{equation}\label{eq:quaternionic-fullness}
 \rank\mathcal G_{\mathbb H}(\Omega_U)=2n.
\end{equation}
Two realizing embeddings with the same source basis differ by a
unitary transformation commuting with \(J\), that is, an element
of \(\mathrm{Sp}(n)\), if and only if they have the same
\(\Omega_U\).
\end{proposition}

\begin{proof}
Necessity of the contraction condition was proved above. For a
realization, \(\mathcal G_{\mathbb H}(\Omega_U)\) is the
Hermitian Gram matrix of the columns of \((U,JU)\), and its rank
is their complex span dimension. This proves the rank bound.

Conversely assume \eqref{eq:gram-realizability}. The Schur
complement of its upper-left identity block is
\(I-\Omega_U^*\Omega_U\), so the matrix is positive
semidefinite. Give a formal space with basis
\(e_0,\ldots,e_m,k_0,\ldots,k_m\) this semidefinite Hermitian
product, and define an antilinear map by
\[
 \mathcal J e_i=k_i,\qquad \mathcal J k_i=-e_i.
\]
The relation \(\Omega_U^{\transp}=-\Omega_U\) gives
\(H(\mathcal Jv,\mathcal Jw)=H(w,v)\). For instance,
\[
 H(\mathcal Je_i,\mathcal Jk_j)
 =-H(k_i,e_j)=\overline{(\Omega_U)_{ij}}
 =H(k_j,e_i),
\]
and the other basis pairings are immediate. Thus the radical of
the semidefinite form is invariant under \(\mathcal J\).
The quotient is a positive Hermitian space equipped with an
antiunitary \(\mathcal J\) satisfying \(\mathcal J^2=-I\).
Its complex dimension is the rank of the Gram matrix and is even.

Choose a quaternionic orthonormal basis of this quotient. Its
dimension bound embeds it isometrically, intertwining \(\mathcal J\)
and \(J\), into \(\mathbb C^{2n}\). The images of the
\(e_i\) are orthonormal, because their Gram block is the identity.
They define the required isometric embedding \(U\). Their
pairing with their \(J\)-images is the prescribed upper-right
block, proving \(U^{\transp}\Omega U=\Omega_U\).

For fullness, the smallest fixed quaternionic subspace containing
the seed is the complex span of the columns of \(U\) and \(JU\).
The same space contains every Frenet vector and its \(J\)-image.
Conversely, if a fixed quaternionic subspace contains the entire
\(\ell\)-th layer, the backward Frenet equation and the positive
coefficients in \eqref{eq:veronese-norms} show successively that
it contains all earlier lines, hence the seed. Its fixed complex
span then contains every coefficient of the seed and their
\(J\)-images. Thus the minimal quaternionic span of the layer
has complex dimension \(\rank\mathcal G_{\mathbb H}(\Omega_U)\),
proving \eqref{eq:quaternionic-fullness}.

Finally, equality of the doubled Gram matrices for \(U,U'\)
defines an isometry of their complex spans sending each \(Ue_i\)
to \(U'e_i\) and each \(JUe_i\) to \(JU'e_i\). It is
well-defined even if the columns are dependent, because equal Gram
matrices have the same relation space. It commutes with \(J\),
and extends by quaternionic orthonormal bases on the complements
to an element of \(\mathrm{Sp}(n)\). Conversely, a unitary
transformation commuting with \(J\) preserves \(\omega\),
and hence preserves \(\Omega_U\).
\end{proof}

The rank formulation of Proposition~\ref{prop:gram-realization}
is equivalent to the singular-value criterion of
\citet[Lemma~3.4]{jiao2022minimal}. Indeed, writing
\(k=\dim\ker(I_{m+1}-\Omega_U^*\Omega_U)\) for the
multiplicity of the singular value one, the Schur complement gives
\[
 \begin{aligned}
 \rank\mathcal G_{\mathbb H}(\Omega_U)
 &=m+1+\rank(I_{m+1}-\Omega_U^*\Omega_U)\\
 &=2(m+1)-k .
 \end{aligned}
\]
Thus for a skew-symmetric contraction the rank bound is
equivalent to \(k\ge2(m+1-n)\); equality is equivalent
to quaternionic linear fullness. When \(m+1<n\), the
rank bound is automatic and fullness is impossible.
The doubled Gram proof includes this nonfull case and
the fixed-source-basis congruence statement. The further
quotient by reparametrization and phase, treated for
horizontal holomorphic Veronese spheres in
\citet[Theorem~3.6]{jiao2022minimal}, is not needed here.

\subsection{The algebraic converse}

\begin{theorem}[Algebraic converse]\label{thm:algebraic-converse}
Fix integers \(s\ge1\), \(\ell\ge0\), and \(m\), put
\(q=s+\ell\), and assume
\begin{equation}\label{eq:converse-integers}
 q\le n-1,\qquad 2q+1\le m\le2n-1.
\end{equation}
Let \(\Omega_U\) be a skew-symmetric contraction satisfying
\eqref{eq:gram-divisibility} and
\[
 \rank\mathcal G_{\mathbb H}(\Omega_U)\le2n .
\]
Choose a realizing isometric embedding \(U\). Then
\begin{equation}\label{eq:converse-map}
 \Phi=\Span(UV_\ell^{(m)},JUV_\ell^{(m)})
\end{equation}
is a conformal minimal immersion into \(\HP^{n-1}\) of constant
curvature. Its finite isotropy order is \(2s\), its canonical replacement
depth is \(\ell\), it is totally unramified, and its curvatures are
\eqref{eq:final-curvature}. It is quaternionically linearly full
exactly when \eqref{eq:quaternionic-fullness} holds. It is a mixed
pair at \(\ell=0\), and irreducible at \(\ell>0\).
\end{theorem}

\begin{proof}
The realization proposition supplies \(U\), and the polynomial
kernel criterion makes its Veronese seed have exactly finite class
\(q\). Since \(q\ge1\), the seed is horizontal. Its mixed
pair is therefore the initial harmonic quaternionic plane of the
canonical construction.

Take all moment diagonals zero.
Proposition~\ref{prop:moment-parametrization}
gives a genuine sequence of two-half-step replacements, with
\(f_j=UV_j^{(m)}\) and
\[
 \begin{aligned}
  V_j&=\Span(f_j,Jf_j),&&0\le j\le\ell,\\
  U_j&=\Span(f_{j+1},Jf_j),&&0\le j<\ell,
 \end{aligned}
\]
Equivalently, Lemma~\ref{lem:horizontal-frenet-layers}
establishes harmonicity for these quaternionic Frenet layers.
Its normal-column formulas are
\begin{equation}\label{eq:converse-normal-columns}
 A'_{V_j}f_j=f_{j+1},\qquad
 A'_{V_j}(Jf_j)=-\lambda_{j-1}Jf_{j-1},
\end{equation}
with the second column zero at \(j=0\).
Thus the terminal map is harmonic into the quaternionic
submanifold.

The zero-data part of Proposition~\ref{prop:construction-input}
gives order \(2(q-j)\) at each quaternionic stage. At the
terminal stage this is \(2s\). The first nonzero symplectic
anti-diagonal is exact, by the nondivisibility in
\eqref{eq:gram-divisibility}; thus these orders do not accidentally
increase. The first selected line is different from the return line,
and the second is the unique quaternionic closing replacement.
Consequently this is a noncancelling sequence of the kind specified
in the construction theorem. Its uniqueness identifies the canonical
depth with \(\ell\), rather than merely giving an upper bound
for that depth.

For \(j>0\), the two columns in
\eqref{eq:converse-normal-columns} are independent: their
underlying lines are orthogonal by the short-window condition, and
their coefficients are nonzero. Thus the first Gauss bundle has
rank two and the map is irreducible. At \(j=0\) it is the
mixed pair. The fullness assertion is
Proposition~\ref{prop:gram-realization}.

Finally, harmonicity on the sphere gives weak conformality.
Apply \eqref{eq:faithful-layer-metric-prelim} directly to
the constructed layer. By the standard Veronese norm
formulas \eqref{eq:standard-veronese-norms},
\[
 \begin{aligned}
 g_G(V_\ell)
 &=2(\lambda_{\ell-1}+\lambda_\ell)|dz|^2\\
 &=\frac{2\bigl(\ell(m-\ell+1)+(\ell+1)(m-\ell)\bigr)}
         {(1+|z|^2)^2}|dz|^2\\
 &=\frac{2\bigl((2\ell+1)m-2\ell^2\bigr)}
         {(1+|z|^2)^2}|dz|^2 .
 \end{aligned}
\]
Here \(\lambda_{-1}=0\) at depth zero. The coefficient
is positive, since \(m\ge2q+1\) and \(q>\ell\), and the
infinity chart has the same positive round expression.
Thus the map is an immersion. By
\eqref{eq:curvature-convention} and \eqref{eq:normalizations},
its curvatures are
\[
 K_G=\frac{2}{(2\ell+1)m-2\ell^2},\qquad
 K_{\mathbb H}=2K_G .
\]
This proves \eqref{eq:final-curvature} for the constructed
minimal sphere. Proposition~\ref{prop:target-automatic-unramifiedness}
also applies and proves total unramifiedness.
\end{proof}

\subsection{Conclusion of the classification}

\begin{proof}[Proof of Theorem~\ref{thm:main-classification}]
The construction theorem supplies the finite canonical tower and
its seed class. The graph and metric calculations identify its
actual rectangular potential. The middle pairing and the effective
minor pole divisors give the strict saturated degree gaps.
Terminal rounding, valuation descent, and bounded rational flatness
then force \(B_\ell=0\), and negative-degree holomorphic
projections make every earlier layer faithful.

Once the rational deformation has vanished, the terminal potential
is the product of two ordinary prefix norms. Irreducibility of the
round factor and the prefix Jacobi identity descend to the seed
kernel. Coefficient comparison gives the isometric Veronese
representation in its actual projective span. The explicit Frenet densities give seed unramifiedness and
the curvature formulas, and
Proposition~\ref{prop:target-automatic-unramifiedness} proves
total unramifiedness of the target.
This proves part \textup{(i)} by
Sections~\ref{sec:replacement}--\ref{sec:veronese}.

Propositions~\ref{prop:symplectic-gram} and
\ref{prop:gram-realization} express the remaining extrinsic
restrictions algebraically. Theorem~\ref{thm:algebraic-converse}
proves their sufficiency, with the exact finite isotropy and canonical
depth. This completes both directions of the classification.
\end{proof}

\subsection{Examples}
\label{subsec:quaternionic-examples}

We first record the low-depth consequences of the classification,
and then exhibit Gram data realizing every admissible depth in a
simple family. The examples concern finite isotropy only.

\begin{example}[Low depth, low dimension, and high isotropy]
\label{ex:low-depth}
The curvature denominators at \(\ell=0,1\) are \(m\) and
\(3m-2\), respectively. At depth zero the seed norm is
itself the terminal potential; at depth one the direct
argument of Appendix~\ref{app:depth-one} also yields the
Veronese representation. In particular, every finite-isotropy
constant-curvature conformal minimal sphere into
\(\HP^1\) or \(\HP^2\), and every such sphere into
\(\HP^{n-1}\) with \(r\ge2n-4\), is covered by these
two depths: \(0\le\ell\le n-s-1\le1\) in the latter case.
At depth two, \(q=s+2\), so
Corollary~\ref{cor:seed-contact} gives seed contact
\(m\ge7\).
\end{example}

\begin{example}[A self-dual quaternionic family]\label{ex:quaternionic-self-dual}
Fix an odd integer \(m\ge3\) and put
\[
 W_{hk}=(-1)^h\delta_{h+k,m},\qquad 0\le h,k\le m.
\]
Since \(m\) is odd, \(W^{\transp}=-W\) and \(W^*W=I\).
The binomial theorem gives
\[
 (V_0^{(m)}(z))^{\transp}WV_0^{(m)}(t)
 =\sum_{h=0}^m(-1)^h\binom mh z^h t^{m-h}=(t-z)^m.
\]
For \(\Omega_U=W\), the doubled Gram matrix has rank
\(m+1\), by its Schur complement \(I-W^*W=0\).
Proposition~\ref{prop:gram-realization} therefore realizes
this datum in \(V=\mathbb C^{m+1}\), with \(n=(m+1)/2\).
Its finite symplectic class is \(q=(m-1)/2=n-1\).
For any \(0\le\ell<q\), take \(s=q-\ell\).
Theorem~\ref{thm:algebraic-converse} gives a quaternionically
full layer in \(\HP^{(m-1)/2}\) of order \(2s\), depth \(\ell\),
and curvatures
\[
 K_G=\frac2{(2\ell+1)m-2\ell^2},\qquad
 K_{\mathbb H}=\frac4{(2\ell+1)m-2\ell^2}.
\]
The layer with \(\ell=0\) is the mixed pair; all positive-depth
layers in this range are irreducible.
\end{example}

In the maximal seed class \(q=n-1\), the dimension bounds
force \(m=2n-1\). The kernel condition
\eqref{eq:gram-divisibility} then implies that
\(\mathcal K_{\Omega_U}(z,t)\) is a nonzero constant multiple
of \((t-z)^m\), since its degree in each variable is at
most \(m\). Hence \(\Omega_U=cW\).
The rank condition forces \(\Omega_U^*\Omega_U=I\),
so \(|c|=1\). Changing the overall phase of \(U\)
does not change the layer and normalizes \(c\) to one.
Proposition~\ref{prop:gram-realization} therefore identifies
these layers with the self-dual family above, up to
symplectic congruence.

For a linearly full sphere in \(\HP^2\) of finite isotropy
order, \citet[Theorem~4.12(i)]{he2014classification}
already gives the reducible case with \(m=5,\ q=2,\ \ell=0\).
For the irreducible case the bounds in
Theorem~\ref{thm:main-classification} force
\(m=5,\ q=2,\ \ell=1\).
The two cases are thus the mixed pair and the first layer
of the self-dual sequence, with the respective curvatures
\(K_G=2/5,\,2/13\), or \(K_{\mathbb H}=4/5,\,4/13\).
This recovers exactly the finite-isotropy part of their
classification, now without a total-unramifiedness
hypothesis in the irreducible case. Their strongly
isotropic cases are outside our scope.

More generally, for an irreducible sphere in \(\HP^{n-1}\)
of isotropy order \(2n-4\), \(n\ge3\), we have
\(s=n-2\) and \(1\le\ell\le n-s-1=1\).
Hence \(q=n-1,\ m=2n-1\), and the same argument gives
the first self-dual layer of curvature
\[
 K_G=\frac{2}{6n-5},\qquad
 K_{\mathbb H}=\frac{4}{6n-5}.
\]
This is the family of \citet[Proposition~4.3 and
Theorem~4.4(iii)]{he2015constant}, recovered without
their total-unramifiedness assumption.

For example, the following parameters follow directly from
Example~\ref{ex:quaternionic-self-dual}. The two curvature
columns distinguish the two metric normalizations.

\begin{table}[H]
\centering\small
\caption{Parameters in the self-dual quaternionic family.}
\label{tab:quaternionic-examples}
\begin{tabular}{@{}cccccc@{}}
\toprule
\(\ell\)&\(m\)&\(n\)&\(2s\)&\(K_G\)&\(K_{\mathbb H}\)\\
\midrule
0&3&2&2&\(2/3\)&\(4/3\)\\
1&5&3&2&\(2/13\)&\(4/13\)\\
2&7&4&2&\(2/27\)&\(4/27\)\\
3&9&5&2&\(2/45\)&\(4/45\)\\
1&7&4&4&\(2/19\)&\(4/19\)\\
2&9&5&4&\(2/37\)&\(4/37\)\\
\bottomrule
\end{tabular}
\end{table}

\begin{example}[Quaternionic fullness with a smaller complex seed span]
\label{ex:quaternionic-full-smaller-seed}
Keep the odd integer \(m\) and the skew matrix \(W\) from
Example~\ref{ex:quaternionic-self-dual}, and let
\(0<c<1\) be real. For \(\Omega_U=cW\),
\[
 \Omega_U^*\Omega_U=c^2I,\qquad
 \mathcal K_{\Omega_U}(z,t)=c(t-z)^m.
\]
The Schur complement \(I-\Omega_U^*\Omega_U=(1-c^2)I\)
is positive definite, so the doubled Gram matrix has rank
\(2(m+1)\). Realize the datum with \(n=m+1\).
The same values \(q=(m-1)/2\), \(0\le\ell<q\), and
\(s=q-\ell\) give the same curvatures, now for quaternionically
linearly full layers in \(\HP^m\). Their complex seed span is
only \(\CP^m\) inside \(\CP^{2m+1}\).
Thus quaternionic fullness does not imply complex fullness of
the holomorphic seed. With the source basis fixed, distinct
values of \(c\) give distinct symplectic Gram data.
\end{example}

The algebraic criterion separates the intrinsic Veronese
representation from the extrinsic quaternionic Gram data. It also
retains the distinctions between finite and strong isotropy,
between mixed pairs and irreducible towers, and between complex
and quaternionic fullness.

\appendix
\section{A Simpler Calculation and Proof at Replacement Depth One}
\label{app:depth-one}

For a single quaternionic replacement pair
\(V_0\to U_0\to V_1\), there is a more direct route to
the classification. The only free moment is \(h_{00}\).
The explicit frames in Example~\ref{ex:first-layer-frame}
and the two graded vectors in Example~\ref{ex:minor-l1}
reduce the problem to scalar norm and source equations.
The energy can be computed by treating the two individual
replacements separately. A direct pole calculation and
one rational-function identity then give rigidity.
The proof uses the construction, the elementary seed-degree
estimate, and rational flatness. In particular, the round
terminal kernel is derived from the direct metric calculation
below. The general-depth metric and determinant identities,
as well as the formal-next-square argument of
Section~\ref{sec:rigidity}, are unnecessary.

\subsection{The first-layer norm and a direct energy calculation}
\label{app:first-layer-potential}

In the notation of Examples~\ref{ex:first-layer-frame}
and \ref{ex:minor-l1}, write
\begin{equation}\label{eq:first-layer-potential}
 h_{00}f_0'-\tfrac12h_{00}'f_0=h_{00}f_1-t_0^1 f_0.
\end{equation}
\begin{equation}\label{eq:first-layer-norm}
 \begin{gathered}
 P_1^{\mathrm{rec}}=\norm{f_0}^4\norm{f_1}^2+\norm{h_{00}f_0'-\tfrac12h_{00}'f_0}^2
       =\norm{f_1}^2P_1^{\mathrm{sq}}+\norm{f_0}^2|t_0^1|^2,\\
 e_G(V_1)=2\Delta\log P_1^{\mathrm{rec}}.
 \end{gathered}
\end{equation}
Under a seed and coordinate change,
\begin{equation}\label{eq:first-layer-weight}
 h_{00}\mapsto\chi^2h_{00},\qquad
 \boldsymbol{\Psi}_1\mapsto\chi^3\frac{dz}{d\zeta}\boldsymbol{\Psi}_1.
\end{equation}

By \eqref{eq:first-layer-potential}, orthogonality gives
\[
 \norm{h_{00}f_0'-\tfrac12h_{00}'f_0}^2
 =\norm{f_0}^2|t_0^1|^2+\norm{f_1}^2|h_{00}|^2,
 \qquad \norm{f_0\wedge f_0'}^2=\norm{f_0}^2\norm{f_1}^2.
\]
This proves the norm identity. We now compute the energy directly from the individual
replacements, using only the explicit first-layer frames.

\smallskip
\noindent\emph{A single-replacement energy calculation.}
For a permitted replacement satisfying the connection
vanishing conditions below, its change of energy can be
computed from the lengths of the selected section and its
normal image. This avoids the general graph determinant
calculation.

Let the old plane be \(\Phi=\alpha\oplus\gamma\), with
induced-holomorphic selected frame \(\widetilde v\) of \(\alpha\), and let
\(\beta\) be its forward normal image with frame \(A'_\Phi \widetilde v\).
The new plane is \(\widetilde\Phi=\gamma\oplus\beta\).
In the orthogonal splitting
\(\alpha\oplus\gamma\oplus\beta\oplus R\), write \(x_{ab}\)
for the squared Hilbert--Schmidt norm of the forward connection
from the first subscript to the second.
For the replacements considered here,
\[
 x_{\gamma\alpha}=x_{\alpha R}
       =x_{R\beta}=x_{\beta\gamma}=0 .
\]
The first vanishing follows from the selected line being
induced-holomorphic; the second from the definition of its
normal image; the third from the induced holomorphicity of
the normal image in the old orthogonal complement.
For the two half-steps in this example the fourth vanishing
is checked below. The trace curvature identity
\eqref{eq:trace-curvature}, applied to the two line frames,
then gives
\[
 \begin{aligned}
 \Delta\log\norm{\widetilde v}^2
 &=x_{\alpha\gamma}+x_{\alpha\beta}
                        -x_{\beta\alpha}-x_{R\alpha},\\
 \Delta\log\norm{A'_\Phi \widetilde v}^2
 &=x_{\beta\alpha}+x_{\beta R}
                        -x_{\alpha\beta}-x_{\gamma\beta}.
 \end{aligned}
\]
Adding, and comparing the incoming and outgoing connection
norms across the old and new plane splittings, proves the
single-replacement formula
\begin{equation}\label{eq:replacement-energy}
 e_G(\widetilde\Phi)-e_G(\Phi)
   =\Delta\log\left(\norm{\widetilde v}^2\norm{A'_\Phi \widetilde v}^2\right).
\end{equation}
This calculation can be used for a single such half-step;
for one quaternionic replacement pair it is applied twice.

For the first half-step of Example~\ref{ex:first-layer-frame},
\(\beta=\mathbb C f_1\), \(\gamma=\mathbb C J\widetilde v_0\).
The Frenet equations give \(\partial f_1\perp J\widetilde v_0\).
For the second, viewed as a forward replacement in \(JU_0\),
\(\beta=\mathbb C v_1\), \(\gamma=\mathbb C Jv_1\).
Since \(\bar\partial \widetilde v_0=(h_{00}/\norm{f_0}^2)Jf_1\), one has
\(\partial(J\widetilde v_0)=-(\overline{h_{00}}/\norm{f_0}^2)f_1\).
Together with \(v_1=f_1+y_0J\widetilde v_0\) this gives
\(\partial v_1\in\Span(f_1,f_2,J\widetilde v_0)\), perpendicular to
\(Jv_1=Jf_1-\overline{y_0}\widetilde v_0\) by the short-window relations.
This verifies \(x_{\beta\gamma}=0\) in both cases.
The normal image frames are induced-holomorphic in their old
orthogonal complements by Lemma~\ref{lem:harmonic-forms}.
For these actual frames,
\[
 \norm{\widetilde v_0}^2=\frac{P_1^{\mathrm{sq}}}{\norm{f_0}^2},\qquad
 \norm{\widetilde u_0}^2=\frac{P_1^{\mathrm{rec}}}{\norm{f_0}^2\norm{f_1}^2},\qquad
 \norm{v_1}^2=\frac{P_1^{\mathrm{rec}}}{P_1^{\mathrm{sq}}}.
\]
The mixed pair has energy \(2\Delta\log\norm{f_0}^2\). Apply
\eqref{eq:replacement-energy} twice, using the invariance of energy
under \(J\), to obtain
\[
 \begin{split}
 e_G(V_1)={}&2\Delta\log\norm{f_0}^2\\
 &+\Delta\log\left(\frac{P_1^{\mathrm{sq}}}{\norm{f_0}^2}\,\norm{f_1}^2\,
              \frac{P_1^{\mathrm{rec}}}{\norm{f_0}^2\norm{f_1}^2}\,\frac{P_1^{\mathrm{rec}}}{P_1^{\mathrm{sq}}}\right)
 =2\Delta\log P_1^{\mathrm{rec}}.
 \end{split}
\]
Thus at depth one the actual metric is obtained from two
applications of the single-replacement formula.

Finally, in the second block the terms containing \(\chi'\) cancel under
\((f_0,h_{00})\mapsto(\chi f_0,\chi^2h_{00})\). Both blocks acquire one
coordinate derivative factor. This proves \eqref{eq:first-layer-weight}.

\subsection{Direct norm and source identities}
\label{app:first-layer-source}

Polarize the seed norm as
\[
 a(z,w)=H(f_0(z),f_0(\bar w)).
\]
For the moment parameter use the same conjugation convention,
\(h_{00}^*(w)=\overline{h_{00}(\bar w)}\). Then \(P_0^{\mathrm{rec}}=a\),
\(P_1^{\mathrm{sq}}=a^2+h_{00}h_{00}^*\), \(\Lambda_1=h_{00}\), and the first mixed kernel is
\begin{equation}\label{eq:first-layer-mixed}
 B_1=\tfrac12h_{00}'a-h_{00}a_z,\qquad
 B_1^*=\tfrac12(h_{00}^*)'a-h_{00}^*a_w.
\end{equation}

The polarized first-layer norm is
\begin{equation}\label{eq:first-layer-expanded-norm}
 \begin{split}
 P_1^{\mathrm{rec}}={}&(a^2+h_{00}h_{00}^*)a_{zw}-aa_za_w\\
       &-\tfrac12\bigl(h_{00}'h_{00}^*a_w+h_{00}(h_{00}^*)'a_z\bigr)
         +\tfrac14h_{00}'(h_{00}^*)'a.
 \end{split}
\end{equation}
It satisfies
\begin{align}
 P_1^{\mathrm{sq}}(P_1^{\mathrm{sq}})_{zw}-(P_1^{\mathrm{sq}})_z(P_1^{\mathrm{sq}})_w
       &=2aP_1^{\mathrm{rec}}+2B_1B_1^*,\label{eq:first-layer-norm-source}\\
 2P_1^{\mathrm{sq}}(B_1)_w-(P_1^{\mathrm{sq}})_wB_1&=-2h_{00}P_1^{\mathrm{rec}},
       \label{eq:first-layer-contact-source}\\
 \partial_w(B_1^2/P_1^{\mathrm{sq}})&=-2h_{00}B_1P_1^{\mathrm{rec}}/(P_1^{\mathrm{sq}})^2.
       \label{eq:first-layer-flatness-source}
\end{align}

The first block of \(\boldsymbol{\Psi}_1\) contributes
\(a(aa_{zw}-a_za_w)\). Pairing the second block with itself gives
\[
 h_{00}h_{00}^*a_{zw}-\tfrac12h_{00}'h_{00}^*a_w-\tfrac12h_{00}(h_{00}^*)'a_z
                         +\tfrac14h_{00}'(h_{00}^*)'a,
\]
which proves \eqref{eq:first-layer-expanded-norm}.
Substitute
\[
 \begin{gathered}
 (P_1^{\mathrm{sq}})_z=2aa_z+h_{00}'h_{00}^*,\qquad
 (P_1^{\mathrm{sq}})_w=2aa_w+h_{00}(h_{00}^*)',\\
 (P_1^{\mathrm{sq}})_{zw}=2a_za_w+2aa_{zw}+h_{00}'(h_{00}^*)'
 \end{gathered}
\]
into the left side of \eqref{eq:first-layer-norm-source}.
The terms independent of the moment parameter give
\(2a^2(aa_{zw}-a_za_w)\). The remaining terms separate into
the corresponding terms of \(2aP_1^{\mathrm{rec}}\) and the product
\(2(\tfrac12h_{00}'a-h_{00}a_z)(\tfrac12(h_{00}^*)'a-h_{00}^*a_w)\).
This proves the first source identity.

For the second, use \((B_1)_w=\tfrac12h_{00}'a_w-h_{00}a_{zw}\).
Expanding \(2P_1^{\mathrm{sq}}(B_1)_w-(P_1^{\mathrm{sq}})_wB_1\) and grouping the seed
derivatives give exactly \(-2h_{00}P_1^{\mathrm{rec}}\). Finally,
\[
 \partial_w(B_1^2/P_1^{\mathrm{sq}})
 =\frac{B_1(2P_1^{\mathrm{sq}}(B_1)_w-(P_1^{\mathrm{sq}})_wB_1)}{(P_1^{\mathrm{sq}})^2},
\]
which proves the last formula. All three identities hold as rational
identities, including at points where the displayed quotient is not
defined before cancellation.

On the real diagonal, \(B_1=\norm{f_0}^2t_0^1\), consistently
with Example~\ref{ex:first-layer-frame}.

\subsection{Poles, common zeros, and the first-layer degree}
\label{app:first-layer-degree}

Let \(p_1,\ldots,p_N\) be the poles of \(h_{00}\), regarded
as a meromorphic section of \(L_0^{-2}\). Denote their orders
by \(k_i\) and put \(K=\sum_i k_i\). Let \(Z\) be the
common zero divisor of the vector obtained by clearing
the poles of \(\boldsymbol{\Psi}_1\) in
\eqref{eq:depth-one-gradings}. Its actual degree is
\begin{equation}\label{eq:first-layer-degree}
 D_1^{\mathrm{rec}}=3d-2+K+N-\deg Z,\qquad \deg Z\le\epsilon_{0}.
\end{equation}
If \(h_{00}\not\equiv0\), then
\begin{equation}\label{eq:first-layer-margin}
 D_1^{\mathrm{rec}}\ge2d+2q-1+K+N>2d+K.
\end{equation}
The divisors \(Z\) and \(Z_q\) are distinct objects.

Work near a pole in a nonvanishing local holomorphic frame of the
seed, and put \(h_{00}=z^{-k}g(z)\), \(g(0)\ne0\). Then
\[
 z^{k+1}\boldsymbol{\Psi}_1=
 \left(z^{k+1}f_0\otimes(f_0\wedge f_0'),\,
       \tfrac12(kg-zg')f_0+zg f_0'\right).
\]
The second block is nonzero at the origin, since it equals
\(kg(0)f_0(0)/2\). Thus the exact pole order of the vector is
\(k+1\), and cancellation of that pole leaves no common zero
at the pole. This argument is local in a bundle frame; it also
applies at infinity.

At a point where \(h_{00}\) has no pole, the first block has precisely
the zero order of the first Frenet homomorphism. The whole vector
cannot have a common zero of larger order than that block. Summing
over the nonpole points proves \(\deg Z\le\epsilon_{0}\).

By \eqref{eq:first-layer-weight}, the raw source line is
\(L_0^3\otimes T^{1,0}\CP^1\), of degree \(-3d+2\).
Clearing the poles twists it by
\(-\sum_i(k_i+1)p_i\), and cancelling the image zero divisor
adds \(Z\) to the image-line degree. Therefore the saturated
image line has degree
\(-3d+2-K-N+\deg Z\), proving the first formula.
Using \(\epsilon_{0}\le d-2q-1\) gives the lower bound in
\eqref{eq:first-layer-margin}. Since \(q\ge2\) at positive
depth, it is strictly larger than \(2d+K\).

In a primitive polynomial seed trivialization \(h_{00}\) is a rational
function, but its pole at infinity is still measured as a section of
\(\mathcal O(2d)\). If \(h_{00}=p/r\) is in lowest terms, then
\(\deg r\) is the total finite pole order and
\begin{equation}\label{eq:first-layer-height}
 \deg p\le2d+\deg r+k_\infty=2d+K.
\end{equation}
Here \(k_\infty\) is the pole order of
\(\zeta^{2d}h_{00}(1/\zeta)\), if it has a pole, and zero otherwise.
It is not the ordinary pole order of the scalar function \(h_{00}\)
at infinity. This distinction will matter in the first-layer
rational-height argument.

\subsection{A scalar proof of rigidity}

\begin{proposition}[Rigidity at depth one]\label{prop:first-layer-rigidity}
If the depth-one map is a smooth conformal minimal immersion of
constant curvature and finite isotropy order, then \(h_{00}\equiv0\).
\end{proposition}

\begin{proof}
First we derive terminal roundness using the direct
energy calculation \eqref{eq:first-layer-norm}.
By Gauss--Bonnet the constant curvature is positive.
Completeness and simple connectivity give a global
isometry to a round sphere. Choose it orientation
preserving, composing with a reflection if necessary.
It is then biholomorphic, as the original metric is
conformal to the given complex structure. Its spherical
affine coordinate \(z\) is a M\"obius coordinate in which
\[
 g_G(V_1)=\frac{c_0}{(1+|z|^2)^2}|dz|^2,\qquad c_0>0 .
\]
Choose a primitive polynomial seed lift and clear the poles
and common factors of \(\boldsymbol{\Psi}_1\). By
Lemma~\ref{lem:primitive-representatives}, the resulting
primitive lift \(\boldsymbol{\Psi}_1^{\mathrm{sat}}\)
has degree \(D_1^{\mathrm{rec}}\).
The logarithmic curvature of its squared norm agrees
with that of \(P_1^{\mathrm{rec}}\) away from the zeros
and poles of the scalar change of lift. By
\eqref{eq:first-layer-norm} and smooth extension,
\[
 e_G(V_1)=2\Delta\log P_1^{\mathrm{rec,sat}} .
\]
Integrating and using \eqref{eq:degree-integral} gives
\(\pi c_0=2\pi D_1^{\mathrm{rec}}\).
Consequently
\[
 \Delta\log\frac{P_1^{\mathrm{rec,sat}}}
 {(1+|z|^2)^{D_1^{\mathrm{rec}}}}=0 .
\]
The quotient is positive and smooth on the whole sphere,
so its logarithm is constant. Polarization and restoring
the rational change of lift give
\begin{equation}\label{eq:first-layer-round-kernel}
 \begin{aligned}
 P_1^{\mathrm{rec,sat}}(z,w)
    &=c(1+zw)^{D_1^{\mathrm{rec}}},\\
 P_1^{\mathrm{rec}}(z,w)
    &=\frac{c(1+zw)^{D_1^{\mathrm{rec}}}}
          {\chi_1^{\mathrm{rec}}(z)(\chi_1^{\mathrm{rec}})^*(w)} .
 \end{aligned}
\end{equation}
Here \(c>0\) and the saturation factor is nonzero and
rational. This uses only the depth-one energy identity
and the elementary degree integral.

Now suppose \(h_{00}\not\equiv0\). In this spherical
coordinate put \(Q=1+zw\) and
\[
 A=\nu_Q(a),\qquad \mu_1^{\mathrm{sq}}=\nu_Q(P_1^{\mathrm{sq}}),
\qquad b_1^{\mathrm{rec}}=\nu_Q(B_1).
\]
By \eqref{eq:first-layer-margin}, the terminal degree
\(D_1^{\mathrm{rec}}\) satisfies \(D_1^{\mathrm{rec}}>2d+K\), and \(\nu_Q(P_1^{\mathrm{rec}})=D_1^{\mathrm{rec}}\).
The primitive seed kernel \(a\) has bidegree \((d,d)\), so
\(0\le A\le d\). The kernel \(B_1\), regarded as a polynomial
in \(w\) over \(\mathbb C(z)\), has degree at most \(d\).
It is nonzero, since \eqref{eq:first-layer-contact-source} would
otherwise give \(h_{00}P_1^{\mathrm{rec}}=0\). Thus \(0\le b_1^{\mathrm{rec}}\le d\), and the
conjugate kernel has the same valuation. One-variable denominators
do not affect any of these statements.

If \(A\ge2\), the term \(h_{00}h_{00}^*a_{zw}\) in
\eqref{eq:first-layer-expanded-norm} has exact order \(A-2\),
with nonzero leading coefficient. The other terms involving the
moments have order at least \(A-1\), and the cubic seed terms
have order at least \(3A-2\). Therefore \(D_1^{\mathrm{rec}}=A-2\le d-2\),
contrary to \(D_1^{\mathrm{rec}}>2d+K\). If \(A=1\), both \(P_1^{\mathrm{sq}}\) and
\(B_1\) are units, giving \((\mu_1^{\mathrm{sq}},b_1^{\mathrm{rec}})=(0,0)\).

It remains to consider \(A=0\). If \(\mu_1^{\mathrm{sq}}=0\) but \(b_1^{\mathrm{rec}}>0\),
the two terms on the left of
\eqref{eq:first-layer-contact-source} have a unique lowest term
\(2P_1^{\mathrm{sq}}(B_1)_w\), of order \(b_1^{\mathrm{rec}}-1\). Hence
\(D_1^{\mathrm{rec}}=b_1^{\mathrm{rec}}-1\le d-1\), again impossible. If \(\mu_1^{\mathrm{sq}}>0\), the norm
source equation and \eqref{eq:logarithmic-leading-order} give
\[
 2\mu_1^{\mathrm{sq}}-2=2b_1^{\mathrm{rec}},
\]
because its two right-hand terms have orders \(D_1^{\mathrm{rec}}>2d\) and
\(2b_1^{\mathrm{rec}}\le2d\). Thus \(\mu_1^{\mathrm{sq}}=b_1^{\mathrm{rec}}+1\). Unless \(2b_1^{\mathrm{rec}}=\mu_1^{\mathrm{sq}}\), the
left side of \eqref{eq:first-layer-contact-source} has exact
order \(\mu_1^{\mathrm{sq}}+b_1^{\mathrm{rec}}-1=2b_1^{\mathrm{rec}}\), contradicting \(D_1^{\mathrm{rec}}>2d\). We conclude that
the only possibilities are
\begin{equation}\label{eq:first-layer-order-pairs}
 (\mu_1^{\mathrm{sq}},b_1^{\mathrm{rec}})=(0,0)\quad\hbox{or}\quad(\mu_1^{\mathrm{sq}},b_1^{\mathrm{rec}})=(2,1).
\end{equation}

Now put \(R=B_1^2/P_1^{\mathrm{sq}}\), and write \(h_{00}=p/r\) in the
primitive polynomial seed trivialization. By
\eqref{eq:first-layer-height}, both the numerator and denominator
of
\[
 R=\frac{B_1^2r^*(w)}{a^2r^*(w)+h_{00}(z)p^*(w)}
\]
have \(w\)-degree at most \(2d+K\). In the first case of
\eqref{eq:first-layer-order-pairs}, \(R\) is regular at \(Q\)
and \eqref{eq:first-layer-flatness-source} gives
\(\nu_Q(R_w)=D_1^{\mathrm{rec}}\). Lemma~\ref{lem:rational-flatness} makes
\(R_w=0\), contradicting its nonzero source.

In the second case the numerator and denominator have a common
\(Q^2\) factor. After cancellation their degrees are at most
\(2d+K-2\), \(R\) remains regular, and
\(\nu_Q(R_w)=D_1^{\mathrm{rec}}-3\). Since \(D_1^{\mathrm{rec}}-2>2d+K-2\), the same flatness
lemma again gives a contradiction. Hence \(h_{00}=0\).
\end{proof}

When \(h_{00}=0\), the first-layer graph formulas give
\(v_1=f_1\), and the direct metric calculation in
\eqref{eq:first-layer-norm} gives the terminal potential
\[
 P_1^{\mathrm{rec}}=\tau_1\tau_2
 =\norm{f_0}^2\norm{f_0\wedge f_0'}^2.
\]
In a primitive seed gauge the product is a separated rational
factor times a power of \(1+zw\), by
\eqref{eq:first-layer-round-kernel}. Since \(1+zw\) is
irreducible and the primitive seed norm has no one-variable
factor, its norm is \(C(1+zw)^d\). Lemma~\ref{lem:recognize-veronese}
then gives \(m=d\) and the first Veronese layer, of curvature
\(K_G=2/(3m-2)\).

\bibliographystyle{plainnat}
\bibliography{03}

\begin{thebibliography}{32}
\providecommand{\natexlab}[1]{#1}
\providecommand{\url}[1]{\texttt{#1}}
\expandafter\ifx\csname urlstyle\endcsname\relax
  \providecommand{\doi}[1]{doi: #1}\else
  \providecommand{\doi}{doi: \begingroup \urlstyle{rm}\Url}\fi

\bibitem[Aithal(1986)]{aithal1986harmonic}
A.~R. Aithal.
\newblock Harmonic maps from {$S^2$} to {$\mathbb{H}P^2$}.
\newblock \emph{Osaka J. Math.}, 23:\penalty0 255--270, 1986.

\bibitem[Bahy-El-Dien and Wood(1991)]{bahy1991quaternionic}
Adel Bahy-El-Dien and John~C. Wood.
\newblock The explicit construction of all harmonic two-spheres in quaternionic
  projective spaces.
\newblock \emph{Proc. London Math. Soc. (3)}, 62\penalty0 (1):\penalty0
  202--224, 1991.
\newblock \doi{10.1112/plms/s3-62.1.202}.

\bibitem[Bando and Ohnita(1987)]{bando1987minimal}
Shigetoshi Bando and Yoshihiro Ohnita.
\newblock Minimal 2-spheres with constant curvature in {$P_n(\mathbb{C})$}.
\newblock \emph{J. Math. Soc. Japan}, 39\penalty0 (3):\penalty0 477--487, 1987.
\newblock \doi{10.2969/jmsj/03930477}.

\bibitem[Bolton et~al.(1988)Bolton, Jensen, Rigoli, and
  Woodward]{bolton1988conformal}
John Bolton, Gary~R. Jensen, Marco Rigoli, and Lyndon~M. Woodward.
\newblock On conformal minimal immersions of {$S^2$} into {$\mathbb{C}P^n$}.
\newblock \emph{Math. Ann.}, 279:\penalty0 599--620, 1988.

\bibitem[Bryant(1982)]{bryant1982conformal}
Robert~L. Bryant.
\newblock Conformal and minimal immersions of compact surfaces into the
  4-sphere.
\newblock \emph{J. Differential Geom.}, 17:\penalty0 455--473, 1982.
\newblock \doi{10.4310/jdg/1214437137}.

\bibitem[Burstall and Wood(1986)]{burstall1986construction}
F.~E. Burstall and J.~C. Wood.
\newblock The construction of harmonic maps into complex {Grassmannians}.
\newblock \emph{J. Differential Geom.}, 23:\penalty0 255--298, 1986.

\bibitem[Burstall and Rawnsley(1990)]{burstallrawnsley1990twistor}
Francis~E. Burstall and John~H. Rawnsley.
\newblock \emph{Twistor theory for {Riemannian} symmetric spaces with
  applications to harmonic maps of {Riemann} surfaces}, volume 1424 of
  \emph{Lecture Notes in Mathematics}.
\newblock Springer-Verlag, Berlin, 1990.
\newblock \doi{10.1007/BFb0095561}.

\bibitem[Calabi(1967)]{calabi1967minimal}
Eugenio Calabi.
\newblock Minimal immersions of surfaces in {Euclidean} spheres.
\newblock \emph{J. Differential Geom.}, 1:\penalty0 111--125, 1967.
\newblock \doi{10.4310/jdg/1214427884}.

\bibitem[Chen and Jiao(2017)]{chen2017conformal}
Xiaodong Chen and Xiaoxiang Jiao.
\newblock Conformal minimal surfaces immersed into {$\mathbb{H}P^n$}.
\newblock \emph{Ann. Mat. Pura Appl. (4)}, 196:\penalty0 2063--2076, 2017.
\newblock \doi{10.1007/s10231-017-0653-4}.

\bibitem[Chi and Zheng(1989)]{chizheng1989rigidity}
Quo-Shin Chi and Yunbo Zheng.
\newblock Rigidity of pseudo-holomorphic curves of constant curvature in
  {Grassmann} manifolds.
\newblock \emph{Trans. Amer. Math. Soc.}, 313:\penalty0 393--406, 1989.

\bibitem[Delisle et~al.(2013{\natexlab{a}})Delisle, Hussin, and
  Zakrzewski]{delisle2013holomorphic}
Laurent Delisle, V{\'e}ronique Hussin, and Wojtek~J. Zakrzewski.
\newblock Constant curvature solutions of {Grassmannian} sigma models: (1)
  {Holomorphic} solutions.
\newblock \emph{J. Geom. Phys.}, 66:\penalty0 24--36, 2013{\natexlab{a}}.
\newblock \doi{10.1016/j.geomphys.2013.01.003}.

\bibitem[Delisle et~al.(2013{\natexlab{b}})Delisle, Hussin, and
  Zakrzewski]{delisle2013nonholomorphic}
Laurent Delisle, V{\'e}ronique Hussin, and Wojtek~J. Zakrzewski.
\newblock Constant curvature solutions of {Grassmannian} sigma models: (2)
  {Non-holomorphic} solutions.
\newblock \emph{J. Geom. Phys.}, 71:\penalty0 1--10, 2013{\natexlab{b}}.
\newblock \doi{10.1016/j.geomphys.2013.04.002}.

\bibitem[Eells and Wood(1983)]{eellswood1983harmonic}
James Eells and John~C. Wood.
\newblock Harmonic maps from surfaces to complex projective spaces.
\newblock \emph{Adv. Math.}, 49:\penalty0 217--263, 1983.

\bibitem[Fei and He(2017)]{fei2017homogeneous}
Jie Fei and Ling He.
\newblock Classification of homogeneous minimal immersions from {$S^2$} to
  {$\mathbb{H}P^n$}.
\newblock \emph{Ann. Mat. Pura Appl. (4)}, 196:\penalty0 2213--2237, 2017.
\newblock \doi{10.1007/s10231-017-0661-4}.

\bibitem[Fei et~al.(2020)Fei, Peng, and Xu]{fei2020minimal}
Jie Fei, Chiakuei Peng, and Xiaowei Xu.
\newblock Minimal two-spheres with constant curvature in the quaternionic
  projective space.
\newblock \emph{Sci. China Math.}, 63:\penalty0 993--1006, 2020.
\newblock \doi{10.1007/s11425-018-9348-y}.

\bibitem[He and Jiao(2014)]{he2014classification}
Ling He and Xiaoxiang Jiao.
\newblock Classification of conformal minimal immersions of constant curvature
  from {$S^2$} to {$HP^2$}.
\newblock \emph{Math. Ann.}, 359:\penalty0 663--694, 2014.
\newblock \doi{10.1007/s00208-014-1013-y}.

\bibitem[He and Jiao(2015{\natexlab{a}})]{he2015constant}
Ling He and Xiaoxiang Jiao.
\newblock On conformal minimal immersions of constant curvature from {$S^2$} to
  {$HP^n$}.
\newblock \emph{Math. Z.}, 280:\penalty0 851--871, 2015{\natexlab{a}}.
\newblock \doi{10.1007/s00209-015-1452-5}.

\bibitem[He and Jiao(2015{\natexlab{b}})]{he2015parallel}
Ling He and Xiaoxiang Jiao.
\newblock On conformal minimal immersions of {$S^2$} in {$HP^n$} with parallel
  second fundamental form.
\newblock \emph{Ann. Mat. Pura Appl. (4)}, 194:\penalty0 1301--1317,
  2015{\natexlab{b}}.
\newblock \doi{10.1007/s10231-014-0420-8}.

\bibitem[Jiao and Cui(2020)]{jiao2020hp4}
Xiaoxiang Jiao and Hongbin Cui.
\newblock Conformal minimal immersions of {$S^2$} into {$\mathbb{H}P^4$}.
\newblock \emph{J. Univ. Chinese Acad. Sci.}, 37\penalty0 (6):\penalty0
  721--727, 2020.
\newblock URL \url{https://html.rhhz.net/ZGKXYDXXB/20200601.htm}.

\bibitem[Jiao and Cui(2021)]{jiao2021twistor}
Xiaoxiang Jiao and Hongbin Cui.
\newblock Construction of conformal minimal two-spheres in quaternionic
  projective spaces by twistor map.
\newblock \emph{J. Geom. Anal.}, 31:\penalty0 888--912, 2021.
\newblock \doi{10.1007/s12220-019-00305-0}.

\bibitem[Jiao and Peng(2010)]{jiaopeng2010minimal}
Xiaoxiang Jiao and Jiagui Peng.
\newblock Minimal two-spheres in {$G(2,4)$}.
\newblock \emph{Front. Math. China}, 5:\penalty0 297--310, 2010.
\newblock \doi{10.1007/s11464-010-0009-5}.

\bibitem[Jiao and Xu(2018)]{jiaoxu2018nonholomorphic}
Xiaoxiang Jiao and Yan Xu.
\newblock On non-{$\pm$}holomorphic conformal minimal two-spheres in a complex
  {Grassmannian} {$G(2,5)$} with constant curvature.
\newblock \emph{Differential Geom. Appl.}, 59:\penalty0 154--183, 2018.
\newblock \doi{10.1016/j.difgeo.2018.04.008}.

\bibitem[Jiao et~al.(2022)Jiao, Xu, and Xin]{jiao2022minimal}
Xiaoxiang Jiao, Yan Xu, and Jialin Xin.
\newblock Minimal two-spheres of constant curvature in a quaternion projective
  space.
\newblock \emph{Ann. Mat. Pura Appl. (4)}, 201:\penalty0 1139--1155, 2022.
\newblock \doi{10.1007/s10231-021-01151-0}.

\bibitem[Jiao et~al.(2025)Jiao, Jie, and Zhao]{jiao2025survey}
Xiaoxiang Jiao, Zonghao Jie, and Qinhan Zhao.
\newblock Conformal minimal 2-spheres with constant curvatures immersed into
  complex {Grassmann} manifolds, complex hyperquadrics and quaternionic
  projective spaces.
\newblock \emph{Adv. Math. (China)}, 54\penalty0 (2):\penalty0 405--423, 2025.
\newblock \doi{10.11845/sxjz.2025001a}.
\newblock In Chinese.

\bibitem[Jiao et~al.(2026)Jiao, Xing, and Xu]{jiao2026hp4}
Xiaoxiang Jiao, Lin Xing, and Yan Xu.
\newblock Construction of conformal minimal two-spheres with constant curvature
  in {$HP^4$}.
\newblock \emph{Commun. Korean Math. Soc.}, 41\penalty0 (1):\penalty0 195--217,
  2026.
\newblock \doi{10.4134/CKMS.c250037}.

\bibitem[Jie and Jiao(2026)]{jieJiaoHyperquadrics}
Zonghao Jie and Xiaoxiang Jiao.
\newblock {Veronese} classification of constant-curvature minimal two-spheres
  in complex hyperquadrics, 2026.
\newblock URL \url{https://arxiv.org/abs/2611.34191}.
\newblock arXiv:2611.34191 [math.DG].

\bibitem[Li and Yu(1999)]{liyu1999constant}
Zhen-Qi Li and Zhu-Huan Yu.
\newblock Constant curved minimal 2-spheres in {$G(2,4)$}.
\newblock \emph{Manuscripta Math.}, 100:\penalty0 305--316, 1999.
\newblock \doi{10.1007/s002290050202}.

\bibitem[Ohnita(1990)]{ohnita1990homogeneous}
Yoshihiro Ohnita.
\newblock Homogeneous harmonic maps into complex projective spaces.
\newblock \emph{Tokyo J. Math.}, 13:\penalty0 87--116, 1990.

\bibitem[Pacheco and Rehman(2026)]{pacheco2026primitive}
Rui Pacheco and Mehmood~Ur Rehman.
\newblock Primitive immersions of constant curvature of surfaces into flag
  manifolds.
\newblock \emph{Results Math.}, 81:\penalty0 Paper No. 44, 2026.
\newblock \doi{10.1007/s00025-026-02598-4}.

\bibitem[Peng and Xu(2015)]{pengxu2015homogeneous}
Chiakuei Peng and Xiaowei Xu.
\newblock Classification of minimal homogeneous two-spheres in the complex
  {Grassmann} manifold {$G(2,n)$}.
\newblock \emph{J. Math. Pures Appl. (9)}, 103:\penalty0 374--399, 2015.
\newblock \doi{10.1016/j.matpur.2014.04.008}.

\bibitem[Xu(2025)]{xu2025survey}
Xiaowei Xu.
\newblock Minimal two-spheres with constant curvature in symmetric spaces.
\newblock \emph{Sci. Sin. Math.}, 55\penalty0 (1):\penalty0 183--196, 2025.
\newblock \doi{10.1360/SSM-2024-0036}.
\newblock In Chinese.

\bibitem[Zhang and Jiao(2021)]{zhang2021minimal}
Shaoteng Zhang and Xiaoxiang Jiao.
\newblock Minimal two-spheres with constant curvature in {$\mathbb{H}P^n$}.
\newblock \emph{Front. Math. China}, 16:\penalty0 901--923, 2021.
\newblock \doi{10.1007/s11464-021-0902-0}.

\end{thebibliography}

\Needspace{9\baselineskip}
\section*{AI Assistance Statement}

The final logical structure of the proof was determined entirely by the
authors. AI's role in this process was limited to iterative suggestions
and draft generation. The authors verified and corrected every step
individually and can independently justify each one. In addition, AI
assisted with the writing and revision of this paper.

\end{document}